\documentclass{article}
\usepackage{graphicx, tikz, tikz-cd, comment, stmaryrd,url}
\usepackage[margin = 1in]{geometry}
\usepackage{empheq}
\usepackage{adjustbox}
\usepackage{enumerate}

\usepackage{amsmath, amsthm, amssymb, mathtools}
\newcommand{\Q}{\mathbb Q}
\usepackage{pdflscape}
\usetikzlibrary{matrix}
\DeclareMathOperator{\Char}{char}
\DeclareMathOperator{\AJ}{AJ}
\DeclareMathOperator{\CH}{CH}
\DeclareMathOperator{\Gal}{Gal}
\newcommand{\Z}{{\mathbb{Z}}}
    \usepackage{bbm}

\DeclareMathOperator{\Cer}{Cer}
\DeclareMathOperator{\Gr}{Gr}
\DeclareMathOperator{\Nm}{Nm}

\usepackage{ifthen}

\renewcommand{\H}[3][] {
\ifthenelse { \equal {#1} {} } 
    { \def\temp { H^{#2}(X^{(#3)}, \Lambda) }}   
    { \def\temp { H^{#2}(X^{(#3)}, \Lambda(#1)) } }
\temp
}

\renewcommand{\O}{\mathcal O}
\DeclareMathOperator{\pt}{pt}
\DeclareMathOperator{\Pic}{Pic}
\newcommand{\set}[1]{\left\{#1\right\}}
\DeclareMathOperator{\Jac}{Jac}
\DeclareMathOperator{\Spec}{Spec}
\DeclareMathOperator{\coker}{coker}
\DeclareMathOperator{\gr}{gr}
\renewcommand{\P}{\mathbb{P}}

\DeclareMathOperator{\im}{im}
\newcommand{\et}{{\text{\'et}}}
\newtheorem{thm}{Theorem}
\DeclareMathOperator{\ord}{ord}
\theoremstyle{definition}

\newtheorem{prop}[thm]{Proposition}
\newtheorem{rmk}[thm]{Remark}
\newtheorem*{rmk*}{Remarks}
\newtheorem{cor}[thm]{Corollary}
\newtheorem{lemma}[thm]{Lemma}

\newtheorem{calc}[thm]{Calculation}
\DeclareMathOperator{\sdeg}{sdeg}
\DeclareMathOperator{\tdeg}{tdeg}
\newtheorem{thmintro}{Theorem}

\newtheorem{corintro}[thmintro]{Corollary}
\newtheorem{propintro}[thmintro]{Proposition}

\newtheorem{notation}[thm]{Notation}
\newtheorem{defn}[thm]{Definition}
\newtheorem*{claim}{Claim}
\title{Nonvanishing of modified diagonal classes via semistable reduction}
\usepackage{array}
\newcolumntype{C}{>{$}c<{$}}
\date{}
\author{Ari Shnidman and Naomi Sweeting}
\renewcommand{\l}{{\ell}}
\begin{document}
\maketitle

\begin{abstract}
    The Gross-Schoen modified diagonal cycle $\Delta_e \in \mathrm{CH}_1(C^3)$ is one of the simplest  homologically trivial algebraic cycles that is, in general, non-zero modulo algebraic equivalence. We show that if $C$ is the generic fiber of a semistable curve over a Henselian DVR, then $\Delta_e$ maps to a combinatorial torsion invariant that one might call the ``tropical modified diagonal cycle''.  This gives a computable non-vanishing criterion for $\Delta_e$, for curves defined over number fields that admit primes of bad enough semistable reduction.  The proof is via the $\ell$-adic Abel-Jacobi map and amounts to an intricate study of the weight spectral sequence for a good semistable model of $C^3$. As one application, we show that the Griffiths group $\mathrm{Gr}_1(E^3) \otimes \Q$ is infinite dimensional, for many elliptic curves $E$ over $\overline{\Q}$. In a companion paper, we give other applications, e.g.\ that the class of $\Delta_e$ in $\mathrm{Gr}_1(C^3)$ has infinite order for a positive proportion of degree $d > 3$ plane curves $C$ over any number field (and in particular for the very general degree $d$ plane curve $C$ over $\mathbb{C}$). 
\end{abstract}
\setcounter{tocdepth}{1}
\tableofcontents

\numberwithin{thm}{section}

\section{Introduction}

Let $C$ be a smooth projective curve over an algebraically closed field with base point $e \in C$.  Let $\CH_1(C^3)$ denote the Chow group of $1$-cycles (formal $\Z$-linear combinations of closed irreducible curves) modulo rational equivalence on the triple product $C^3$. The Gross-Schoen modified diagonal \cite{GrossSchoen} is the class
\[\Delta_e = \Delta_{123} - \Delta_{12} - \Delta_{13} - \Delta_{23} +\Delta_1 + \Delta_2 + \Delta_3 \in \CH_1(C^3),\]
where $\Delta_{123} =\{(x,x, x) \colon x \in C\}$, $\Delta_{12} = \{(x,x,e)\colon x \in C\}$, etc. More generally, for any degree 1 divisor class $e \in \Pic^1(C)$, there is a similarly defined algebraic cycle $\Delta_e \in \CH_1(C^3)$.

Gross and Schoen observed that $\Delta_e$ is trivial in homology, and modulo algebraic equivalence it is independent of the choice of $e$, giving a canonical class $[\Delta_C] \in \Gr_1(C^3)$ in the Griffiths group. 
It is closely related to the Ceresa cycle $[\Cer_C] := [\iota(C)] - [-\iota(C)] \in \Gr_1(\Jac(C))$, where $\iota \colon C \hookrightarrow \Jac(C)$ is an Abel-Jacobi map. Indeed, $[\Delta_C]$ has infinite order if and only if $[\Cer_C]$ does \cite[Thm.\ 1.5.5]{ZhangDualisingSheaves}. The Chow classes $\Delta_e$ and $\Cer_e$ can also be chosen canonically (up to torsion) by choosing $e \in \Pic^1(C)$ such that $(2g-2)e$ is linearly equivalent to a canonical divisor.  We assume henceforth $e$ is chosen in this way, unless specifying otherwise.  

Ceresa's Hodge-theoretic result \cite{Ceresa} shows that  $\Delta_e$ and $[\Delta_C]$ have infinite order for a very general curve $C$ of genus $g \geq 3$ over $\mathbb{C}$.  On the other hand, the classes $\Delta_e$ and $[\Delta_C]$ are torsion when $C$ is hyperelliptic. It was recently discovered that there are other families of curves with this property as well \cite{BeauvilleSchoen, Laterveer, QiuZhang, LagaShnidmanBiellipticPicard, LagaShnidman-Vanishinccriteria}. At the moment, it is not at all clear what is the vanishing locus of these classes in $\mathcal{M}_g$. For example, it is not known whether the torsion locus is Zariski dense or not, though Gao--Zhang and Kerr--Tayou \cite{GaoZhang-NorthcottCeresa, KerrTayou} both show that the union of positive dimensional components of the vanishing locus of $\Delta_e$ is not Zariski dense. 

In this paper, we introduce a new method for proving non-vanishing of $\Delta_e$ for curves of bad semistable reduction.

\subsection{Main result: a nonvanishing criterion}\label{subsec:main results}

Suppose that $C$ is a semistable curve over a Henselian discrete valuation ring $R$ with uniformizer $\pi$, fraction field $K$, and residue field $k$. We assume that each irreducible component of the special fiber $C_k$ is smooth and geometrically irreducible. Let $\Gamma = (\mathcal V, \mathcal E)$ be the  dual graph of $C_k$. Each vertex $v\in \mathcal V$ corresponds to an irreducible component of $C_v$ of  $C_k$, and each edge $\alpha\in \mathcal E$ corresponds to a singular closed point $c_\alpha$ of $C_{ k}$. There is a natural metric $\mu: \mathcal E \to \Z_{> 0}$ on $\Gamma$ defined by the condition that, in a Zariski open neighborhood of a singularity $c_\alpha$, $C$ is \'etale over
 $R[x, y]/xy - \pi^{\mu(\alpha)}$.  We fix an ordering of the elements of $\mathcal V$, which determines an orientation of all $\alpha\in \mathcal E$, chosen so that $t(\alpha) > s(\alpha)$.

 Put $H_1(\Gamma) = H_1(\Gamma, \Z)$ and $H^1(\Gamma) = H^1(\Gamma, \Z)$, and consider the monodromy operator $$N: H_1(\Gamma) \hookrightarrow \Z[\mathcal E] \xrightarrow{\mu_\ast} \Z[\mathcal E] \twoheadrightarrow H^1(\Gamma)$$ where $\mu_\ast(\alpha) = \mu(\alpha)\alpha$; the first and third maps above depend on the orientations of the edges. 

The graph Jacobian of $\Gamma$ is the finite abelian group 
\begin{equation}
    \Jac(\Gamma) \coloneqq \coker N.
\end{equation}
We also define the related finite group $M(\Gamma)$ as the cokernel of the map
\begin{equation}\label{eq:N in intro}
    N_{\otimes 3}: H_1(\Gamma)\otimes H_1(\Gamma) \otimes H^1(\Gamma) \to 
       H_1(\Gamma)\otimes H^1(\Gamma) \otimes H^1(\Gamma) 
\end{equation}
 given by $N_{\otimes 3}(a_1 \otimes a_2 \otimes b) =   a_2 \otimes b \otimes N(a_1) + a_1\otimes N(a_2) \otimes b.$ 

 For $\alpha\in \mathcal E$, let $b_\alpha\in H^1(\Gamma)$ be the image of $\alpha$ under the surjection $\Z[\mathcal E] \twoheadrightarrow H^1(\Gamma)$.
 We fix 
 a spanning tree $\mathcal T$ of $\Gamma$, and 
let $p: \Z[\mathcal V]^0 \to \Z[\mathcal E]$ be the $\Z$-linear function determined by $p(t(\alpha)  - s(\alpha)) = \mu(\alpha) \alpha$ for all $\alpha\in \mathcal T$. We also view $p$ as a map to $H^1(\Gamma)$ by composing with  the projection.  For $\alpha\in \mathcal E$, set $a_\alpha = \alpha + p(s(\alpha) - t(\alpha)) \in H_1(\Gamma) \hookrightarrow \Z[\mathcal E]$. 
 Let $C(K)_{sm}\subset C(K)$ be the subset of points with smooth reduction, and let \begin{equation}\label{eq:flat}\flat: \Z[C(K)_{sm}] \to \Z[\mathcal V]\end{equation} be the reduction map, which preserves degree. 

To state our main theorem, we fix a divisor $e \in\Z[C(K)_{sm}] $  of degree one, and put $\flat \coloneqq \flat(e)$. We set $p_v \coloneqq p(v - \flat)$ for $v\in \mathcal V$. We consider the element    \begin{equation}\label{eq:Delta_flat}
    \begin{split}
           \Delta_{\flat}\coloneqq \sum_{\alpha\in \mathcal E} a_\alpha \otimes & \left( b_\alpha \otimes (p_{s(\alpha)} + p_{t(\alpha)} )+ p_{s(\alpha)} \otimes p_{s(\alpha)} - p_{t(\alpha)} \otimes p_{t(\alpha)} + N(a_\alpha) \otimes N(a_\alpha)\right.\\ 
           &\left.+ (\mu(\alpha) - 1)(p_{t(\alpha)} \otimes b_\alpha + b_\alpha\otimes p_{t(\alpha)} - \mu(\alpha) b_\alpha\otimes b_\alpha)\right) \in 
            H_1(\Gamma) \otimes H^1(\Gamma) \otimes H^1(\Gamma).
            \end{split}
        \end{equation}

\begin{thmintro}\label{thm:main intro thm}
If $\Char k > 0$, put $\Z' = \Z[1/\Char k]$; otherwise, put $\Z' = \Z$.  Let $\Delta_{e,\overline K}$ be the image of $\Delta_e$ in $\CH_1(C^3_{\overline K})$. Then either $\Delta_{e,\overline K}$  has infinite order, or its order is a multiple of all of the following:
     \begin{enumerate}
         \item The order of $\Delta_\flat$ in $M(\Gamma) \otimes_\Z \Z'$. 
         \item The order of $p_v$ in $\Jac(\Gamma) \otimes _\Z \Z'$, where $v$ ranges over vertices with $g(C_v) > 0$.   
     \end{enumerate}
More precisely, for all $\l \neq \Char k$,  consider the $\l$-adic Abel-Jacobi map:
      \begin{equation}
      \AJ_\l: \CH_1(C^3)^0 \to H^1\left(K, H^3_\et(C^3_{\overline K}, \Z_\l(2))\right),
  \end{equation}
  where $\CH_1(C^3)^0 \subset \CH_1(C^3)$ is the subgroup of cohomologically trivial 1-cycles. Then either $\AJ_\l (\Delta_e)$ has infinite order, or its order is a multiple of the $\l$-parts of both (1) and (2).  
\end{thmintro}
The first claim follows from the second because the orders of $\Delta_\flat\in M(\Gamma)$ and $p_v\in \Jac(\Gamma)$ are invariant under rescaling the metric $\mu$ (Proposition \ref{prop:scaling metric}), which corresponds to replacing $K$ with a finite extension.

\begin{rmk*}
    \hfill
    \begin{enumerate}
        \item Theorem \ref{thm:main intro thm} is a consequence of a more precise description of the image of $\AJ_\l(\Delta_e)|_{I_K}$ inside a certain subquotient of $H^1(I_K, H^3_\et(C^3_{\overline K}, \Z_\l(2))$, where $I_K$ is the inertia subgroup of the absolute Galois group of $K$; see Theorem \ref{thm:precise main theorem intro}.
        \item Theorem \ref{thm:main intro thm} is only interesting  when $C_k$ is nonsmooth: otherwise $\Gamma$ is a point and $\Jac(\Gamma)$, $M(\Gamma)$ are both trivial. This result should therefore be 
 viewed as a bad reduction alternative
         to the ``shadow'' method of Ellenberg--Logan--Srinivasan \cite{EllenbergLoganSrinivasan} that exploits primes of good reduction. The latter is currently the easiest way to certify non-vanishing for individual curves over number fields. For a given curve $C$ over a number field, Theorem \ref{thm:main intro thm} is helpful only when $C$ has primes of bad semistable reduction, which may not be the case; however, our criterion is well-adapted to proving non-vanishing results for many curves at once. 
    \end{enumerate}
\end{rmk*}

Theorem \ref{thm:main intro thm} suggests that $\Delta_\flat$ should be thought of as the ``tropical modified diagonal class''.

\subsection{Relation with the tropical Ceresa cycle}

 In a recent preprint \cite{AminiCoreyMonin}, Amini, Corey, and Monin define a tropical Ceresa class associated to the metric graph $\Gamma$. Theorem \ref{thm:main intro thm} provides a bridge between the tropical Ceresa class of $\Gamma$, which \emph{a priori} is a purely combinatorial object, and the genuine Ceresa class of the generic fiber of $C$. (See also \cite{CoreyEllenbergLi, CoreyLi}, where a more topological notion of tropical Ceresa class is related to the genuine Ceresa class of a semistable curve over $\mathbb{C}((t))$.)
To make this connection precise, let 
\begin{equation}
    \wedge^{2,1} N: \wedge ^2 H_1(\Gamma) \otimes H^1(\Gamma) \to H_1(\Gamma) \otimes \wedge ^2 H^1(\Gamma)
\end{equation}
be the natural map induced by $N_{\otimes 3}$, 
and set $$ J^2(\Gamma) = \coker \wedge^{2,1} N,$$ which is clearly a quotient of $M(\Gamma)$. 
Note that the image of $\Delta_{\flat}$ inside $J^2(\Gamma)$ is the element
\begin{equation}\label{eq:Ceresa flat}
    \Cer_\flat \coloneqq \sum_{\alpha\in \mathcal E} a_\alpha\otimes b_\alpha \wedge (p_{s(\alpha)} + p_{t(\alpha)}),
\end{equation}
which agrees with the tropical Ceresa class in \cite[Theorem 6.4]{AminiCoreyMonin}. Thus, Theorem \ref{thm:main intro thm} has the following immediate corollary.
\begin{corintro}\label{cor:intro tropical Ceresa}
Assume we are in the situation of Theorem \ref{thm:main intro thm}.
    For all $\l \neq \operatorname{char} k$, either $\AJ_{\ell} (\Delta_e)$ has infinite order, or $\ord(\Cer_{\flat}, J^2(\Gamma) \otimes \Z_\l)$ divides the torsion order of $\AJ_{\ell} (\Delta_e)$; and as a consequence, either $\Delta_{e, \overline K}$ has infinite order in $\CH_1(C^3_{\overline K})$, or $\ord(\Cer_{\flat}, J^2(\Gamma) \otimes \Z_\l)$ divides the torsion order of $\Delta_{e, \overline K}$.
\end{corintro}
Again, the consequence for $\Delta_{e, \overline K}$ follows from the invariance of $\ord(\Cer_\flat, J^2(\Gamma))$ under scaling $\mu$, which is clear from the expression (\ref{eq:Ceresa flat}). 
\begin{rmk*}
\hfill
\begin{enumerate}
    \item Let $o_1$ denote the torsion order of $\Delta_e$ in $M(\Gamma)$, and let $o_2$ denote the torsion order of $\Cer_\flat$ in $J^2(\Gamma)$. Then we have  $o_2 | o_1 | 2o_2$ (Proposition \ref{prop: order comparison}). In particular, the additional data provided by Theorem \ref{thm:main intro thm}(1) compared to Corollary \ref{cor:intro tropical Ceresa} is very small. On the other hand, the additional data provided by Theorem \ref{thm:main intro thm}(2) can be nontrivial and interesting in practice.

\item    Lagarde, Moakher, Porzio, Rawson, and Trejos Su\'arez \cite[Thm.\ D]{LagardeEtAl} show that if $\Delta_{e,\overline K}$ is torsion of order $n$ in $\CH_1(C^3_{\overline K})$, then the torsion order of $\Cer_e \in \CH_1(\Jac(C)_{\overline K})$ is at least $n/2$. Thus, Corollary \ref{cor:intro tropical Ceresa} can be used to prove lower bounds on the torsion order of both $\Cer_e$ and $\Delta_e$.  
\end{enumerate}

\end{rmk*}

\subsection{Applications}\label{subsec:applications}
Unlike previous approaches to non-vanishing of modified diagonal/Ceresa cycles via Hodge theory or unlikely intersections \cite{Ceresa, GaoZhang-NorthcottCeresa, Hain, KerrTayou}, Theorem \ref{thm:main intro thm} can be used to find large families of {\it explicit} curves with provably non-vanishing $\Delta_e$.
In the companion paper \cite{ShnidmanSweetingPNAS}, we give  several concrete applications along these lines. In particular, we explain how to deduce in many cases that $\Delta_e$ and $[\Delta_C]$ are of infinite order (not just non-zero), even though the combinatorial invariants appearing in Theorem \ref{thm:main intro thm} and Corollary \ref{cor:intro tropical Ceresa} are torsion. The point is that, when $C$ is defined over a number field $K_0$ of which $K$ is a completion, the Abel-Jacobi image $\AJ_\l(\Delta_e)$ that we study is the restriction of a class in a global Galois cohomology group $H^1(K_0, H^3_\et(C^3_{\overline K_0}, \Z_\l(2)))$, whose torsion is typically not   very large. We refer to \cite{ShnidmanSweetingPNAS} for more details. 

We include in this paper two other sample applications. The first is a strengthening of Nori's result \cite{Nori} that $\dim_\Q \Gr_1(A) \otimes \Q = \infty$ for a very general abelian threefold $A$ over $\mathbb{C}$.  Nori's proof is inexplicit since it relies on Ceresa's theorem and makes use of transcendental parameters.  The following theorem gives the first examples of such abelian threefolds over $\bar\Q$.

\begin{thmintro}[Theorem \ref{thm: infinite generation not intro}]\label{thmintro: infinite generation}
    For $t \in \Q \setminus\{0,1\}$, let $E$ be the elliptic curve $y^2 = x(x-1)(x-1 +t)$. For a prime $p$, we write $v_p$ for the $p$-adic valuation on $\Q$.  Suppose that 
    \begin{enumerate}[$(a)$]
        \item there exists a prime $q \neq 2$  such that $v_q(t) > 0$,
        \item
        there exists a prime $p \equiv \pm 5\pmod{12}$ such that $v_p(t-1) > 0$, and
        \item the image of the Galois representation $\rho_{E,2} \colon \Gal_\Q \to \mathrm{GL}_2(\Z_2)$ is $I + 2\mathrm{Mat}_2(\Z_2)$.
    \end{enumerate}   
    Then  $\dim_\Q \Gr_1(E_{\overline{\Q}}^3) \otimes \Q = \infty$.   
\end{thmintro}

We note that $100\%$ of $t \in \Q$ (ordered by height) satisfy all three conditions above. 
The classes in $\Gr_1(E^3_{\overline{\Q}})$ come via pullback from Ceresa cycles on Jacobians of certain genus three plane curves.  The proof of Theorem \ref{thmintro: infinite generation} is similar in spirit to Nori's proof, but uses Theorem \ref{thm:main intro thm} instead of Ceresa's result, together with a simple computation with isogeny classes of elliptic curves.  For other recent constructions of ``large Griffiths groups'' building on Nori's result, see  \cite{Totaro, Schreieder, Scavia}.

Our second sample application concerns the one-parameter family $C_t \colon y^3 = x^4 -12x^2 +tx - 12$. Laga and Shnidman showed that  for these curves, the class $\Delta_\infty \in \CH_1(C_t^3)$ is torsion, where $\infty$ is the unique point at infinity \cite{LagaShnidmanBiellipticPicard}.  Using Theorem \ref{thm:main intro thm}, we show:
\begin{propintro}[Proposition \ref{prop:torsion family nonvanishing}]\label{propintro:torsion}
Let $t\in \overline\Q$, and suppose there exists a nonarchimedean valuation $v$ on $\overline\Q$ with $v(2) = v(3) = 0$ and $0 < v(t^2 - 512) < \infty$. Then $\Delta_\infty \in \CH_1(C_t^3)$ has order divisible by 6.  
\end{propintro}
For a fixed number field $L$, the conditions above will hold for 100\% of $t\in L$ (ordered by height). 
 By \cite[Thm.\ D]{LagardeEtAl}, the integral Ceresa cycle $\Cer_\infty \in \CH_1(\Jac(C_t))$ is also non-zero for such $t$, and its torsion order is a multiple of $3$.  This computation gives some evidence towards the possibility, suggested by Clemens \cite[Ques.\ 8.5]{HainMHS}, that for any curve $C$,  $\Cer_e \in \CH_1(\Jac(C))$  
is non-zero if and only if $C$ is hyperelliptic and $e$ is a Weierstrass point. Recall that $(2g-2)e$ is assumed to be a canonical divisor, which is true for $\infty \in \Pic^1(C_t)$. 

The proof of Proposition \ref{propintro:torsion} is a simple application of Theorem \ref{thm:main intro thm}, using the semistable reduction of $C_t$ at the prime $v$. 

These two applications 
give a flavor for the wide applicability of our method. Since the combinatorial invariants $\Delta_\flat$ and $\Cer_\flat$ are torsion, we can detect non-triviality even when $\Delta_e$ is torsion. On the other hand, since these invariants factor through global Galois cohomology, additional global information can lead to infinite-order statements like Theorem \ref{thmintro: infinite generation}.

\subsection{Formulation in terms of the monodromy filtration}
We now give a more precise version of our main result, of which Theorem \ref{thm:main intro thm} is a corollary.   We  state it in terms of a certain filtration $M_\bullet$ on $H^\ast_\et(C^3_{\overline K}, \Z_\l)$ called the monodromy filtration.\footnote{It is defined as the filtration induced by the weight spectral sequence as in (\ref{eq:monodromy filtration}), for a strictly semistable model of $C^3_K$ obtained by successive blowups from the triple product of a strictly semistable model $C'$ of $C$. This procedure is described in \S\ref{sec:good model of the triple product}. The model $C'$ is itself obtained from $C$ by successive blowups described in \S\ref{sec:non sst}. We expect that $M_\bullet$ is also the unique saturated filtration inducing the usual monodromy filtration on $H^3_\et(C^3_{\overline K}, \Q_\l(2))$, or equivalently the convolution filtration induced by the K\"unneth formula and the canonical monodromy filtration on $H^\ast_\et( C_{\overline K}, \Z_\l)$. However, checking this is equivalent to checking that the associated graded of $M_\bullet$ is torsion, and for reasons of conciseness we only prove this in graded degrees $\geq - 1$ (Proposition \ref{prop:degeneration degree 3} and Lemma \ref{lem:some torsionfree terms degree 3}).\label{footnote: monodromy problems}} We also write $M_\bullet$ for the induced filtration on $H^1(I_K, H^3_\et(C^3_{\overline K}, \Z_\l(2))$:
\begin{equation}\label{eq:induced filtration on inertia coh}
    M_\bullet H^1(I_K, H^3_\et(C^3_{\overline K}, \Z_\l(2)) = \im\left(H^1(I_K, M_\bullet H^3_\et(C^3_{\overline K}, \Z_\l(2))\to H^1(I_K, H^3_\et(C^3_{\overline K}, \Z_\l(2))\right).
\end{equation}
\begin{thmintro}\label{thm:precise main theorem intro}
Let $C$ be a semistable curve over $R$ such that each irreducible component of $C_k$ is smooth and geometrically irreducible, and let $\Gamma = (\mathcal V, \mathcal E)$ and $\mu: \mathcal E \to \Z_{>0}$ be as above. 
Suppose $e\in \Z[C(K)_{sm}]$ is a divisor of degree one and put $\flat\coloneqq \flat(e)$.  Then the following hold.
    \begin{enumerate}
        \item\label{item:detailed main thm lies in filtered} We have $\AJ_{\ell}(\Delta_e) |_{I_K} \in M_{-1} H^1(I_K, H^3_\et(C_{\overline K}^3, \Z_\l(2)))$. 
        \item\label{item:detailed main thm identify graded} There is a canonical isomorphism 
        \begin{align*}\gr_{-1} H^1(I_K, H^3_\et(C^3_{\overline K}, \Z_\l(2))) \cong \coker \widetilde N_{\otimes 3} 
        \otimes \Z_\l&\oplus  \bigoplus_{v_1, v_2 \in \mathcal V} \left(H^1_\et(\overline C_{v_1}, \Z_\l) \otimes H^1_\et(\overline C_{v_2}, \Z_\l(1)) \otimes \Jac(\Gamma)\right)^{\oplus 3}
\\
&\oplus\left( H^2_\et(C_{\overline K}, \Z_\l(1)) \otimes H^0_\et(C_{\overline K}, \Z_\l(1))\otimes \Jac(\Gamma)\right)^{\oplus 6}
        \end{align*}where 
        \begin{equation*}
    \begin{split}
      \widetilde   N_{\otimes 3}: H_1(\Gamma)\otimes H_1(\Gamma) \otimes H^1(\Gamma) \oplus H_1(\Gamma) \otimes H^1(\Gamma) \otimes H_1(\Gamma) \oplus H^1(\Gamma) \otimes H_1(\Gamma) \otimes H_1(\Gamma) \to \\
       H_1(\Gamma)\otimes H^1(\Gamma) \otimes H^1(\Gamma)  \oplus H^1(\Gamma)\otimes H_1(\Gamma) \otimes H^1(\Gamma) \oplus H^1(\Gamma)\otimes H^1(\Gamma) \otimes H_1(\Gamma)  
    \end{split}
\end{equation*}
is the  map given by $\widetilde N_{\otimes 3}(a_1 \otimes a_2 \otimes b) = N(a_1) \otimes a_2 \otimes b + a_1\otimes N(a_2) \otimes b,$ as well as the natural cyclic permutations of this formula; and for $v\in \mathcal V$, $\overline C_v$ is the base change of the corresponding irreducible component of the special fiber of $C$ to $\overline k$. 
\item The image of $\AJ_{\ell}(\Delta_e)|_{I_K}$ in $\gr_{-1} H^1(I_K, H^3_\et(C^3_{\overline K}, \Z_\l(2)))$ is described, under the isomorphism in (1), as follows.
\begin{itemize}
    \item The component in $\coker \widetilde N_{\otimes 3}$ is the image of the element $\Delta_{\flat}\in M(\Gamma) = \coker  N_{\otimes 3} $ from (\ref{eq:Delta_flat}) under the canonical injection $$\coker N_{\otimes 3}  \hookrightarrow \coker \widetilde N_{\otimes 3}$$ defined by 
$$a\otimes b_1 \otimes b_2 \mapsto a\otimes b_1 \otimes b_2 + b_2 \otimes a\otimes b_1 + b_1\otimes b_2\otimes a.$$
\item For all $v\in \mathcal V$, the components in each copy of $H^1_\et(\overline C_v, \Z_\l) \otimes H^1_\et(\overline C_v, \Z_\l(1))\otimes \Jac(\Gamma)$ are the $(1,1)$ K\"unneth component of the cohomology class of the diagonal of $C_v\times C_v$, tensored with $p_v = p(v - \flat)$. 
\item For $v_1 \neq v_2\in \mathcal V$, the corresponding components are zero. 
\item In the final (non-primitive) piece, the component is zero. 
\end{itemize}
    \end{enumerate}
    \end{thmintro}
Note that this immediately implies Theorem \ref{thm:main intro thm}.

\begin{rmk*}\hfill
\begin{enumerate}
    \item 
The formula for $\gr_{-1} H^1(I_K, H^3(C^3_{\overline K}, \Z_\l(2))$ has a straightforward conceptual interpretation as follows. There is a canonical monodromy filtration on $H^\ast_\et(C_{\overline K}, \Z_\l)$ with associated graded given by: 
    \begin{enumerate}
        \item For $i = 0$ or 2, $\gr_0 H^i_\et(C_{\overline K}, \Z_\l) = H^i_\et(C_{\overline K}, \Z_\l)$ and the other graded pieces are zero.
        \item For $i = 1$:
        \begin{itemize}
            \item $\gr_{-1} H^1_\et(C_{\overline K}, \Z_\l) = H^1(\Gamma, \Z_\l)$.
            \item $\gr_0 H^1_\et(C_{\overline K}, \Z_\l) = \bigoplus_{v\in \mathcal V} H^1_\et(\overline C_v, \Z_\l)$.
            \item $\gr_1 H^1_\et(C_{\overline K}, \Z_\l) = H_1(\Gamma, \Z_\l)(-1)$. 
        \end{itemize}
    \end{enumerate}
    For $T\in I_K$ a topological generator of the maximal pro-$\l$ quotient $t_\l: I_K \to \Z_\l(1)$, 
    the action of $T-1$ on the cohomology sends $M_\bullet$ into $M_{\bullet -2}$, so the only nontrivial graded component is the map $\gr_1 H^1_\et(C_{\overline K}, \Z_\l) \to \gr_{-1} H^1_\et(C_{\overline K}, \Z_\l)$, which is given by $N$ with a twist by $t_\l(T) \in \Z_\l(1)$. 
    The monodromy filtration on $H^3_\et(C^3_{\overline K}, \Z_\l(2))$ is induced by the K\"unneth formula from the one on $H^1(C_{\overline K}, \Z_\l)$ (modulo the remark in footnote \ref{footnote: monodromy problems}), and we have canonically $$\gr_{-1} H^1(I_K, H^3_\et(C^3_{\overline K}, \Z_\l(2))) \cong \frac{\gr_{-1}  H^3(C^3_{\overline K}, \Z_\l(1))}{(T-1)\gr_{1}  H^3(C^3_{\overline K}, \Z_\l(1)) }.$$ From this, the formula in Theorem \ref{thm:precise main theorem intro}(\ref{item:detailed main thm identify graded}) follows.
\item 
To see the injectivity of the map $M(\Gamma) = \coker N_{\otimes 3} \hookrightarrow \coker \widetilde N_{\otimes 3}$, consider the natural $\Z/3\Z$-action by cyclic permutations on the source and target of $\widetilde N_{\otimes 3}$; let us call these spaces $A$ and $B$ for short. The map $H_1(\Gamma) \otimes H^1(\Gamma) \otimes H^1(\Gamma) \to B  $ inducing the map $\coker N_{\otimes 3}  \to \coker \widetilde N_{\otimes 3}$ is simply the inclusion of the $\Z/3\Z$-invariants of $B$. Since $\widetilde N_{\otimes 3}$ is injective and $\Z/3\Z$-equivariant, we deduce that $B^\sigma \cap A = A^\sigma$. Thus the image of $B^\sigma$ in $\coker N_{\otimes 3}$ is identified with $B^\sigma/ A^\sigma = M(\Gamma)$. 
    \end{enumerate}

\end{rmk*}

\subsection{Ideas of the proof}
We prove Theorem \ref{thm:precise main theorem intro} by a computation with the weight spectral sequence for a semistable model of $C^3$, which is inspired by the  ideas of Yifeng Liu \cite{MR3941496}. To our knowledge, this is the first time Liu's method has been applied outside the context of Shimura varieties, and in this setting, it is not natural to impose the technical assumptions used in \cite[Theorem 2.18]{MR3941496} to simplify the computations -- indeed, this would require  restrictive assumptions on the Frobenius eigenvalues on $H^1_\et(C^3_{\overline K}, \Z_\l)$, and conditions like $\l- 1 \in R^\times$. Instead, we do all the calculations with the weight spectral sequence ``by hand,'' which is possible here since the semistable model can be made extremely explicit as a blowup of the natural triple product model. Since carrying out the computations in this paper, the authors learned from Murilo Corato Zanarella that his forthcoming work on weight spectral sequences and potential maps beyond the strictly semistable case could likely be used to simplify some of the calculations; this would amount to working with the natural model of $C^3$ before blowup.

\subsection{Organization of the paper}
After making some notational conventions in \S\ref{sec:notation}, the bulk of the paper is dedicated to proving Theorem \ref{thm:precise main theorem intro} in the case that $C$ is strictly semistable (i.e. the metric $\mu$ is the constant function 1). In \S\ref{sec:strictly sst varieties}, we give a general result on computing Abel-Jacobi images for strictly semistable varieties, based on work of Yifeng Liu. In \S\ref{sec:roadmap to the proof} through \S\ref{sec:preimage}, we apply this result to a strictly semistable model of the triple product of a strictly semistable curve; many in-depth calculations with the weight spectral sequence are needed to carry this out. These sections culminate in the proof of Theorem \ref{thm:precise main theorem intro} for strictly semistable curves. In \S\ref{sec:non sst}, we show that the general case of Theorem \ref{thm:precise main theorem intro} follows from this one. 
In \S\ref{sec: order comparison}, we prove the comparison of torsion orders claimed in the Remark following Corollary \ref{cor:intro tropical Ceresa}, and the invariance of the torsion order of $\Delta_\flat \in M(\Gamma)$ under scaling of the metric.
In \S\ref{sec:application iGriffiths group} and \S\ref{sec: torsion example}, we give the two applications described in \S\ref{subsec:applications}.

\subsection{Acknowledgements}
While working on this paper, N.S.\ was supported by NSF grant DMS-2401823.  A.S.\ was partially funded by the European Research Council (ERC, CurveArithmetic, 101078157), as well as the Ambrose Monell
Foundation while at the Institute of Advanced Study. The authors are grateful to Jef Laga, Sam Payne, James Rawson, Fernando Trejos Suarez, and Murilo Corata Zanarella for helpful conversations. 

\subsubsection{A.I. Disclosure} A.I. was not used at any stage of this project.

\section{Notation}\label{sec:notation}
\subsection{Notation for discrete valuation rings}\label{subsec:notation for DVRs and T}
Throughout this paper, $R$ denotes a Henselian discrete valuation ring with uniformizer $\pi$, fraction field $K$, and residue field $k$. We write $G_K$ and $G_k$ for the absolute Galois groups, and let $I_K \subset G_K$ be the inertia subgroup. We will fix a prime $\l \neq \operatorname{char} k$ for the coefficients. Then $I_K$ is equipped with the canonical tame character $t_\l: I_K \to \Z_\l(1)$. We fix once and for all an element $T\in I_K$ such that $t_\l(T)$ is a topological generator.
\subsection{Notation for the dual graph}\label{subsec:notation for the dual graph}
Let $C$, $\Gamma = (\mathcal V, \mathcal E)$, and $\mu$ be as in \S\ref{subsec:main results}; in particular, $\mathcal V$ is ordered and each $\alpha\in \mathcal E$ is 
oriented with $s(\alpha) < t(\alpha)$. 
Departing slightly from the notation of the introduction, we will take all our coefficients in $\Z_\l$ for our fixed prime $\l\neq \operatorname{char} k$. 
We define the boundary map
\begin{equation}
\begin{split}
        \partial: \Z_\l[\mathcal E] &\to \Z_\l[\mathcal V]^0, \\
        \alpha &\mapsto t(\alpha) - s(\alpha)
\end{split}
\end{equation}
and dually
\begin{equation}
    \begin{split}
        \partial^t: \Z_\l[\mathcal V] &\to \Z_\l[\mathcal E], \\
        v &\mapsto \sum_{t(\alpha) = v} \alpha - \sum_{s(\alpha) = v} \alpha.
    \end{split}
\end{equation}
 We write $H^1(\Gamma) = H^1(\Gamma, \Z_\l)$ and $H_1(\Gamma) = H_1(\Gamma, \Z_\l)$ for the homology and cohomology of $\Gamma$, viewed as a one-dimensional CW-complex; i.e.
 \begin{equation}
     H^1(\Gamma, \Z_\l) = \coker \partial^t,\;\;\; H_1(\Gamma,\Z_\l) = \ker \partial.
 \end{equation}
 When necessary for clarity, we write $b_\alpha\in H^1(\Gamma)$ for the image of $\alpha\in \mathcal E$. 
Let us also fix a spanning tree $\mathcal T$ of $\Gamma$, which we view as a subset of $\mathcal E$. Then $\mathcal T$ determines a section $p$ to $\partial$ by the rule $p(\partial \alpha) = \mu(\alpha) \alpha$ for all $\alpha\in \mathcal T$. We write 
\begin{equation}
    p_v \coloneqq p (v - \flat)
\end{equation}
for any $v\in \mathcal V$. 
We also write \begin{equation}\label{eq:sdeg}
    \begin{split}
        \sdeg(v) &\coloneqq \#\set{\alpha\in \mathcal E\,:\, s(\alpha) = v}\\
         \tdeg(v) &\coloneqq \#\set{\alpha\in \mathcal E\,:\, t(\alpha) = v}\\
    \end{split}
\end{equation}
for $v\in \mathcal V$. For any $\alpha\in \mathcal E$, define an element 
 $a_\alpha \in H_1(\Gamma)$ to be the unique one of the form
\begin{equation}
    a_\alpha = \alpha + \text{edges in }\mathcal T.
\end{equation} In particular, $a_\alpha = 0$ for $\alpha\in \mathcal T$. When the metric $\mu$ is the constant function 1, we have the identity
\begin{equation}
    a_\alpha = \alpha - p(\delta(\alpha)),
\end{equation}
and in general we have the identity
\begin{equation}
    N(a_\alpha) = \mu(\alpha) b_\alpha - p(\delta(\alpha)).
\end{equation}

Finally, we write 
\begin{equation}\label{eq: Delta is graph Laplacian}\Delta = \partial \circ \partial^t : \Z_\l[\mathcal V] \to \Z_\l[\mathcal V]^0.\end{equation}

\subsection{Other conventions}\label{subsec:other conventions}
Throughout the paper, we will drop the subscript $\et$ from \'etale cohomology groups for ease of notation. If $S_i$ are sets, $M$ is some module, and $\set{m_{s_1 \cdots s_n} \in M}_{s_i \in S_i}$ is a collection of elements indexed by $\prod S_i$, we will view $m_\bullet$ as defining a map $\Z[S_1]\otimes \cdots \otimes \Z[S_n] \to M$ by linearity, and we correspondingly write $m_{a_1 \cdots a_n}\in M$ for the image of $a_1 \otimes \cdots\otimes a_n \in \Z[S_1] \otimes \cdots \Z[S_n]$.

\section{Strictly semistable varieties and $\l$-adic Abel-Jacobi images}\label{sec:strictly sst varieties}
In this section, we give a general recipe for computing ramification of Abel-Jacobi images of cycles on semistable varieties, inspired by \cite[\S2]{MR3941496} (and mostly following the notation of \emph{loc.\,cit.}). Our main result, Theorem \ref{thm:conclusion of abstract WSS} below, is similar to \cite[Theorem 2.18]{MR3941496}, but with different technical conditions which we are able to verify explicitly in the case of triple products of curves. This is necessary because the conditions in \cite[Definition 2.7]{MR3941496} may not all hold in our setting. 
\subsection{Recollections on the weight spectral sequence}\label{subsec:recollections on WSS}
For a scheme $X$ over $R$, we write $X_k$ for the special fiber, and $X_K$ for the generic fiber. 
\begin{defn}
\hfill
\begin{enumerate}
    \item A scheme $X$ over $R$ is said to be semistable (of dimension $d$) if $X$ can be covered by Zariski open neighborhoods which are \'etale over $\Spec R[x_0, \ldots, x_d]/(x_0 \cdots x_m - \pi^a)$, for possibly varying integers $0 \leq m\leq d$ and $a\geq 1$. 
\item A semistable scheme is \emph{strictly} semistable if it is semistable using only $a = 1$, and moreover each irreducible component of the special fiber is smooth and geometrically irreducible. 
\end{enumerate}
\end{defn}

If $X$ is strictly semistable, we let $\mathcal I$ denote the indexing set of the irreducible components of $X_k$, on which we fix once and for all a  total ordering. For $i \in \mathcal I$, let $X_i\subset X_k$ be the corresponding irreducible component.
Let us put  $$X^{(n)} \coloneqq \bigsqcup_{\substack{I \subset \mathcal I\\ |I| = n + 1}} \bigcap_{i\in I}  X_{i, \overline k}$$ with the intersections taking place inside $X_{\overline k}$. 
Each $X^{(n)}$ is smooth of dimension $d - n$ (empty if $n > d$) over $ k$. 

Let $\Lambda$ be a coefficient ring $\Z_\l$, $\Z/\l^r\Z$, or $\Q_\l$, with $\l\neq \operatorname{char} k$. Let $R\psi\Lambda$ denote the nearby cycles complex on $X_{\overline k}$. It is equipped with a monodromy filtration $M_\bullet$, and  an action of $G_K$ compatible with the action of $G_K\twoheadrightarrow G_k$ on $X_{\overline k}$. 
For $k < j$, 
we denote by $M_{j/k}R\psi\Lambda$ the cone of the map $M_{k} R\psi\Lambda \to M_j R\psi\Lambda$, and put $\gr_j R\psi\Lambda = M_{j/j-1} R\psi\Lambda$. Likewise, let $M_{/j} R\psi\Lambda$ denote the cone of the map $M_j R\psi\Lambda \to R\psi\Lambda$. 

\begin{prop}\label{prop:graded of monodromy filtration}
Let $a_n: X^{(n)} \to   X_{\overline k}$ be the natural map. Then for all $j$, 
$$\gr_j R\psi\Lambda = \bigoplus_{\substack{n \geq |j| \\ n \equiv j \pmod 2}} a_{n\ast} \Lambda \left(- \frac{n + j}{2}\right) [-n].$$
\end{prop}
\begin{proof}
    This is \cite[Proposition 2.2.3]{MR1744955}.
\end{proof}
From Proposition \ref{prop:graded of monodromy filtration} and proper base change for $X$, one deduces the \textbf{weight spectral sequence}, cf. \cite[Corollary 2.2.4]{MR1744955}:
\begin{equation}\label{eq:wss}
    \begin{split}
        E^{p,q}_1 &= H^{q + p}( X_{\overline k},\, \gr_{-p} R\psi \Lambda) \\&= 
\bigoplus_{i \geq \max \set{0, -p}} H^{q - 2i} (X^{(p + 2i)}, \Lambda(-i)) \Rightarrow H^{p + q} (X_{\overline K}, \Lambda).
    \end{split}
\end{equation}

The boundary map in (\ref{eq:wss}) can be described explicitly. For  $I = \set{i_0, \ldots, i_n} \subset \mathcal I$ with $i_0 < \cdots < i_n$, we put $ X_I \coloneqq  \bigcap_{j = 0}^n   X_{i_j, \overline k}$, which is a component of $X^{(n)}$. If $J = I \setminus \set{i_j}$ then set $\epsilon(J, I) = (-1)^j$; for all other $J$ with $|J| = |I| - 1$, set $\epsilon(J, I) = 0$. If $\epsilon(J, I) \neq 0$ then there are natural pullback/pushforward maps $\delta_{JI}^\ast: H^q( X_{J}, \Lambda) \to H^q( X_{I}, \Lambda)$ and $\delta_{IJ\ast}: H^q(X_I, \Lambda) \to H^{q + 2}( X_{J}, \Lambda(1)).$

Together these induce  natural maps $$\delta_n^{\ast}: \H{q}{n} \to \H{q}{n+1} , \;\; \delta_{n\ast}: \H{q}{n} \to \H[1]{q+2}{n-1}$$ given by $\delta_{n}^{\ast} = \sum_{|J| = n, |I| = n+1} \epsilon(J, I) \delta_{JI}^\ast$ and $\delta_{n\ast} = \sum_{|J| = n-1, |I| = n} \epsilon(J, I) \delta_{IJ\ast}$.

\begin{prop}\label{prop:boundary of wss}
    The first boundary map $\mathrm d: E_1^{p, q} \to E_1^{p+1, q}$ is, by definition, the boundary map $$H^{q + p}( X_{\overline k}, \gr_{-p} R\psi\Lambda) \to H^{q + p + 1} (X_{\overline k}, \gr_{-p-1} R\psi\Lambda)$$ coming from the tautological distinguished triangle $$\gr_{-p-1} R\psi\Lambda \to M_{-p/-p-2}R\psi\Lambda \to\gr_{-p} R\psi\Lambda\xrightarrow{[+1]}.$$ Under (\ref{eq:wss}), this coincides with  $\sum_{i \geq \max\set{0, -p}} (\delta_{(p+2i)\ast} + \delta_{p+ 2i}^\ast).$
\end{prop}
\begin{proof}
    This is \cite[Proposition 2.2.6]{MR1744955}.
\end{proof}

\begin{prop}\label{prop:action of monodromy}
    The action of $T - 1$ on $R\psi\Lambda$ sends $M_\bullet$ into $M_{\bullet - 2}$. Its action on the associated graded is given, under the identification in Proposition \ref{prop:graded of monodromy filtration}, by \begin{equation*}
        \begin{split}
            \gr_j R\psi\Lambda  \twoheadrightarrow \bigoplus_{\substack{n \geq |j| \\ n \geq |j - 2| \\ n \equiv j \pmod 2}} a_{n\ast} \Lambda \left ( - \frac{n + j} {2}\right)[-n] \xrightarrow{t_\l(T)} \bigoplus_{\substack{n \geq |j| \\ n \geq |j - 2| \\ n \equiv j \pmod 2}} a_{n\ast} \Lambda \left ( - \frac{n + j - 2} {2}\right)[-n]  \hookrightarrow \gr_{j-2} R\psi\Lambda.
        \end{split}
    \end{equation*}
\end{prop}
\begin{proof}
    This is \cite[Corollary 2.6(5)]{MR1744955}.
\end{proof}
\begin{defn}\label{def:monodromy map}
In light of Proposition \ref{prop:action of monodromy},  $T-1$ defines a map of spectral sequences $T-1: E_1^{p, q} \to E_1^{p + 2, q-2}$. Define the monodromy map
\begin{equation}\label{eq:mu}
    \mu\coloneqq t_\l(T)^{-1} (T-1): E_1^{p, q} \to E_1^{p+2, q-2} (-1),
\end{equation}
which is independent of the choice of $T$. 
\end{defn}
The induced filtration on $H^\ast(X_{\overline K}, \Lambda)$ will also be denoted by $M_\bullet$; it is given by  \begin{equation}\label{eq:monodromy filtration}
    M_i H^\ast(X_{\overline K}, \Z_\l) = \im\left(H^\ast(X_{\overline k}, M_i R\psi\Lambda) \to H^\ast(X_{\overline k}, R\psi\Lambda)\right).
\end{equation}
Note then that by construction,
\begin{equation}
    \gr_{-p} H^{p+q}(X_{\overline K}, \Z_\l) = E_\infty^{p,q}.  
\end{equation}

\subsection{Application to the Abel-Jacobi map}\label{subsec:AJ WSS}
Let $\CH^d(X_K, \Lambda)^0$ denote the cohomologically trivial part of the Chow group with coefficients in $\Lambda$. We have the  Abel-Jacobi map 
\begin{equation}
  \AJ:  \CH^d(X_K, \Lambda)^0 \to H^1(G_K, H^{2d-1} (X_{\overline K}, \Lambda(d))).
\end{equation}
Our objective is to evaluate $\AJ$ after restriction to inertia. First, recall the following. 
\begin{lemma}\label{lem:inertia coh is simple}
    We have a canonical isomorphism $$H^1(I_K, H^{2d-1} (X_{\overline K}, \Lambda(d)))\cong \frac{H^{2d-1} (X_{\overline K}, \Lambda(d-1))}{(T-1) H^{2d-1} (X_{\overline K}, \Lambda(d-1))}$$ defined by $c \mapsto c(T) t_\l(T)^{-1}$. 
\end{lemma}
\begin{proof}
    Since the kernel of $t_\l : I_K \to \Z_\l(1)$ has pro-order prime to $\l$ and $t_\l(T)$ is a topological generator, we have $$H^1(I_K, H^{2d-1} (X_{\overline K}, \Lambda(d))) = H^1(\langle T\rangle,  H^{2d-1} (X_{\overline K}, \Lambda(d))).$$ The change in Tate twist makes the isomorphism in the lemma independent of the choice of $T$.   
\end{proof}
Let us now fix some $z\in \CH^d(X_K, \Lambda)^0$; our objective, in light of Lemma \ref{lem:inertia coh is simple}, is to evaluate $\AJ (z)(T)$.  The  discussion below follows the proof of \cite[Theorem 2.18]{MR3941496}.

Taking the Zariski closure in $X$ of each irreducible component of the support of $z$, we can write $z = \sum a_i  Z_{i,K}$ for closed subvarieties $ Z_i \subset X$ of codimension $d$, and coefficients $a_i \in \Lambda$. Let $ Z \coloneqq \cup  Z_i$, and let $\iota_R:  Z \hookrightarrow X$ be the closed embedding. Then $z$ corresponds to a cycle $z^\sharp = \sum a_i Z_i$ on $X$ supported on $Z$.
Let us write $S $ for the largest unramified extension of $R$ in $\overline K$, and consider the base change $\iota_S: Z_S \to X_S$. There is a natural cycle class $[z^\sharp] \in H^{2d} (X_S, \iota_{S!}\iota_S^! \Lambda(d)).$

The adjunction map ${\Lambda} \to R\psi\Lambda$ factors through $M_0R\psi{\Lambda}$ \cite[\S2.2]{MR1744955}. For each $i \geq 0$, we let $F_i\in D^+(X_{\overline k}, \Lambda)$  be the cone of the composite  $\iota_{S!}\iota_S^! \Lambda|_{X_{\overline k}} \to \Lambda \to M_i R\psi \Lambda$. If $X$ has dimension $n$, then because  $M_nR\psi \Lambda = R\psi\Lambda$, $F_n$ agrees with the sheaf denoted $F$ in \cite[p. 1427]{MR3941496}. Since the map $\iota_{S!}\iota_S^!\Lambda|_{X_{\overline k}}\to M_i R\psi\Lambda$ is compatible with the trivial action of $T-1 $ on $\iota_{S!}\iota_S^!\Lambda$, and the map $(T-1) $ sends $M_i R\psi\Lambda $ into $M_{i - 2}R\psi\Lambda$,  one gets a canonical lift $(T-1): F_i \to M_{i-2} R\psi\Lambda$ for all $i \geq 0$.

\begin{lemma}\label{lem:F_i formula for potential}
    Let $i \geq 0$ be such that $[z^\sharp] \in H^{2d}(X_{\overline k}, \iota_{S!}\iota_S^!  \Lambda(d)|_{X_{\overline k}})$ has trivial image in $H^{2d}(X_{\overline k}, M_i R\psi\Lambda(d))$, and let $\widetilde z\in H^{2d-1}(X_{\overline k}, F_i(d))$ be any preimage from the exact sequence
    $$H^{2d-1}(X_{\overline k}, F_i(d)) \to H^{2d}(X_{\overline k}, \iota_{S!}\iota_S^!  \Z_\l(d)|_{X_{\overline k}}) \to H^{2d}(X_{\overline k}, M_i R\psi\Lambda(d)).$$ Then $$\AJ(z) (T) \in\frac{H^{2d-1} (X_{\overline K}, \Lambda(d))}{ (T-1)H^{2d-1} (X_{\overline K}, \Lambda(d))}$$ is the image of $(T-1) \widetilde z \in H^{2d-1}(X_{\overline k}, M_{i-2} R\psi\Lambda(d))$ under the natural map \begin{equation*}
        \begin{split}
            H^{2d-1}(X_{\overline k}, M_{i-2} R\psi\Lambda(d)) &\to M_{i - 2} H^{2d-1}(X_{\overline k}, R\psi\Lambda(d)) = M_{i - 2} H^{2d-1}(X_{\overline K}, \Lambda(d))\\ &\hspace{-1cm}\to \frac{M_{i-2}H^{2d-1}(X_{\overline K}, \Lambda(d))}{(T-1) H^{2d-1} (X_{\overline K}, \Lambda(d)) \cap M_{i-2} H^{2d-1} (X_{\overline K}, \Lambda(d))} \hookrightarrow \frac{H^{2d-1} (X_{\overline K}, \Lambda(d))}{ (T-1)H^{2d-1} (X_{\overline K}, \Lambda(d))}.
        \end{split}
    \end{equation*} 
\end{lemma}
\begin{proof}
    We have the commutative diagram with exact rows, where the bottom two rows are \cite[(2.4.5)]{MR3941496}:

    \begin{adjustbox}{max width=\textwidth}
    \begin{tikzcd}
       H^{2d-1}(X_{\overline k}, M_i R\psi\Lambda(d)) \arrow[r]\arrow[d] & H^{2d-1}(X_{\overline k}, F_i(d)) \arrow[r]\arrow[d] & H^{2d}(X_{\overline k}, \iota_{S!}\iota_S^! \Lambda(d)|_{X_{\overline k}}) \arrow[r]\arrow[d, equals] & H^{2d}(X_{\overline k}, M_i R\psi\Lambda(d))\arrow[d] \\
        H^{2d-1}(X_{\overline k}, R\psi\Lambda(d)) \arrow[r]\arrow[d, equals] & H^{2d-1}(X_{\overline k}, F(d)) \arrow[r]\arrow[d] & H^{2d}(X_{\overline k}, \iota_{S!}\iota_S^! \Lambda(d)|_{X_{\overline k}}) \arrow[r]\arrow[ d] & H^{2d}(X_{\overline k}, R\psi\Lambda(d)) \arrow[d, equals]\\
     H^{2d-1}(X_{\overline K}, \Lambda(d)) \arrow[r,hook] & H^{2d-1}((X \setminus Z)_{\overline K} , \Lambda(d)) \arrow[r]& H^{2d}(X_{\overline K}, \iota_{S!}\iota^!_S \Lambda(d)|_{X_{\overline K}}) \arrow[r]& H^{2d}(X_{\overline K}, \Lambda(d)).
    \end{tikzcd}
    \end{adjustbox}
    
Now
    $\AJ(z)(T)$ can be computed as follows: let $[z]\in H^{2d}(X_{\overline K}, \iota_{S!}\iota^!_S \Lambda(d)|_{X_{\overline K}})$ be the natural class; it lies in the kernel of the map to $H^{2d}(X_{\overline K}, \Lambda(d))$, so we can pick a preimage $z' \in H^{2d-1}((X \setminus Z)_{\overline K} , \Lambda(d)) $. Since $[z]$ is $G_K$-invariant, $(T-1)z'$ lies in  $H^{2d-1}(X_{\overline K}, \Lambda(d)) $, and this gives the value of $\AJ (z)(T)$. It is well-defined modulo $(T-1) H^{2d-1}(X_{\overline K}, \Lambda(d)) $. 

    In the setting of the lemma, we choose $z'$ to be the image of $\widetilde z$ under the vertical maps. Since the diagram is all compatible with the action of $T$, the lemma follows.
    \end{proof}

\begin{lemma}\label{lem:further potential lemma}
    In the situation of Lemma \ref{lem:F_i formula for potential}, suppose we can take $i = 1$, and let $\llbracket z^\sharp\rrbracket \in H^{2d}(X^{(0)}, \Lambda(d))$ denote the image of $[z^\sharp]$ under the natural map $H^{2d} (X_{\overline k}, \iota_{S!} \iota_S^! \Lambda(d)|_{X_{\overline k}}) \to H^{2d} (X_{\overline k}, \Lambda(d)) \to H^{2d} (X^{(0)}, \Lambda(d))$. 
\begin{enumerate}
    \item There is $x \in E_1^{-1, 2d}(d) = H^{2d-1}(X, \gr_1 R\psi\Lambda(d))$ such that $\mathrm d_1^{-1, 2d} (x) \in H^{2d}( X, \gr_0 R\psi\Lambda(d))  = E_1^{0, 2d}(d)$ coincides with the class of  $
\llbracket z^\sharp \rrbracket \in \H[d]{2d}{0}\subset H^{2d}( X, \gr_0 R\psi\Lambda(d))$. Fix any such $x$.
\item The image of $\AJ (z)(T)$ in $$\frac{M_{-1}H^{2d-1}(X, M_{/-2} R\psi\Lambda(d))}{(T-1) H^{2d-1}(X, M_{1/-1} R\psi\Lambda(d))}$$ coincides with the image of $t_\l(T) \mu(x) \in E_1^{1, 2d-2}(d)$ under the natural edge map $$E_1^{1, 2d-2}(d) \twoheadrightarrow M_{-1}H^{2d-1}(X, M_{/-2}R\psi\Lambda(d)).$$ 

\end{enumerate}

\end{lemma}
\begin{proof}
    Consider the tautological diagram with exact rows:

\adjustbox{scale = 0.8, left}{    \begin{tikzcd}
               H^{2d-1}(X_{\overline k}, M_1R\psi\Lambda(d)) \arrow[r]\arrow[d] & H^{2d-1}(X_{\overline k}, F_1(d)) \arrow[r]\arrow[d] & H^{2d}(X_{\overline k}, \iota_{S!}\iota_S^! \Lambda(d)|_{X_{\overline k}}) \arrow[r]\arrow[d] & H^{2d}(X_{\overline k}, M_1 R\psi\Lambda(d))\arrow[d, equals] \\
        H^{2d-1}(X_{\overline k}, M_1R\psi\Lambda(d)) \arrow[r]\arrow[d, equal] & H^{2d-1}(X_{\overline k}, \gr_1 R\psi\Lambda(d)) \arrow[r]\arrow[d] & H^{2d}(X_{\overline k}, M_0R\psi\Lambda(d)) \arrow[r]\arrow[ d] & H^{2d}(X_{\overline k}, M_1R\psi\Lambda(d)) \arrow[d]\\
        H^{2d-1}(X_{\overline k}, M_{1/-1} R\psi\Lambda(d)) \arrow[r] & H^{2d-1}(X_{\overline k}, \gr_1 R\psi\Lambda(d)) \arrow[r] & H^{2d}(X_{\overline k}, \gr_0 R\psi\Lambda(d)) \arrow[r] & H^{2d}(X_{\overline k}, M_{1/-1} R\psi\Lambda(d)) 
    \end{tikzcd}
}
Let $[z^\sharp]'\in H^{2d}(X_{\overline k}, \gr_0 R\psi\Lambda(d))$ denote the image of 
$[z^\sharp]$ under the third column of vertical maps.
We claim this 
coincides with the class of $\llbracket z^\sharp\rrbracket \in H^{2d}( X^{(0)}, \Lambda(d))$. Indeed, because  $T = 1$ on $\iota_{S!}\iota_S^! \Lambda$, $[z^\sharp]'$ lies in the kernel of the monodromy operator  $H^{2d}(X, \gr_0 R\psi\Lambda(d))\to H^{2d}(X, \gr_{-2}  R\psi\Lambda(d))$, and this kernel is exactly $\H[d]{2d}{0}$, hence $[z^\sharp]'\in \H[d]{2d}{0}$ and the claim follows.

Hence one $x$ as in the lemma is the image of $\widetilde z$ (from Lemma \ref{lem:F_i formula for potential}) under the second column of vertical maps. Combining  Lemma \ref{lem:F_i formula for potential} with Proposition \ref{prop:action of monodromy}, this $x$ has the desired compatibility with $\AJ(z)(T)$. 
    We now check the independence of the choice of $x$. Let $x'\in E_1^{-1, 2d}(d)$ be another element with the same property. Then $x - x'$ lies in the image of $H^{2d-1}(X, M_{1/-1} R\psi\Lambda(d))$, so $(T-1) (x- x')$ lies in $(T - 1) H^{2d-1}(X, M_{1/-1} R\psi\Lambda(d))$.
\end{proof}

Now we will give a cleaner final statement under some additional hypotheses. First, the following lemma will be useful. 

\begin{lemma}\label{lem:interpret_degeneration}
   Fix integers $i, j$. Then the following are equivalent:
    \begin{enumerate}
        \item $\mathrm d_r^{-j, i + j}: E_r^{-j, i + j} \to E_r^{-j +r, i + j - r +1}$ is zero for all $r \geq 2$.
        \item  $\im \left(H^i(X_{\overline k}, M_j R\psi\Lambda) \to H^i (X_{\overline k}, \gr_jR\psi\Lambda)\right) = \im \left(H^i(X_{\overline k}, M_{j/j - 2} R\psi\Lambda) \to H^i (X_{\overline k}, \gr_jR\psi\Lambda)\right).$
    \end{enumerate}
    Similarly, the following are equivalent:
    \begin{enumerate}
        \item $\mathrm d_r^{-j - r, i + j + r-1}: E_r^{-j -r, i + j + r-1} \to E_r^{-j, i + j}$ is zero for all $ r\geq 2$. 
        \item $\ker\left(H^i(X_{\overline k}, \gr_jR\psi\Lambda) \to H^i (X_{\overline k}, M_{/j-1} R\psi\Lambda)\right) = \ker\left(H^i(X_{\overline k}, \gr_jR\psi\Lambda) \to H^i (X_{\overline k}, M_{j+1/j-1} R\psi\Lambda)\right).$
    \end{enumerate}

\end{lemma}
\begin{proof}
    It is not difficult to show, by the construction of the spectral sequence for a filtered complex, that \begin{align*}
        E_r^{-j, i-j} &= \frac{\im \left(H^i(X_{\overline k}, M_{j/j-r}R\psi\Lambda) \to H^i(X_{\overline k}, \gr_j R\psi\Lambda)\right)}{\ker\left(H^i(X_{\overline k}, \gr_j R\psi\Lambda)\to H^i(X_{\overline k}, M_{j + r - 1/j-1}R\psi\Lambda)\right)},\\
        \ker \mathrm d_r^{-j, i-j} &= \frac{\im \left(H^i(X_{\overline k}, M_{j/j-r-1}R\psi\Lambda) \to H^i(X_{\overline k}, \gr_j R\psi\Lambda)\right)}{\ker\left(H^i(X_{\overline k}, \gr_j R\psi\Lambda)\to H^i(X_{\overline k}, M_{j + r - 1/j-1}R\psi\Lambda)\right)},\\
        \im \mathrm d_r^{-j-r, i-j+ r - 1} &= \frac{\ker \left(H^i(X_{\overline k}, \gr_j R\psi\Lambda) \to H^i(X_{\overline k}, M_{j + r/j-1} R\psi\Lambda)\right)}{\ker\left(H^i(X_{\overline k}, \gr_j R\psi\Lambda)\to H^i(X_{\overline k}, M_{j + r - 1/j-1}R\psi\Lambda)\right)}.\\
    \end{align*}
    The lemma follows from this. 
\end{proof}

\begin{cor}\label{cor:kernels appear early}
    Suppose given  integers $i$ and $j_0$ such that $d_r^{-j-r, i +j + r -1}: E_r^{-j-r, i+j+r-1} \to E_r^{-j, i+j}$ is zero for all $ r\geq 2$ and $j \leq j_0$. Then 
    $$\ker \left(H^i(X_{\overline k}, M_{j_0} R\psi\Lambda) \to H^i(X_{\overline k}, R\psi\Lambda)\right) = \ker\left(H^i(X_{\overline k}, M_{j_0} R\psi\Lambda) \to H^i(X_{\overline k}, M_{j_0+1}R\psi\Lambda)\right).$$
\end{cor}
\begin{proof}
    We will show by induction on $j \leq j_0$ that 
        \begin{equation}\label{eq:inductive step for kernels appear early}\ker \left(H^i(X_{\overline k}, M_{j} R\psi\Lambda) \to H^i(X_{\overline k}, R\psi\Lambda)\right) = \ker\left(H^i(X_{\overline k}, M_{j} R\psi\Lambda) \to H^i(X_{\overline k}, M_{j+1}R\psi\Lambda)\right).\end{equation}
For the base case, take $j$ small enough that $M_{j} R\psi\Lambda = 0$, and then (\ref{eq:inductive step for kernels appear early}) holds trivially.  
For the inductive step, we assume (\ref{eq:inductive step for kernels appear early}) holds for all $ j-1$ with $j \leq j_0$, and prove it for $j$.  Consider the commutative diagram where the middle row- is exact:

\begin{center}
\begin{tikzcd}
    & H^{i}(X_{\overline k}, M_j R\psi\Lambda) \arrow[d, "\beta"]\arrow[r, "\alpha"] & H^{i}(X_{\overline k}, \gr_j R\psi\Lambda) \arrow[d, "\gamma"] \\ 
    H^{i}(X_{\overline k}, M_{j-1} R\psi\Lambda) \arrow[r, "\delta"] & H^{i}(X_{\overline k}, M_{j+1} R\psi\Lambda) \arrow[r]\arrow[d, "\nu"] & H^{i}(X_{\overline k}, M_{j+1/j-1} R\psi\Lambda)\arrow[d, "\rho"] \\
    & H^{i}(X_{\overline k}, R\psi\Lambda) \arrow[r] & H^{i}(X_{\overline k}, M_{/j-1} R\psi\Lambda).
\end{tikzcd}
\end{center}
Given a class $c\in H^{i}(X_{\overline k}, M_j R\psi\Lambda)$ with $\nu\circ \beta(c) = 0$, we see that $\alpha(c) \in \ker (\rho\circ \gamma) = \ker \gamma$ by  the second part of Lemma \ref{lem:interpret_degeneration}. Hence $\beta(c) = \delta(d)$ for some $d\in H^{i}(X_{\overline k}, M_{j - 1}R\psi\Lambda)$. Then $\nu(\delta(d)) = 0$, which implies by the inductive hypothesis that $\delta(d) = 0$. Hence $\beta(c) = 0$, as desired. 
\end{proof}
To state the next theorem, recall the induced filtration
\begin{equation}
        M_\bullet H^1(I_K, H^{2d-1}(X_{\overline k}, \Lambda(d))) = \im\left(H^1(I_K, M_\bullet  H^{2d-1}(X_{\overline k}, \Lambda(d)))\to H^1(I_K,  H^{2d-1}(X_{\overline k}, \Lambda(d))\right).
\end{equation}
\begin{thm}\label{thm:conclusion of abstract WSS}
Let $z\in \CH^d(X_K, \Lambda)$ be cohomologically trivial, and let $\llbracket z^\sharp\rrbracket$ be as in Lemma \ref{lem:further potential lemma}.
    Assume:
    \begin{enumerate}
\item The maps $d_r^{-p-r, 2d+ p + r-1}: E_r^{-p- r, 2d+p+r -1} \to E_r^{-p, 2d+p}$ are 0 for all $r\geq 2$ and $ p\leq 0$.  
\item We have $E_2^{-i, 2d-1+i} = E_\infty^{-i, 2d-1+i}$ for $i =-1, 1$. 
        \item The map $(T-1): E_\infty^{-i, 2d-1+i} \to E_\infty^{-i+2, 2d - 3 + i}$ is injective for all $i > 1$.
    \end{enumerate}
    Then the class $\AJ (z)$ lies in $M_{-1}H^1(I_K, H^{2d-1}(X_{\overline K} , \Lambda(d)))$. Moreover, we have $$\gr_{-1}H^1(I_K, H^{2d-1}(X_{\overline K} , \Lambda(d))) \cong \frac{E_2^{1, 2d-2}(d-1)}{(T-1) E_2^{-1,2d}(d-1)}, $$
and the image of $\AJ (z)$ under this isomorphism is $\mu(x)$, where $x\in E_1^{-1, 2d}(d) $ is any element (one exists) satisfying $$\mathrm d_1^{-1, 2d} (x) = \llbracket z^\sharp\rrbracket \in H^{2d}(X^{(0)}, \Lambda(d)) \subset H^{2d}( X, \gr_0 R \psi \Lambda(d)) = E_1^{0, 2d}(d),$$
and $\mu$ is the monodromy map $E_1^{-1, 2d}(d) \xrightarrow[\sim]{\mu} E_1^{1, 2d-2}(d-1)$.
\end{thm}
\begin{proof}
Note that we can take $i = 1$ in Lemma \ref{lem:F_i formula for potential}: indeed, $[z^\sharp] \in H^{2d}(X_{\overline k}, \iota_{S!}\iota_S^! \Lambda(d)|_{X_{\overline k}})$ has trivial image in $H^{2d}(X_{\overline k}, R \psi \Lambda(d))$ since $z$ is cohomologically trivial, so its image in $H^{2d}(X_{\overline k}, M_1R\psi\Lambda(d))$ also vanishes by Corollary \ref{cor:kernels appear early} and assumption (1). Thus we have $\AJ (z) \in M_{-1} H^1(I_K, H^{2d-1}(X_{\overline K}, \Lambda(d)))$. 
Next, note that by Lemma \ref{lem:inertia coh is simple},    we have 
   \begin{align*}
       \gr_{-1}H^1(I_K, H^{2d-1}(X_{\overline K} , \Lambda(d))) &\cong\\
       &\hspace{-2cm}\frac{M_{-1} H^{2d-1}(X_{\overline K}, \Lambda(d-1))}{(T-1) H^{2d-1}(X_{\overline K}, \Lambda(d-1)) \cap M_{-1} H^{2d-1}(X_{\overline K}, \Lambda(d-1)) + M_{-2} H^{2d-1}(X_{\overline K}, \Lambda(d-1))}
   \end{align*}
   with the isomorphism induced by $c\mapsto t_\l(T)^{-1} c(T)$. 
For $\phi \in M_i H^{2d-1}(X_{\overline K}, \Lambda(d-1))$ with $i > 1$, note that $$(T-1) \phi \in M_{i-3 }H^{2d-1}(X_{\overline K}, \Lambda(d-1))\implies \phi \in M_{i - 1} H^{2d-1}(X_{\overline K}, \Lambda(d-1))$$ by assumption (3), as $\gr_{i} H^{2d-1}(X_{\overline K}, \Lambda(d-1)) = E_\infty^{-i, 2d-1 +i}$. It follows that 
$$(T-1) H^{2d-1}(X_{\overline K}, \Lambda(d-1)) \cap M_{-1} H^{2d-1}(X_{\overline K}, \Lambda(d-1)) = (T-1) M_1 H^{2d-1}(X_{\overline K}, \Lambda(d-1)).$$ 
Hence 
   \begin{align*}
       \gr_{-1}H^1(I_K,  H^{2d-1}(X_{\overline K}, \Lambda(d-1))) &= \frac{M_{-1}  H^{2d-1}(X_{\overline K}, \Lambda(d-1))}{(T-1) M_1  H^{2d-1}(X_{\overline K}, \Lambda(d-1)) + M_{-2}  H^{2d-1}(X_{\overline K}, \Lambda(d-1))} \\
       &= \frac{\gr_{-1}  H^{2d-1}(X_{\overline K}, \Lambda(d-1))}{(T-1) \gr_1 H^{2d-1}(X_{\overline K}, \Lambda(d-1))} \\
       &= \frac{E_\infty^{1,2d - 2}(d-1)}{(T-1)E_\infty^{-1, 2d}(d-1)}  = \frac{E_2^{1,2d-2}(d-1)}{(T-1)E_2^{-1, 2d}(d-1)} ,
   \end{align*}
   where in the last line we are using assumption (2). 

   Now in light of Lemma \ref{lem:further potential lemma}, it remains to show that the natural map 
\begin{equation}\label{eq:diffreent gross quotients injective}
    \frac{M_{-1}  H^{2d-1}(X_{\overline K}, \Lambda)}{(T-1) M_1  H^{2d-1}(X_{\overline K}, \Lambda) + M_{-2}  H^{2d-1}(X_{\overline K}, \Lambda)} \to \frac{M_{-1}H^{2d-1}(X_{\overline k}, M_{/-2}R\psi\Lambda)}{(T-1) H^{2d-1}(X_{\overline k}, M_{1/-1}R\psi\Lambda)}   
   \end{equation}
   is injective. Indeed, by the commutative diagram
   \begin{center}
       \begin{tikzcd}
         H^{2d-1}(X_{\overline k}, M_{1/{-1}} R\psi\Lambda) \arrow[r, "T-1"] \arrow[d]& H^{2d-1}(X_{\overline k}, M_{-1/-3} R\psi\Lambda) \arrow[d] \\
         H^{2d-1}(X_{\overline k}, \gr_1 R\psi\Lambda) \arrow[r, "T-1"] & H^{2d-1}(X_{\overline k}, \gr_{-1} R\psi\Lambda) \arrow[r] & H^{2d-1}(X_{\overline k}, M_{/-2}R\psi\Lambda),
       \end{tikzcd}
   \end{center}
   combined with the first part of Lemma \ref{lem:interpret_degeneration} and assumption (2) for $i = 1$, 
   the target of (\ref{eq:diffreent gross quotients injective})
is identified with
$$\frac{M_{-1}  H^{2d-1}(X_{\overline k}, M_{/-2}R\psi\Lambda)}{(T-1) M_1H^{2d-1}(X_{\overline k}, R\psi\Lambda)}.$$
Thus the injectivity of (\ref{eq:diffreent gross quotients injective}) follows from  the exactness of
$$H^{2d-1}(X_{\overline k}, M_{-2} R\psi\Lambda) \to H^{2d-1}(X_{\overline k}, R\psi\Lambda) \to H^{2d-1}(X_{\overline k}, M_{/-2} R\psi\Lambda).$$
   \end{proof}

\section{Roadmap to the proof}\label{sec:roadmap to the proof}

We are now ready to begin the proof of Theorem \ref{thm:precise main theorem intro} for strictly semistable curves. Without loss of generality (by passing to the strict Henselization of $R$), we will now restrict to the case that $k$ is separably closed.

The roadmap for the proof is as follows. In \S\ref{sec:good model of the triple product}, we describe a strictly semistable model $X$ for $C_K^3$ and its special fiber. In the subsequent sections, we study the corresponding weight spectral sequence, with two goals in mind: first, to check all of the hypotheses of Theorem \ref{thm:conclusion of abstract WSS}; and second, to explicitly describe  the terms $E_2^{1, 2d-2} $ and $E_2^{-1, 2d}$ appearing therein, where $d = 2$ is the codimension of the modified diagonal cycle on $C_K^3$. To achieve these goals, we first write down explicit coordinates for the $E_1$ page of the weight spectral sequence in \S\ref{sec: coordinates}, then compute the boundary maps with respect to those coordinates in \S\ref{sec:boundary maps in coordinates}. In \S\ref{sec:E2}, we use these coordinates to compute $E_2^{1,2}$ and $E_2^{-1, 4}$, and in \S\ref{sec: degeneracy at E_2}, we check the hypotheses of Theorem \ref{thm:conclusion of abstract WSS}. 
Finally, in \S\ref{sec:preimage}, we make an explicit choice of $x$ as in the statement of Theorem \ref{thm:conclusion of abstract WSS}, leading finally to the proof of Theorem \ref{thm:precise main theorem intro}. 

\section{A semistable model of $C_K^3$}\label{sec:good model of the triple product}

Let $\Gamma = (\mathcal V, \mathcal E)$ be the dual graph of the special fiber $C_k$. As in \S\ref{subsec:notation for the dual graph}, we fix an ordering of $\mathcal V$; this induces the lexographic ordering on irreducible components of the special fiber of $C^3$. 
Let $X$ denote the scheme over $R$ obtained by blowing up $C^3$ along the first irreducible component of the special fiber, then along the strict transform of the second component, etc. in the lexocographic ordering. By \cite[Proposition 6.11]{GrossSchoen}, 
the scheme $X$ is strictly semistable.
The following is a more explicit version of the discussion following \emph{loc.\,cit.}
\begin{prop}\label{prop:describe irreducible components as blowups}
   The irreducible components of $X_k$ are indexed as $X_{v_1v_2v_3}$, where $X_{v_1v_2v_3}$ is the blowup of $ C_{v_1} \times C_{v_2} \times C_{v_3}$ obtained as follows. 
   \begin{enumerate}
       \item For each triple $\alpha_1\alpha_2\alpha_3\in \mathcal E^3$ with either $s(\alpha_i) = v_i\, \forall i$ or $t(\alpha_i) = v_i\, \forall i$, blow up the locus $\alpha_1 \times \alpha_2\times \alpha_3 \in C_{v_1} \times C_{v_2} \times C_{v_2}$. 
       \item For each pair $(\alpha_1, \alpha_2) \in \mathcal E^2$ with either $s(\alpha_i) = v_i$ for both $i = 1,2$ or $t(\alpha_i) = v_i$ for both $i = 1,2$, blow up the strict transform of the locus $\alpha_1 \times \alpha_2 \times C_{v_3} \subset C_{v_1} \times C_{v_2} \times C_{v_3}$. 
       \item For each pair $(\alpha_2, \alpha_3) \in \mathcal E^2$ with either $s(\alpha_i) = v_i$ for both $i = 2,3$ or $t(\alpha_i) = v_i$ for both $i = 2,3$, blow up the strict transform of the locus $C_{v_1} \times \alpha_2 \times \alpha_3 \subset C_{v_1} \times C_{v_2} \times C_{v_3}$. 
       \item For each pair $(\alpha_1, \alpha_3) \in \mathcal E^2$ with either $s(\alpha_i) = v_i$ for both $i = 1,3$ or $t(\alpha_i) = v_i$ for both $i = 1,3$, blow up the strict transform of the locus $\alpha_1 \times C_{v_2} \times \alpha_3 \subset C_{v_1} \times C_{v_2} \times C_{v_3}$.
   \end{enumerate}
   Moreover, the intersection  $X_{v_1v_2v_3} \cap X_{w_1w_2w_3}$ inside $X_{v_1v_2v_3}$ is described as follows:
   \begin{enumerate}
       \item If $v_i \neq w_i $ for all $i$, then the intersection is only supported above $\alpha_1\times\alpha_2 \times \alpha_3\in C_{v_1} \times C_{v_2} \times C_{v_3}$ with either $s(\alpha_i) = v_i$ and $t(\alpha_i) = w_i$ for all $i$; or $t(\alpha_i) = v_i$ and $s(\alpha_i) = w_i$ for all $i$. In this case, the intersection is the strict transform under the blowups from (2)-(4) of the exceptional divisor of the first blowup at $\alpha_1\times\alpha_2\times \alpha_3$.
\item If $v_1 \neq w_1$ and $v_2\neq w_2$ but $v_3 = w_3$, then the intersection is only supported above $\alpha_1\times \alpha_2\times C_{v_3}$ with either $t(\alpha_i) = v_i$ and $s(\alpha_i) = w_i$ for  $i=1,2$, or $s(\alpha_i) = v_i$ and $t(\alpha_i) = w_i$ for $i = 1, 2$. In this case, the local component of the intersection is the exceptional divisor of the second blowup at $\alpha_1 \times\alpha_2 \times C_{v_3}$. Likewise, the cyclic permutations of this property hold when $v_i = w_i$ for exactly one $1\leq i \leq 3$. 
\item If $v_1\neq w_1$ but $v_2 = w_2$ and $v_3 = w_3$, the intersection $X_{v_1 v_2v_3} \cap X_{v_1v_2 w_3}\subset X_{v_1v_2 v_3}$ is simply the strict transform of $(C_{v_1}\cap C_{w_1})\times C_{v_2} \times C_{v_3}  \subset C_{v_1}\times C_{v_2} \times C_{v_3} $.  Likewise, the cyclic permutations of this property hold when $v_i = w_i$ for exactly two $1\leq i \leq 3$.
   \end{enumerate}
\end{prop}
\begin{proof}

Let us first understand the local behavior of $X$ above the ``worst points'' of $C^3$, i.e. those lying over $\alpha_1\times \alpha_2\times \alpha_3$ for $\alpha_i \in \mathcal E$. 
Locally near $\alpha_i$, $C$ has the form $\Spec R[x_i, y_i]/(x_i y_i - \pi)$, where $C_{s(\alpha_i)}$ is $V(x_i)$ and  $C_{t(\alpha_i)}$ is $V(y_i)$. 
Then locally near $\alpha_1\times\alpha_2\times \alpha_3$, 
$C^3$ has the form $$\Spec R[x_1, y_1, x_2, y_2, x_3, y_3]/ (x_1 y_1 - \pi, x_2y_2 - \pi, x_3y_3 - \pi).$$ We must blow up the locus $V(x_1, x_2, x_3)$, then the strict transform of the locus $V(x_1, x_2, y_3)$, etc., until finally we blow up the strict transform of $V(y_1, y_2, y_3)$. This can be computed quite explicitly, as we now explain.

First, the blowup along $V(x_1, x_2, x_3)$ has three charts $$\mathcal U_i = \Spec R[x_i, y_i, t_{ji}, y_j]_{j \neq i}/\left( x_i y_i -\pi,t_{ji} y_j - y_i \colon j \neq i \right).$$ The map  $\mathcal U_i \to C^3$ is given by $x_j \mapsto t_{ji} x_i$, and the transition charts between $\mathcal U_i$ and $\mathcal U_{i'}$ are given by $t_{ji'} = t_{ji} \cdot t_{i'i}^{-1} $.

Without loss of generality, let us focus on the chart $\mathcal U_1$, and simplify the description slightly to $$\Spec R[x_1, t_{21}, t_{31}, y_2, y_3] / (t_{21}y_2 - t_{31} y_3, x_1t_{21}y_2 - \pi).$$ The next three blowups we are called upon to do are along the strict transforms of $V(x_1, x_2, y_3)$, $V(x_1, y_2, x_3)$, and $V(x_1, y_2, y_3)$, which do not meet $\mathcal U_1$. Continuing, we should next blow up along the strict transform of $V(y_1, x_2, x_3)$ -- this is $V(t_{21}, t_{31})$. We obtain two charts: $\mathcal U_{321}$ is the spectrum of $R[x_1, t_{21}, t_{32}, y_3]/ (x_1 t_{21} t_{32} y_3- \pi)$, with the map to $\mathcal U_1$ given by $y_2 \mapsto t_{32} y_3$ and $t_{31} \mapsto t_{32} t_{21}$; and $\mathcal U_{231}$, which is the spectrum of $R[x_1, t_{31}, t_{23}, y_2]/ (x_1t_{31} t_{23} y_2 - \pi)$, with the map to $\mathcal U_1$ given by $y_3\mapsto t_{23} y_2$ and $t_{21} \mapsto t_{23} t_{31}$. 
Note that, in $\mathcal U_{321}$,  $V(x_1)$ is the exceptional divisor over $V(x_1, x_2, x_3)= C_{s(\alpha_1)} \times C_{s(\alpha_2)} \times C_{s(\alpha_3)}$; $V(t_{21})$ is the exceptional divisor over $V(y_1, x_2, x_3) = C_{t(\alpha_1)} \times C_{s(\alpha_2)} \times C_{s(\alpha_3)}$; $V(s_{32})$ is the strict transform of $V(y_1, y_2, x_3) = C_{t(\alpha_1)} \times C_{t(\alpha_2)} \times C_{s(\alpha_3)}$; and $V(y_3)$ is the strict transform of  $V(y_1, y_2, y_3) = C_{t(\alpha_1)} \times C_{t(\alpha_2)} \times C_{t(\alpha_3)}$. 
At this point, there are no more blowups performed in this chart. Repeating the process in all the charts, we see that $X$ is covered by 6 affine charts $\mathcal U_{ijk}$ with $ijk$ ranging over permutations of $\set{1,2,3}$. 
The chart $\mathcal U_{ijk}$ is given by $\Spec R[x_k, t_{ij}, t_{jk}, y_i]/ (x_k t_{ij} t_{jk} y_i - \pi)$, and the map down to $C^3$
given by $x_j \mapsto t_{jk} x_k$; $x_i \mapsto t_{ij} t_{jk} x_k$; $y_j \mapsto t_{ij} y_i$; $y_k \mapsto t_{jk} t_{ij} y_i$.
The transition maps are given by the rules $t_{ij} t_{jk} = t_{ik}$ and $t_{ij} = t_{ji}^{-1}$, and the exceptional divisors in $\mathcal U_{ijk}$ are $V(x_k)$ and $V(t_{jk})$. 

Now let us analyze the irreducible components of the special fiber of $X$ in this neighborhood. First, the component $V_{s(\alpha_1) s(\alpha_2) s(\alpha_3)}$ lying over $C_{s(\alpha_1)} \times C_{s(\alpha_2)} \times C_{s(\alpha_3)}$ is given in the chart $\mathcal U_{ijk}$ by $x_k = 0$. In other words, as a scheme our neighborhood in $V_{s(\alpha_1) s(\alpha_2) s(\alpha_3)}$  is covered by charts $\overline{\mathcal U_{ijk}} = \Spec k[t_{ij}, t_{jk}, y_i]$ with transition maps given by the rules $t_{ij} t_{jk} = t_{ik}$ and $t_{ij} = t_{ji}^{-1}$. One checks by hand that this is exactly the blowup of $\Spec k[y_1, y_2, y_3]$ first at $V(y_1, y_2, y_3)$, and then at the strict transforms of $V(y_1, y_2)$, $V(y_2, y_3)$, and $V(y_1, y_3)$ (which don't meet after the first blowup). 

Next, the component $V_{t(\alpha_1) s(\alpha_2) s(\alpha_3)}$ lying over $C_{t(\alpha_1) \times s(\alpha_2)\times s(\alpha_3)}$ lies only in the charts $\mathcal U_{321}$ and $\mathcal U_{231}$. It is given in these charts by $t_{21} = 0$ and $t_{31} = 0$, respectively. In other words, as a scheme our neighborhood in $V_{t(\alpha_1) s(\alpha_2) s(\alpha_3)}$ is covered by charts $\overline {\mathcal U_{321}} = \Spec k[x_1, t_{32}, y_3]$ and $\overline{\mathcal U_{231}} = \Spec k[x_1, t_{23}, y_2]$ with transition maps determined by $t_{23} = t_{32}^{-1}$. One checks by hand that this is exactly the blowup of $\Spec k[x_1, y_2, y_3]$ at $V(y_2, y_3)$. A similar story holds for the other permutations $V_{s(\alpha_1) t(\alpha_2) s(\alpha_3)}$ and $V_{s(\alpha_1) s(\alpha_2) t(\alpha_3)}$. 

The component $V_{t(\alpha_1) t(\alpha_2) s(\alpha_3)} $, i.e. the strict transform of $C_{t(\alpha_1)} \times C_{t(\alpha_2)} \times C_{s(\alpha_3)} = V(y_1, y_2, x_3)$,  lies only in the charts $\mathcal U_{312}$ and $\mathcal U_{321}$. It is given in these charts by $t_{31} = 0$ and $t_{32} = 0$, respectively. In other words, as a scheme our neighborhood in $V_{t(\alpha_1) t(\alpha_2) s(\alpha_3)} $ is covered by charts $\overline{\mathcal U_{312}} = \Spec k[t_{12}, x_2, y_3]$ and $\overline{\mathcal U_{321}} = \Spec k[t_{21}, x_1, y_3]$ with transition maps given by $t_{21} = t_{12}^{-1}$. One checks by hand that this is exactly the blowup of $\Spec k[x_1, x_2, y_3]$ at $V(x_1, x_2)$, and similarly for the other permutations $V_{t(\alpha_1) s(\alpha_2) t(\alpha_3)}$ and $V_{s(\alpha_1) t(\alpha_2) t(\alpha_3)}$. 

Finally, the component $V_{t(\alpha_1) t(\alpha_2) t(\alpha_3)}$, i.e. the strict transform of $C_{t(\alpha_1)} \times C_{t(\alpha_2)} \times C_{t(\alpha_3)} = V(y_1, y_2, y_3)$, meets all six charts. It is given in $\mathcal U_{ijk}$ by $y_i = 0$. In other words, as a scheme our neighborhood in $V_{t(\alpha_1) t(\alpha_2) t(\alpha_3)}$ is covered by charts $\overline{\mathcal U_{ijk}} = \Spec k[x_k, t_{ij}, t_{jk}]$ with transition maps given by the rules $t_{ij} t_{jk} = t_{ik}$ and $t_{ij} = t_{ji}^{-1}$. This is exactly the blowup of $\Spec k[x_1, x_2, x_3]$, first at $V(x_1, x_2, x_3)$, and then at the strict transforms of $V(x_1, x_2)$, $V(x_1, x_3)$, $V(x_2, x_3)$.

This gives the local behavior of $X$ above the worst points, and the local behavior near other points can be found by localizing the above calculations: for instance, above points of the form $\alpha_1 \times \alpha_2 \times v$ where $\alpha_i \in \mathcal E$ and $v$ is a nonsingular point, the local behavior can be found by restricting to the locus $x_3 \neq 0$ in the above discussion.  

Putting together all this information gives the claimed description of the irreducible components of $X$, and the intersection theory is also clear from the explicit charts above. 
\end{proof}
Note that, although we used the lexicographic ordering on the irreducible components of $C_k^3$ (which is not $S_3$-invariant) to construct $X$, the explicit calculations from the proof of Proposition \ref{prop:describe irreducible components as blowups} show the following. 
\begin{cor}\label{cor:S_3 extends to sst}
    The $S_3$ action on $C_K^3$ extends to $X$; in particular, the weight spectral sequence (\ref{eq:wss}) for $X$ is $S_3$-equivariant. 
\end{cor}

Also, Proposition \ref{prop:describe irreducible components as blowups} allows us to describe the strata $X^{(i)}$ from \S\ref{subsec:recollections on WSS}. For the rest of this section, $\P^n$ always refers to projective space over $k$. 
\begin{prop}\label{prop:describe strata}
    \begin{enumerate}
        \item The irreducible components of $X^{(0)}$ are the components $X_{v_1v_2v_3}$ defined in Proposition \ref{prop:describe irreducible components as blowups}.
        \item The irreducible components of $X^{(1)}$ have the following forms:
        \begin{itemize}
            \item The stratum $E(\alpha\beta\gamma)$, for $\alpha,\beta,\gamma\in \mathcal E$, which is the unique  component of $ X_{s(\alpha)s(\beta)s(\gamma)} \cap X_{t(\alpha)t(\beta)t(\gamma)}$ lying over $\alpha\times\beta\times \gamma$.   The stratum $E(\alpha\beta\gamma)$ is isomorphic to $\P^2$ blown up at 3 noncollinear points, which we will write as $\widetilde{\P}^2$.
            \item The stratum  $E(v\alpha\beta)$,  for $v\in \mathcal V$ and $\alpha,\beta\in \mathcal E$, which is the unique component of $X_{vs(\alpha)s(\beta)} \cap X_{vt(\alpha)t(\beta)}$ lying over $C_v \times \alpha\times \beta$.  The stratum $E(v\alpha\beta)$ is isomorphic to $C_v \times \P^1$. Likewise for cyclic permutations. 
            \item The stratum 
            $D(v_1v_2 \alpha)$ for $v_1, v_2\in \mathcal V$ and $\alpha\in \mathcal E$, which is the unique component of 
            $X_{v_1v_2s(\alpha)} \cap X_{v_1v_2t(\alpha)}$ lying over $C_{v_1} \times C_{v_2} \times \alpha$.   The stratum $D(v_1 v_2\alpha)$ is isomorphic to $C_{v_1}\times C_{v_2}\times \alpha$ blown up at those points $\beta_1\times \beta_2\times \alpha$ where $s(\beta_i) = v_i$ for $i = 1,2$, or where $t(\beta_i) = v_i$ for $i = 1,2$. Likewise for cyclic permutations. 
        \end{itemize}
        \item The irreducible components of $X^{(2)}$ have the following forms:
        \begin{itemize}
            \item The stratum
            $[sst]_{\alpha\beta\gamma} $ for $\alpha, \beta,\gamma\in \mathcal E$, which is the unique component of $X_{s(\alpha)s(\beta)s(\gamma)} \cap X_{t(\alpha) t(\beta)t(\gamma)} \cap X_{s(\alpha) s(\beta) t(\gamma)}$ lying over $\alpha\times \beta\times \gamma$. The stratum $[sst]_{\alpha\beta\gamma}$ is isomorphic to $\P^1$. Similarly for $[stt]$ 
            and any cyclic permutations of those. 
            \item  The stratum $[st]_{v\alpha\beta}$ for $v\in \mathcal V$ and $\alpha,\beta\in \mathcal E$, which is the unique component of
              $X_{v s(\alpha) s(\beta)} \cap X_{v t(\alpha) t(\beta)} \cap X_{v s(\alpha) t(\beta)}$
                lying over $C_v\times \alpha\times \beta$. The stratum $[st]_{v\alpha\beta}$ is isomorphic to $C_v$.  Similarly for all $S_3$ permutations. 
 Note that $[st]_{v\alpha\beta}$ and $[ts]_{v\alpha\beta}$ are disjoint cycles of the form $C_v \times \pt$  on $E(v\alpha\beta) =  C_v \times \P^1$.
        \end{itemize}
        \item The irreducible components of $X^{(3)}$ have the following form:
        \begin{itemize}
            \item The stratum $[sst, stt]_{\alpha\beta\gamma}$ for $\alpha,\beta,\gamma\in \mathcal E$, which is the unique component of $X_{s(\alpha)s(\beta)s(\gamma)} \cap X_{t(\alpha) t(\beta)t(\gamma)} \cap X_{s(\alpha) s(\beta) t(\gamma)} \cap X_{s(\alpha) t(\beta)t(\gamma)}$ lying over $\alpha\times \beta$. We also have all $S_3$ permutations of these; so, for instance, we have $[tss, tst]_{\alpha\beta\gamma}$ but not $[tss, stt]_{\alpha\beta\gamma}$. 
        \end{itemize}
    \end{enumerate}
\end{prop}
\begin{proof}
These can all be deduced by explicit computation from Proposition \ref{prop:describe irreducible components as blowups}.
\end{proof}
Finally, we need some information about normal bundles to the strata considered above, which we give in the following three lemmas.
\begin{lemma}\label{lem:normal bundle identity}
Let $X$ be any strictly semistable scheme, and adopt the notation of \S\ref{subsec:recollections on WSS}. Fix two elements $i \neq j \in I$, and let $\mathcal N_i$ (resp. $\mathcal N_j$) be the normal bundle to $X_i \cap X_j$ inside $X_i$ (resp. $X_j$). Then we have
$$\mathcal N_j = - \mathcal N_i - \sum_{\l\neq i, j} \O( X_i \cap X_j \cap X_\l) \in \Pic (X_i \cap X_j).$$
\end{lemma}
\begin{proof}
Follows from the fact that $\sum_{i\in I} X_i$ is a principal divisor on the regular scheme $X$. 
\end{proof}

\begin{lemma}\label{lem:normal bundles for the E(abg)}
    Let $\alpha, \beta, \gamma\in \mathcal E$. Then when $E(\alpha\beta\gamma)$ is identified with the blowup $\widetilde{\P}^2$ of $\P^2$ by viewing it as the exceptional divisor in $X_{s(\alpha) s(\beta)s(\gamma)}$ over $\alpha\times\beta\times\gamma$:
    \begin{enumerate}
        \item The normal bundle to $E(\alpha\beta\gamma)$ inside $X_{s(\alpha) s(\beta)s(\gamma)}$ is $\O(-1)$.
        \item The three exceptional  divisors on $E(\alpha\beta\gamma)$ are given by $[stt]_{\alpha\beta\gamma} \coloneqq X_{s(\alpha) t(\beta)t(\gamma)} \cap E(\alpha\beta\gamma)$ and similarly $[tst]_{\alpha\beta\gamma}$, $[tts]_{\alpha\beta\gamma}$. We will sometimes omit the subscripts when it is clear we are restricting our attention to $E(\alpha\beta\gamma)$.
        \item The normal bundle to $E(\alpha\beta\gamma)$ inside $X_{t(\alpha) t(\beta)t(\gamma)}$ is given by $\O(-2 +[stt]_{\alpha\beta\gamma} + [tst]_{\alpha\beta\gamma} + [tts]_{\alpha\beta\gamma}).$
    \end{enumerate}
\end{lemma}
\begin{proof}
    The first two parts are clear from Proposition \ref{prop:describe irreducible components as blowups}. For the third part, let $\mathcal N$ denote the desired normal bundle. By Lemma \ref{lem:normal bundle identity}, we have
    $$\mathcal N = \O\left(1 - [stt]_{\alpha\beta\gamma} - [tst]_{\alpha\beta\gamma} - [tts]_{\alpha\beta\gamma} - [sst]_{\alpha\beta\gamma} - [sts]_{\alpha\beta\gamma} - [tss]_{\alpha\beta\gamma}\right).$$
     Recall that $E(\alpha\beta\gamma)$ is the blowup of $\P^2$ at 3 non-collinear points. The loci $[sst]_{\alpha\beta\gamma}$, etc., are the strict transforms of lines passing through each of the 3 pairs of 2 of those points. In particular, 
     $$[sst]_{\alpha\beta\gamma} + [sts]_{\alpha\beta\gamma} + [tss]_{\alpha\beta\gamma} = \O\left(3 - 2\left( [stt]_{\alpha\beta\gamma} +[tst]_{\alpha\beta\gamma} + [tts]_{\alpha\beta\gamma} \right)\right) \in \Pic (E(\alpha\beta\gamma)), $$ 
    and the claim follows.\end{proof}
    \begin{rmk}
        It follows from the lemma that the two identifications of $E(\alpha\beta\gamma)$ with $\P^2$ blown up at 3 points, given by viewing $E(\alpha\beta\gamma) \hookrightarrow X_{s(\alpha)s(\beta)s(\gamma)}$ and $E(\alpha\beta\gamma) \hookrightarrow X_{t(\alpha)t(\beta)t(\gamma)}$, are not the same. We always take the first one for concreteness. 
    \end{rmk}
\begin{lemma}\label{lem:normal bundles for the E(abv)}
    Let $\alpha, \beta\in \mathcal E$ and $v\in \mathcal V$. 
     We label line bundles on $E(\alpha\beta v)$ as $\O(n + D)$ 
    via the identification $\Pic(E(\alpha\beta v)) = \Pic(\P^1) \oplus \Pic(C_v)$ induced by  $E(\alpha\beta v)\cong \P^1\times C_v$.
    \begin{enumerate}
        \item The normal bundle to $E(\alpha\beta v)$ inside $X_{s(\alpha) s(\beta) v}$ is $$\O\left(-1 - \sum_{\substack{\gamma \in \mathcal E\\s(\gamma) = v}} \gamma\right).$$
        \item The normal bundle to $E(\alpha\beta v)$ inside $X_{t(\alpha) t(\beta) v}$ is $$\O\left(-1 - \sum_{\substack{\gamma\in \mathcal E\\t(\gamma) = v}} \gamma\right).$$ 
    \end{enumerate}
\end{lemma}
\begin{proof}
   We prove (1), since (2) is similar.  Let $X_{s(\alpha) s(\beta) v}'$ denote the scheme obtained from $C_{s(\alpha)} \times C_{s(\beta)} \times C_v$ after the first step of the construction in Proposition \ref{prop:describe irreducible components as blowups}, and let $\widetilde C_{\alpha\beta v} \subset X_{ s(\alpha) s(\beta)v}'$ be the strict transform of $\alpha\times \beta \times C_v$, which is isomorphic to $C_v$. 
   Also let $\mathcal I $ be the ideal sheaf of $\widetilde C_{\alpha\beta v}$ inside $ X_{ s(\alpha) s(\beta)v}'$; it is isomorphic to $\O(D)^{\oplus 2} $ for the divisor $D = \sum_{s(\gamma) = v} \gamma$ on $C_v$. On the other hand, $E(\alpha\beta v)$ is canonically isomorphic to the relative projective space over $\widetilde C_{\alpha\beta v}$ of the graded algebra $\bigoplus_{d\geq 0} \mathcal I^d|_{\widetilde C_{\alpha\beta v}}$, and its normal bundle is the corresponding $\O(-1)$. Under the natural identification of this relative projective space with $C_v\times \P^1$, the $\O(-1)$ corresponds to $\O(-1 - D)$. 
\end{proof}

\section{Coordinates for cohomology}\label{sec: coordinates}
For our explicit study of the weight spectral sequence for $X$, we write down coordinates for the cohomology of all the $X^{(n)}$.

\subsection{Cohomology of $X^{(3)}$.}
The stratum $X^{(3)}$ is a set of isolated points labeled as in Proposition \ref{prop:describe strata}(4). We write $[sst, stt]_{\alpha\beta\gamma} \in H^0(X^{(3)}, \Lambda)$, etc., for the corresponding fundamental classes. 
\subsection{Cohomology of $X^{(2)}$.}

The stratum of $X^{(2)}$ has one-dimensional components labeled as $[sst]_{\alpha\beta\gamma}$ and $[st]_{v\alpha\beta}$, etc., as per Proposition \ref{prop:describe strata}(4). We write $[sst]_{\alpha\beta\gamma} \in H^0(X^{(2)}, \Lambda)$ and $[sst]_{\alpha\beta\gamma} \in H^2(X^{(2)}, \Lambda(1))$ for the corresponding fundamental classes. For non-fundamental classes, we need some additional notation. 
\begin{defn}
    For $v\in \mathcal V$, we define  $M_v \coloneqq H^1(C_v, \Lambda).$ Then define as well $M_C \coloneqq \bigoplus_{v\in \mathcal V} M_v.$
\end{defn}
Then generators of $H^1(X^{(2)}, \Lambda)$ are $[m]_{v\alpha\beta, st}\in H^1([st]_{v\alpha\beta}, \Lambda) \cong H^1(C_v, \Lambda)$ for $m \in M_v$, and likewise for permutations and $[m]_{v\alpha\beta, ts}$.

\subsection{Cohomology of $X^{(1)}$.} 
The stratum  $X^{(1)}$ has two-dimensional components given by $E(\alpha\beta\gamma)$, $E(v\alpha\beta)$, and $D(v_1v_2 \alpha)$, as well as cyclic permutations. We write $[E(\alpha\beta\gamma)]$, etc., for the fundamental classes in $H^0(X^{(1)}, \Lambda)$ and $H^4(X^{(1)}, \Lambda(2))$. For the non-fundamental classes, we need additional notation as follows. 
 \begin{itemize}
 \item Cohomology coming from $E(\alpha\beta\gamma)$ components: 
 \begin{itemize}
\item We write $[stt]_{\alpha\beta\gamma}\in H^2(X^{(1)}, \Lambda(1))$, etc., for the cycle classes of the exceptional divsiors $[stt]_{\alpha\beta\gamma}$, $[tst]_{\alpha\beta\gamma}$, and $[tts]_{\alpha\beta\gamma}$ on $E(\alpha\beta\gamma)$. 
\item We write $[\O(1)]_{\alpha\beta\gamma} \in H^2(X^{(1)}, \Lambda(1))$ for the  class of the tautological bundle $\O(1)$ on $E(\alpha\beta\gamma)$. 
 \end{itemize}
 Since $E(\alpha\beta\gamma)$ is a blowup of $\P^2$ at 3 non-collinear points, this is all of its cohomology.
 \item Cohomology coming from $E(v\alpha\beta)$ components: 
    \begin{itemize}
\item We write $F_{v\alpha\beta} \in H^2(X^{(1)}, \Lambda(1))$ for the cycle class of $[\pt\times \;\P^1]$ on $E(v\alpha\beta) \cong C_v\times \P^1$. 
\item We write $S_{v\alpha\beta} \in H^2(X^{(1)}, \Lambda(1))$ for the cycle class of $[C_v\times \pt]$ on $E(v\alpha\beta) \cong C\times \P^1$.
\item For $m \in M_v$, we write $[m]_{v\alpha\beta} \in H^1(X^{(1)}, \Lambda)$ for the pullback of $m\in H^1(C_v, \Lambda)$ to $H^1(E(v\alpha\beta), \Lambda)$. We also write $[m]_{v\alpha\beta} \cup S_{v\alpha\beta} \in H^3(X^{(3)}, \Lambda(1))$ for the cup product.  
    \end{itemize}
    By the K\"unneth formula for $C_v\times \P^1$, this is all the cohomology coming from $E(v\alpha\beta)$. We have similar notation for the permutations, e.g. the class $F_{\alpha v\beta}$ coming from $E(\alpha v\beta)$, etc.

\item Cohomology coming from $D(v_1v_2 \alpha)$ components: 
\begin{itemize}
    \item We write $[E(\delta_1\delta_2)]_{s(\delta_1)s(\delta_2) \alpha}\in H^2(X^{(1)}, \Lambda(1))$ for the cycle class on $D(s(\delta_1)s(\delta_2)\alpha)$ of the exceptional divisor above $\delta_1\times \delta_2 \times \alpha$.
    \item We write $[E(\delta_1\delta_2)]_{t(\delta_1) t(\delta_2 ) \alpha}\in H^2(X^{(1)}, \Lambda(1))$ for the cycle class on $D(t(\delta_1)t(\delta_2)\alpha)$ of the exceptional divisor above $\delta_1\times \delta_2 \times \alpha$.
    \item We write $\pi^\ast[C_{v_1} \times \pt]_{v_1v_2\alpha}\in H^2(X^{(1)}, \Lambda(1))$ for the pullback of the cycle class $[C_{v_1} \times \pt]$ under the projection $\pi: D(v_1v_2\alpha) \to C_{v_1} \times C_{v_2} \times \alpha$, and likewise for $\pi^\ast[\pt \times C_{v_2}]_{v_1v_2\alpha}$. 
    \item For $m\in M_{v_1}$, we write $\pi^\ast[m\otimes [C_{v_2]}]_{v_1v_2\alpha}\in H^1(X^{(1)}, \Lambda)$ for the pullback of the class $m\in H^1(C_{v_1}, \Lambda)$ under the projection $D(v_1v_2\alpha) \to C_{v_1}\times C_{v_2} \times \alpha \to C_{v_1}$; likewise for $\pi^\ast[[C_{v_1}] \otimes m]_{v_1 v_2\alpha}$. 
    \item For $m \in M_{v_1}$, we write $\pi^\ast [m\otimes [\pt]]_{v_1v_2\alpha}\in H^3(X^{(1)}, \Lambda)$ for the cup product of $\pi^\ast[m \otimes [C_{v_2}]]_{v_1v_2\alpha}$ and $\pi^\ast[C_{v_1} \times \pt]_{v_1v_2\alpha}$; likewise for $\pi^\ast[[\pt]\otimes m]_{v_1v_2\alpha}$. 
    \item For $m_1\in M_{v_1}$ and $m_2\in M_{v_2}$, we write $\pi^\ast[m_1 \otimes m_2]_{v_1v_2\alpha}\in H^2(X^{(1)}, \Lambda)$ for the cup product of $\pi^\ast[m_1 \otimes [C_{v_2}]]_{v_1v_2\alpha}$ and $\pi^\ast[[C_{v_1}]\otimes m_2]_{v_1v_2\alpha}$. When we need to describe $H^2(X^{(1)}, \Lambda(1))$, we will also allow $m_2$ to run over $M_{v_2} (1)$, or $m_1$ to run over $M_{v_1}(1)$. 
\end{itemize}
Since $D(v_1v_2\alpha)$ is the blowup of $C_{v_1} \times C_{v_2} \times \alpha$ as described in Proposition \ref{prop:describe strata}, this is all the cohomology coming from $D(v_1v_2\alpha)$. We have similar notation for the permutations $D(v_1\alpha v_2)$, etc. 
\end{itemize}

The following table summarizes our coordinates for the cohomology of the $X^{(n)}$ for $n \geq 1$, up to permutations and/or switching $s$ and $t$.

\begin{table}[h!]
    \centering
    \begin{tabular}{c|c|c|c}
          Label & Lives in & 
           In degree(s)...  & Coming from \\
          &cohomology of... & & irreducible component... \\
          \hline
          &&&\\
         $[sst, stt]_{\alpha\beta\gamma}$ & $X^{(3)}$ & 0 &  $[sst, stt]_{\alpha\beta\gamma}$  \\
                   &&&\\

                   \hline
          &&&\\
         $[sst]_{\alpha\beta\gamma}$ & $X^{(2)}$ & 0, 2 & $[sst]_{\alpha\beta\gamma}$ \\
        $[st]_{v\alpha\beta}$ & $X^{(2)}$ & 0, 2 & $[st]_{v\alpha\beta}$ \\
        $[m]_{v\alpha\beta,st}$, $m \in M_v$ & $X^{(2)}$ & 1 & $[st]_{v\alpha\beta}$ \\
                          &&&\\

                  \hline
          &&&\\
        $[E(\alpha\beta\gamma)]$ & $X^{(1)}$ 
& 0, 4 & $E(\alpha\beta\gamma)$ \\
  $[\O(1)]_{\alpha\beta\gamma}$ & $X^{(1)}$ & 2 &       $E(\alpha\beta\gamma)$ \\
   $[stt]_{\alpha\beta\gamma}$ & $X^{(1)}$ & 2 &       $E(\alpha\beta\gamma)$ \\ 
   $[E(v\alpha\beta)]$ & $X^{(1)}$ & 0, 4 & $E(v\alpha\beta)$ \\
   $S_{v\alpha\beta}$  & $X^{(1)}$ & 2 & $E(v\alpha\beta)$ \\
   $F_{v\alpha\beta}$  & $X^{(1)}$ & 2 & $E(v\alpha\beta)$ \\
   $[m]_{v\alpha\beta}$, $m \in M_v$ & $X^{(1)}$ & 1  & $E(v\alpha\beta)$ \\
   $[m]_{v\alpha\beta} \cup S_{v\alpha\beta}$, $m \in M_v$ & $X^{(1)}$ & 3  & $E(v\alpha\beta)]$\\
   $[D(v_1v_2\alpha)]$ & $X^{(1)}$ & 0, 4 & $D(v_1v_2\alpha)$ \\
    $[E(\delta_1\delta_2)]_{s(\delta_1) s(\delta_2) \alpha}$ & $X^{(1)}$ & 2& $D(s(\delta_1) s(\delta_2) \alpha)$ \\
     $[E(\delta_1\delta_2)]_{t(\delta_1) t(\delta_2) \alpha}$ & $X^{(1)}$ & 2& $D(t(\delta_1) t(\delta_2) \alpha)$ \\
     $\pi^\ast[C_{v_1} \times \pt] _{v_1v_2\alpha}$ & $X^{(1)}$ & 2& $D(v_1v_2 \alpha)$ \\
          $\pi^\ast[m\otimes [C_{v_2}]]_{v_1v_2 \alpha}$, $m \in M_{v_1}$ 
&  $X^{(1)}$ & 1& $D(v_1v_2 \alpha)$\\
     $\pi^\ast[m\otimes [\pt]]_{v_1v_2 \alpha}$, $m \in M_{v_1}$ 
& $X^{(1)}$ & 3& $D(v_1v_2 \alpha)$\\
$\pi^\ast[m_1 \otimes m_2]$, $m_i \in M_{v_i}$ & $X^{(1)}$ & 2 & $D(v_1v_2 \alpha)$\\
    \end{tabular}
\end{table}

\newpage
\subsection{Cohomology of $X^{(0)}$}
Finally, we describe the cohomology  of $X^{(0)}$.  
\begin{lemma}
    Let $v_1, v_2, v_3 \in \mathcal V$, and let $\pi: X_{v_1v_2v_3} \to C_{v_1}\times C_{v_2}\times C_{v_3}$ be the blowup map. Then:
\begin{enumerate}
    \item The pullback map $\pi^\ast: H^i(C_{v_1} \times C_{v_2} \times C_{v_3}, \Lambda) \to H^i(X_{v_1v_2v_3}, \Lambda)$ is injective, and there is a canonical decomposition 
    $$H^i(X_{v_1v_2v_3}, \Lambda) = \im \pi^\ast \oplus \ker \pi_\ast.$$
    \item When $i = 2$ or 3, pushforward from the exceptional divisors induces
    $$\ker\pi_\ast|_{H^i(X_{v_1v_2v_3}, \Lambda)} = \bigoplus_E H^{i- 2}(E, \Lambda(-1)),$$ 
    where $E $ runs over $E(\alpha\beta\gamma)$, $E(v\alpha\beta)$, and the cyclic permutations of the latter. 
    \item When $i = 4$, pullback to the exceptional divisors induces  
    $$\ker \pi_\ast = \bigoplus _E H^4(E, \Lambda).$$ 
\end{enumerate}
\end{lemma}
\begin{proof}
    For a blowup square
    
    \begin{center}
    \begin{tikzcd}
        E\arrow[r]\arrow[d, "\pi_Z"] & \widetilde Y \arrow[d, "\pi_Y"] \\ Z \arrow[r, hook] & Y
    \end{tikzcd}
        \end{center}
    with $Y \hookrightarrow Z$ a regular embedding of varieties over $k$ of codimension $d$, we have the standard splitting
    $$H^i(\widetilde Y, \Lambda) = H^i(Y, \Lambda) \oplus \bigoplus_{j = 1}^{d-1} H^{i - 2j} (Z, \Lambda(-j-1));$$
    the first factor is the image of $\pi_Y^\ast$, and the second factor is coming by pushforward from the  projective bundle cohomology decomposition
    $$H^{i-2}(E, \Lambda) = \bigoplus_{j = 1}^{d} H^{i - 2j} (Z, \Lambda(-j)).$$ 
    Applying this successively to the blowups involved in the construction of $X_{v_1v_2v_3}$ immediately gives (1) and (2).  For (3), it follows by (2) and Poincar\'e duality.   
\end{proof}

\begin{cor}\label{cor: coh of X(0) in deg 2,3}
Let $v_1, v_2, v_3 \in \mathcal V$, and let $\pi: X_{v_1v_2v_3} \to C_{v_1}\times C_{v_2}\times C_{v_3}$ be the blowup map. The cohomology $H^2(X_{v_1v_2v_3}, \Z_\l(1))$ has the following basis, up to the obvious permutations:
\begin{itemize}
    \item The cycle classes $[E(\alpha_1\alpha_2\alpha_3)]_{v_1v_2v_3}$ where either $s(\alpha_i) = v_i$ for all $i$, or $t(\alpha_i) = v_i$ for all $i$.
    \item The cycle classes $[E(v_1 \alpha_2\alpha_3)]_{v_1v_2v_3}$ where either $s(\alpha_i) = v_i$ for $i = 2, 3$, or $t(\alpha_i) = v_i$ for $i = 2,3$.
    \item The classes $\pi^\ast[C_{v_1} \times C_{v_2} \times \pt]_{v_1v_2v_3}$.
    \item The classes $\pi^\ast[m_1 \otimes m_2 \otimes [C_{v_3}]]_{v_1v_2v_3}$, where $m_1$ runs over a basis of $M_{v_1}$ and $m_2$ runs over a basis of $M_{v_2}(1)$. 
\end{itemize}

    The cohomology $H^3(X_{v_1v_2v_3}, \Z_\l(1))$ has the following basis, up to the obvious permutations:
    \begin{itemize}
    \item The classes $\iota_{v_1 v_2 v_3\ast} [m_1]_{v_1\alpha_2\alpha_3}$, where either  $s(\alpha_i) = v_i$ for $i = 2, 3$, or $t(\alpha_i) = v_i$ for $i = 2,3$,  $m_1$ runs over a basis of $M_{v_1}$, and $\iota_{v_1v_2v_3}: E(v_1\alpha_2 \alpha_3) \hookrightarrow X_{v_1v_2v_3}$ is the natural embedding. We also write these classes as $[m_1]_{v_1\alpha_2\alpha_3, ss}$ or $[m_1]_{v_1\alpha_2\alpha_3, tt}$, respectively. 
        \item The classes $\pi^\ast[m_1 \otimes [C_{v_2}] \otimes [\pt]]_{v_1v_2v_3}$, where $m_1$ runs over a basis of $M_{v_1}$. 
        \item The classes $\pi^\ast[m_1 \otimes m_2 \otimes m_3]_{v_1v_2v_3}$, where $m_i$ runs over a basis of $M_{v_i}$ for $i = 1, 2$ and $m_3$ runs over a basis of $M_{v_3}(1)$. 
    \end{itemize}
\end{cor}
The basis described in Corollary \ref{cor: coh of X(0) in deg 2,3} gives our coordinates for $H^i(X^{(0)},\Lambda)$ in degrees 2 and 3. In degree 4, we instead define a basis for $H^4(X^{(0)}, \Lambda(2))$ as follows, up to the obvious permutations:
\begin{itemize}
    \item The classes $L^{(3)}_{v_1 v_2 v_3} \coloneqq \pi^\ast[\pt\times \pt \times\, C_{v_3}]_{v_1v_2v_3}$. 
    \item The classes $\pi^\ast[m_1 \otimes m_2 \otimes [\pt]]_{v_1v_2 v_3}$, where $m_1$ runs over a basis of $M_{v_1}$ and $m_2$ runs over a basis of $M_{v_2}(1)$. 
    \item The unique element $[E(\alpha\beta\gamma)]^\ast_{s(\alpha) s(\beta)s(\gamma)} \in H^4(X_{s(\alpha) s(\beta)s(\gamma)}, \Lambda(2))$ which lies in the kernel of $\pi_\ast$, restricts to the fundamental class in $H^4(E(\alpha\beta\gamma), \Lambda(2))$, and restricts to the zero class in $H^4(E, \Lambda(2))$ for all other exceptional divisors $E$ on $X_{s(\alpha) s(\beta)s(\gamma)}$.
    \item The analogous elements $[E(\alpha\beta\gamma)]^\ast_{t(\alpha) t(\beta)t(\gamma)} , [E(v\alpha\beta)]^\ast_{vs(\alpha) s(\beta)}$, and $[E(v\alpha\beta)]^\ast_{vt(\alpha) t(\beta)} $, which respectively lie in 
    $H^4(X_{t(\alpha) t(\beta)t(\gamma)}, \Lambda(2))$,     $ H^4(X_{vs(\alpha) s(\beta)}, \Lambda(2))$, and   $ H^4(X_{vt(\alpha) t(\beta)}, \Lambda(2))$.
\end{itemize}

Finally, we put:
\begin{equation}
    \begin{split}
 x_{\alpha\beta\gamma}^s &\coloneqq[E(\alpha\beta\gamma)]^\ast_{s(\alpha) s(\beta)s(\gamma)} \\
    x_{\alpha\beta\gamma} &\coloneqq [E(\alpha\beta\gamma)]^\ast_{s(\alpha) s(\beta)s(\gamma)} + [E(\alpha\beta\gamma)]^\ast_{t(\alpha) t(\beta)t(\gamma)} \\
    y_{v\alpha\beta}^s &\coloneqq [E(v\alpha\beta)]^\ast_{vs(\alpha) s(\beta)}\\
        y_{v\alpha\beta} &\coloneqq [E(v\alpha\beta)]^\ast_{vs(\alpha) s(\beta)} + [E(v\alpha\beta)]^\ast_{vt(\alpha) t(\beta)}     
    \end{split}
\end{equation}
We won't need bases for $H^i(X^{(0)}_{ \overline k}, \Lambda)$ with $i = 0, 1, 5, 6$.

\section{The maps $\delta_{i\ast}$ and $\delta_i^\ast$ in coordinates}\label{sec:boundary maps in coordinates}
\begin{lemma}\label{lem: deltas for X(3)}
In the bases for cohomology from \S\ref{sec: coordinates}, the map $\delta_{3\ast}: \H{0}{3} \to \H[1]{2}{2}$ is given by:
\begin{align*}\delta_{3\ast} [sst, stt]_{\alpha\beta\gamma} &=  [sst]_{\alpha\beta\gamma} - [stt]_{\alpha\beta\gamma} + [st]_{\alpha\beta t(\gamma)} - [st]_{s(\alpha)\beta\gamma} \\
    \delta_{3\ast}[sst, tst]_{\alpha\beta\gamma} &= [sst]_{\alpha\beta\gamma} - [tst]_{\alpha\beta\gamma}  + [ts]_{\alpha\beta t(\gamma)} - [st]_{\alpha s(\beta) \gamma} \\
    \delta_{3\ast}[tss, tst]_{\alpha\beta\gamma} &= [tss]_{\alpha\beta\gamma} - [tst]_{\alpha\beta\gamma}  + [st]_{t(\alpha)\beta \gamma} - [ts]_{\alpha s(\beta) \gamma} \\
    \delta_{3\ast}[tss, tts]_{\alpha\beta\gamma} &= [tss]_{\alpha\beta\gamma} - [tts]_{\alpha\beta\gamma}  + [ts]_{t(\alpha)\beta \gamma} - [ts]_{\alpha \beta s(\gamma)} \\
     \delta_{3\ast}[sts, tts]_{\alpha\beta\gamma} &= [sts]_{\alpha\beta\gamma} - [tts]_{\alpha\beta\gamma}  + [ts]_{\alpha t(\beta) \gamma} - [st]_{\alpha \beta s(\gamma)} \\
     \delta_{3\ast}[sts, stt]_{\alpha\beta\gamma} &= [sts]_{\alpha\beta\gamma} - [stt]_{\alpha\beta\gamma}  + [st]_{\alpha t(\beta) \gamma} - [ts]_{s(\alpha) \beta \gamma}          
    \end{align*}\end{lemma}
\begin{proof}
    By Corollary \ref{cor:S_3 extends to sst}, it suffices to prove the first formula. Recall that $[sst, stt]_{\alpha\beta\gamma}$ comes from the component $X_{s(\alpha)s(\beta) s(\gamma)} \cap X_{s(\alpha) s(\beta) t(\gamma)}\cap X_{s(\alpha) t(\beta) t(\gamma)} \cap X_{t(\alpha)t(\beta)t(\gamma)}$ of $X^{(3)}$. To compute $\delta_{3\ast}$, we omit these components one at a time -- for instance, omitting $X_{s(\alpha)s(\beta) s(\gamma)}$ gives the cohomology class of a point on $C_{t(\beta)} \cong X_{s(\alpha) s(\beta) t(\gamma)}\cap X_{s(\alpha) t(\beta) t(\gamma)} \cap X_{t(\alpha)t(\beta)t(\gamma)}$, which is $[st]_{\alpha\beta t(\gamma)}$. Similarly, omitting $X_{s(\alpha) s(\beta) t(\gamma)}$ gives the cohomology class of a point on $\P^1 \cong X_{s(\alpha) s(\beta) s(\gamma)}\cap X_{s(\alpha) t(\beta) t(\gamma)} \cap X_{t(\alpha)t(\beta)t(\gamma)}$, with a minus sign from the definition of $\delta_{3\ast}$. 
\end{proof}
For the rest of this section, we will not list every permutation of the formulas. 
\begin{lemma}\label{lem:deltas for X2}
    In the bases for cohomology from \S\ref{sec: coordinates}, the map $\delta_{2}^{\ast}: \H{0}{2} \to \H{0}{3}$ is given by:  \begin{align*}
    \delta_2^\ast [sst]_{\alpha\beta\gamma} &= [sst, stt]_{\alpha\beta\gamma} + [sst, tst]_{\alpha\beta\gamma} \\
    \delta_2^\ast[ stt]_{\alpha\beta\gamma} &= - [sst, stt]_{\alpha\beta\gamma} - [sts, stt]_{\alpha\beta\gamma}\\
    \delta_2^\ast [st]_{v\alpha\beta} &= \sum_{t(\delta) = v} [tss ,tst]_{\delta\alpha\beta}  - \sum_{s(\delta) = v}[sst, stt]_{\delta\alpha\beta}.
\end{align*}
The map $\delta_{2\ast}: \H{0}{2} \to \H[1]{2}{1}$ is given by:
\begin{align*}
    \delta_{2\ast} [sst]_{\alpha\beta\gamma} &=-[\O(1)]_{\alpha\beta\gamma} + [stt]_{\alpha\beta\gamma} + [tst]_{\alpha\beta\gamma} + F_{\alpha\beta t(\gamma)} + [E(\alpha\beta)]_{s(\alpha) s(\beta) \gamma}\\
    \delta_{2\ast} [stt]_{\alpha\beta\gamma} &=- [stt]_{\alpha\beta\gamma} + F_{s(\alpha) \beta\gamma} + [E(\beta\gamma)]_{\alpha t(\beta) t(\gamma)} \\
    \delta_{2\ast} [st]_{v\alpha\beta} &= - S_{v\alpha\beta} + \pi^\ast[C_v \times \pt]_{v \alpha t(\beta)} - \sum_{t(\delta) = v} [E(\delta \beta)]_{v\alpha t(\beta)} \\ &\hspace{1cm}+ \pi^\ast[C_v \times \pt]_{vs(\alpha) \beta} - \sum_{s(\delta) = v} [E(\delta\alpha)]_{vs(\alpha) \beta}
\end{align*}
The map $\delta_{2\ast}: \H{1}{2}  \to \H[1]{3}{1}$ is given by:
\begin{align*}
    \delta_{2\ast} [m]_{v\alpha\beta, st} &= -[m]_{v\alpha\beta}\cup S_{v\alpha\beta} + \pi^\ast[m\otimes [\pt]]_{v\alpha t(\beta)} + \pi^\ast[m\otimes [\pt]]_{vs(\alpha) \beta}
\end{align*}
\end{lemma}

\begin{proof}
The map 
$\delta_2^\ast: \H{0}{2} \to \H{0}{3}$ is 
 Poincar\'e dual to $\delta_{3\ast}: \H{0}{3}  \to \H[1]{2}{2}$, so the first set of formulas follows from Lemma \ref{lem: deltas for X(3)}. 

 Now we compute $\delta_{2\ast}$ on $\H{0}{2}$. 
The class $[sst]_{\alpha\beta\gamma}$ is the fundamental class  on $X_{s(\alpha)s(\beta)s(\gamma)} \cap X_{s(\alpha) s(\beta) t(\gamma)} \cap X_{t(\alpha) t(\beta) t(\gamma)} $. To compute $\delta_{2\ast}$, we omit these components one at a time with certain signs. When omitting $X_{s(\alpha)s(\beta) s(\gamma)}$, the resulting component is $E(\alpha\beta t(\gamma))$, and the image of $[sst]_{\alpha\beta\gamma}$ is a class $[\pt \times\, \P^1]$ on $E(\alpha\beta t(\gamma)) = C_{t(\gamma)}\times \P^1$. This contributes $F_{\alpha\beta t(\gamma)}$. When omitting $X_{t(\alpha)t (\beta) t(\gamma)}$, the resulting component is $D(s(\alpha)s(\beta) \gamma)$, and we are looking at the cohomology class of the exceptional divisor over $\alpha\beta\gamma$, i.e. $[E(\alpha\beta)]_{s(\alpha)s(\beta)\gamma}$. When omitting $X_{s(\alpha) s(\beta) t(\gamma)}$, a minus sign appears, and the irreducible component is $E(\alpha\beta\gamma)$. Recall this is isomorphic to $\P^2$ blown up at 3 non-collinear points, where the exceptional divisors are $[stt]$, $[tst]$, and $[tts]$.  We are looking at the cycle class of $[sst]$, which is the strict transform of a line passing through 2 of the blown up points, corresponding to $[stt]$ and $[tst]$. So the cycle class of $[sst]$ is a hyperplane section minus these two exceptional divisors.
The computation of $\delta_{2\ast}[stt]_{\alpha\beta\gamma}$ is similar.

For $[st]_{v\alpha\beta}$, this corresponds to the triple intersection  $X_{vs(\alpha)s(\beta)} \cap X_{vs(\alpha) t(\beta) } \cap X_{vt(\alpha) t(\beta) } $. Omitting $X_{vs(\alpha)t(\beta)}$, $[st]_{v\alpha\beta}$ corresponds to the class of a section on $X_{vs(\alpha)s(\beta)} \cap X_{vt(\alpha) t(\beta) } $, and remembering the sign gives the contribution $-S_{v\alpha\beta}$. When omitting $X_{vs(\alpha)s(\beta)}$, the resulting component is $D(v\alpha t(\beta))$, and $[st]_{v\alpha\beta}$ corresponds to the strict transform of $C_v \times \alpha \times \beta$ on $D(v\alpha t(\beta))$, whose cycle class is $\pi^\ast[C_v \times \pt]_{v \alpha t(\beta)} - \sum_{t(\delta) = v} [E(\delta \beta)]_{v\alpha t(\beta)}$. Likewise when omitting $X_{vt(\alpha) t(\beta)}$. 

Now we consider $\delta_{2\ast}$ on $\H{1}{2}$. The only classes are of the form $[m]_{v\alpha\beta, st}$. Using the discussion above, it suffices to show that, if $\iota: \widetilde {C_v\times \alpha \times \beta} \hookrightarrow D(v\alpha t(\beta)) $ is the strict transform, then $\iota_\ast \pi^\ast (m) = \pi^\ast[ m \otimes [\pt]]$ in the cohomology of $D(v\alpha t(\beta))$. Note that $\pi_\ast$ induces an isomorphism $H^3(D(v\alpha t(\beta)), \Z_\l) \xrightarrow{\sim} H^3(C_v \times C_{t(\beta)}, \Z_\l)$, so it suffices to check the identity after applying $\pi_\ast$, when it becomes clear.
\end{proof}
\begin{lemma}\label{lem: deltas for X1 pull}
  In the bases for cohomology from \S\ref{sec: coordinates}, the map $\delta_1^\ast: \H[1]{2}{1}\to \H[1]{2}{2}$ is given by:
  \begin{align*}   \delta_1^\ast[\O(1)]_{\alpha\beta\gamma} &= -[sst]_{\alpha\beta\gamma} - [sts]_{\alpha\beta\gamma} - [tss]_{\alpha\beta\gamma}\\
  \delta_1^\ast[stt]_{\alpha\beta\gamma} &= [stt]_{\alpha\beta\gamma} - [sst]_{\alpha\beta\gamma} - [sts]_{\alpha\beta\gamma} \\
  \delta_1^\ast S_{v\alpha\beta} &= \sum_{t(\delta) = v} [tss]_{\delta\alpha\beta} + \sum_{s(\delta) = v} [stt]_{\delta\alpha\beta}\\
  \delta_1^\ast F_{v\alpha\beta} &= -[st]_{v\alpha\beta} - [ts]_{v\alpha\beta}\\
  \delta_1^\ast [E(\delta_1\delta_2)]_{s(\delta_1)s(\delta_2)\alpha} &=  [st]_{\delta_1 s(\delta_2) \alpha} + [st]_{s(\delta_1) \delta_2 \alpha} -[sst]_{\delta_1\delta_2 \alpha} \\
   \delta_1^\ast [E(\delta_1\delta_2)]_{t(\delta_1)t(\delta_2)\alpha} &=  [ts]_{\delta_1 t(\delta_2) \alpha} + [ts]_{t(\delta_1) \delta_2 \alpha} -[tts]_{\delta_1\delta_2 \alpha}\\
   \delta_1^\ast \pi^\ast[C_{v_1} \times \pt]_{v_1v_2\alpha} &= \sum_{s(\delta) = v_1}[st]_{\delta v_2 \alpha} + \sum_{t(\delta) = v_1} [ts]_{\delta v_2 \alpha}\\
   \delta_1^\ast \pi^\ast [m_1\otimes m_2]_{v_1v_2\alpha} &= 0.
  \end{align*}
\end{lemma}
\begin{proof}
    Start with $[\O(1)]_{\alpha\beta\gamma}$, which lives on $E(\alpha\beta\gamma) = X_{s(\alpha) s(\beta) s(\gamma)} \cap X_{t(\alpha) t(\beta) t(\gamma)}$. We need to restrict the class $[\O(1)]$ to each additional component of $X$ meeting this intersection, with some signs. 

    The other components meeting this are $X_{s(\alpha) s(\beta) t(\gamma)}$, $X_{s(\alpha) t(\beta) t(\gamma)}$, and permutations thereof. Their intersection with $E(\alpha\beta\gamma)$ are the classes $[sst]$ and $[stt]$, respectively. Since $[stt]$ is the cycle class of an exceptional divisor on $E(\alpha\beta\gamma) = \widetilde \P^2$, it has trivial intersection with $[\O(1)]$, so $\delta_1^\ast[\O(1)]_{\alpha\beta\gamma}$ has no $[stt]_{\alpha\beta\gamma}$ component. 
    Since $[sst]$ is the cycle class of a strict transform of a hyperplane, it has intersection number $1$ with $\O(1)$, with a minus sign from the definition of $\delta_1^\ast$. This explains $\delta_1^\ast[\O(1)]_{\alpha\beta\gamma}$.

    To compute $\delta_1^\ast[stt]_{\alpha\beta\gamma}$, we note that the class $[stt] $ on $\widetilde \P^2$ meets $[stt]$ with intersection number $-1$, $[sst]$ and $[sts]$ with intersection number $+1$, and other permutations with intersection number 0. 

  Now we compute    $\delta_1^\ast $ on $H^2(E(v\alpha\beta), \Z_\l(1))$. Recall $E(v\alpha\beta) = X_{vs(\alpha) s(\beta)} \cap X_{v t(\alpha) t(\beta)}$.
    The other components intersecting this are $X_{v s(\alpha) t(\beta)}$, $X_{vt(\alpha) s(\beta)}$,  $X_{\delta s(\alpha) s(\beta)}$ with $s(\delta) = v$, and $X_{\delta t(\alpha) t(\beta)}$ with $t(\delta) = v$. These intersect $E(v\alpha\beta)$ with divisor classes $S_{v\alpha\beta}$, $S_{v\alpha\beta}$, $F_{v\alpha\beta}$, and $F_{v\alpha\beta}$, respectively. There are signs $-1$ from the definition of $\delta_1^\ast$ with the first two, and $+1$ with the second two. So the computations of $\delta_1^\ast S_{v\alpha\beta}$ and $\delta_1^\ast F_{v\alpha\beta}$ follow from the intersection pairings $S_{v\alpha\beta} \cdot S_{v\alpha \beta} = F_{v\alpha\beta} \cdot F_{v\alpha \beta} = 0$ and $S_{v\alpha\beta} \cdot F_{v\alpha \beta}  =1$ on $E(v\alpha\beta)$. 

    Now we compute $\delta_1^\ast $ applied to $[E(\delta_1 \delta_2)]_{s(\delta_1) s(\delta_2) \alpha}$, which lives on $D(s(\delta_1) s(\delta_2) \alpha) = X_{s(\delta_1) s(\delta_2) s(\alpha)} \cap X_{s(\delta_1) s(\delta_2) t(\alpha)}$. We need to take the intersection number of this class on $D(s(\delta_1) s(\delta_2) \alpha)$ with the locus $Y\cap D(s(\delta_1) s(\delta_2) \alpha)$ for $Y$ an irreducible component of $X$, remembering the signs  from the definition of $\delta_1^\ast$. 

Since $[E(\delta_1 \delta_2)]_{s(\delta_1) s(\delta_2) \alpha}$ is supported over $\delta_1 \delta_2 \alpha \in C_{s(\delta_1) s(\delta_2) \alpha}$, we can only get intersections with $Y =  X_{t(\delta_1) s(\delta_2) t(\alpha)}$, $Y = X_{s(\delta_1) t(\delta_2) t(\alpha)}$, and $Y = X_{t(\delta_1) t(\delta_2) t(\alpha)}$. These all have sign +1 in the definition of $\delta_1^\ast$, and they intersect $D(s(\delta_1) s(\delta_2) \alpha)$ in the strict transform of $\delta_1 \times C_{s(\delta_2)} \times \alpha$, the strict transform of $C_{s(\delta_1)} \times \delta_2 \times \alpha$, and $E(\delta_1 \delta_2)$. This gives intersection numbers +1, + 1, $-1$ with $E(\delta_1\delta_2)$, implying the expression for $\delta_1^\ast [E(\delta_1 \delta_2)]_{s(\delta_1) s(\delta_2) \alpha}$ above. 

The computation of $\delta_1^\ast [E(\delta_1 \delta_2)]_{t(\delta_1) t(\delta_2) \alpha}$ is analogous. 

To compute $\delta_1^\ast\pi^\ast[C_{v_1} \times \pt]_{v_1 v_2\alpha}$, we need to intersect this class on $D(v_1 v_2 \alpha)$ with $Y \cap D(v_1v_2\alpha)$ for $Y$ an irreducible component of $X$, remembering the signs from the definition of $\delta_1^\ast$. The possible $Y \cap D(v_1v_2\alpha)$ are strict transforms of $C_{v_1} \times \delta$ or $\delta \times C_{v_2}$, and exceptional divisors on $D(v_1v_2\alpha)$. Clearly we get nontrivial intersections only from strict transforms of $\delta \times C_{v_2}$, which arise only when either $s(\delta) = v$ and $Y =  X_{t(\delta) v_2 t(\alpha)}$, or $t(\delta) = v$ and $Y = X_{s(\delta) v_2 s(\delta)}$. In either case the sign from the definition of $\delta_1^\ast$ is 1. The expression given above comes from noting that $Y \cap D(v_1 v_2\alpha) = X_{s(\delta) v_2 s(\alpha)} \cap X_{s(\delta) v_2 t(\alpha)} \cap X_{t(\delta) v_2 t(\alpha)}$ in the first case, and $Y \cap D(v_1 v_2 \alpha) = X_{t(\delta) v_2 t(\alpha)} \cap X_{t(\delta) v_2 s(\alpha)} \cap X_{s(\delta) v_2 s(\alpha)}$ in the second case. 
To compute $\delta_1^\ast\pi^\ast[m_1 \otimes m_2]_{v_1v_2\alpha}$, it suffices to note that the classes $\pi^\ast [m_1 \otimes m_2] \in H^2(D(v_1v_2\alpha), \Z_\l)$ have zero intersection with any of the possible $Y \cap D(v_1v_2\alpha)$ described above.
    
    \end{proof}

\begin{lemma}\label{lemma:delta0 pull}
    In the bases for cohomology from \S\ref{sec: coordinates}, the map $\delta_0^\ast: \H[1]{2}{0} \to \H[1]{2}{1}$ is given by:
    \begin{align*}
        \delta_0^\ast[E(\alpha\beta\gamma)]_{s(\alpha)s(\beta) s(\gamma)} &= [\O(1)]_{\alpha\beta\gamma} - F_{s(\alpha) \beta \gamma} - F_{\alpha s(\beta) \gamma} - F_{\alpha\beta s(\gamma)} \\&- [E(\alpha\beta)]_{s(\alpha) s(\beta) \gamma} - [E(\alpha\gamma)]_{s(\alpha) \beta s(\gamma)} - [E(\beta\gamma)]_{\alpha s(\beta) s(\gamma)}\\
      \delta_0^\ast[E(\alpha\beta\gamma)]_{t(\alpha)t(\beta) t(\gamma)} &= [\O(-2) + stt + tst + tts]_{\alpha\beta\gamma}  + F_{t(\alpha) \beta\gamma} + F_{\alpha t(\beta) \gamma} + F_{\alpha \beta t(\gamma)} \\
     &+[E(\alpha\beta)]_{t(\alpha) t(\beta) \gamma} + [E(\alpha\gamma)]_{t(\alpha) \beta t(\gamma)} + [E(\beta\gamma)]_{\alpha t(\beta) t(\gamma)}\\
\delta_0^\ast[E(v\alpha\beta)]_{v s(\alpha)s(\beta)} &=  S_{v\alpha \beta}  + \operatorname{sdeg}(v) F_{v\alpha\beta} - \pi^\ast[C_v \times \pt]_{v s(\alpha) \beta} + \sum_{s(\delta) = v} [E(\delta \alpha)]_{vs(\alpha) \beta} \\&- \pi^\ast[C_v\times \pt]_{v \alpha s(\beta)} + \sum_{s(\delta) = v} [E(\delta\beta)]_{v \alpha s(\beta)} \\ 
     &- \sum_{s(\delta) =v} [stt]_{\delta\alpha\beta} + \sum_{t(\delta) = v} [E(\alpha\beta)]_{\delta s(\alpha) s(\beta)}
     \\
\delta_0^\ast[E(v\alpha\beta)]_{v t(\alpha)t(\beta)} &= - S_{v\alpha\beta} - \operatorname{tdeg}(v) F_{v\alpha\beta} + \pi^\ast[C_v \times \pt]_{v\alpha t(\beta)} - \sum_{t(\delta) = v} [E(\delta \beta)]_{v\alpha t(\beta) }\\ &+\pi^\ast[C_v \times \pt]_{vt(\alpha) \beta} - \sum_{t(\delta) = v} [E(\delta \alpha)]_{vt(\alpha) \beta} \\
& - \sum_{s(\delta) = v} [E(\alpha\beta)]_{\delta t(\alpha) t(\beta)} + \sum_{t(\delta) = v} [ \O(1) - tts - tst]_{\delta\alpha\beta} \\
     \delta_0^\ast\pi^\ast[C_{v_1} \times C_{v_2} \times \pt]_{v_1v_2v_3} &= \sum_{t(\delta) = v_1} \pi^\ast[C_{v_2} \times \pt]_{\delta v_2 v_3} - \sum_{s(\delta) = v_1} \pi^\ast[C_{v_2} \times \pt]_{\delta v_2 v_3}\\
     &+ \sum_{t(\delta) = v_2} \pi^\ast[C_{v_1} \times \pt]_{v_1\delta  v_3} - \sum_{s(\delta) = v_2} \pi^\ast[C_{v_1} \times \pt]_{v_1\delta  v_3}\\
     &+\sum_{\substack{t(\delta_1) = v_1\\ t(\delta_2) = v_2}} F_{\delta_1 \delta_2 v_3} -\sum_{\substack{s(\delta_1) = v_1\\ s(\delta_2) = v_2}} F_{\delta_1 \delta_2 v_3} \\
\delta_0^\ast\pi^\ast[m_1 \otimes m_2 \otimes [C_{v_3}]]_{v_1 v_2 v_3}  &= \sum_{t(\delta) = v_3} \pi^\ast[m_1 \otimes m_2]_{v_1 v_2 \delta} - \sum_{s(\delta) = v_3} \pi^\ast[m_1\otimes m_2]_{v_1 v_2 \delta} 
    \end{align*}
\end{lemma}
Recall that $\sdeg$ and $\tdeg$ were defined in (\ref{eq:sdeg}). 
\begin{proof}
    Let us start with $[E(\alpha\beta\gamma)]_{s(\alpha)s(\beta)s(\gamma)}$, which lives on $X_{s(\alpha)s(\beta)s(\gamma)}$. We must restrict this to each irreducible component meeting $X_{s(\alpha)s(\beta) s(\gamma)}$, with some signs. Clearly the only intersections with nonzero contributions come from $X_{?(\alpha) ?(\beta) ?(\gamma)}$, where each $? $ can be $s$ or $t$. In fact, all the signs will come out to be $-1$ by our choice of ordering. For $X_{t(\alpha) s(\beta) s(\gamma)}$, its intersection with $X_{s(\alpha) s(\beta)s(\gamma)}$ is $D(\alpha s(\beta) s(\gamma)$, and the class $[E(\alpha\beta\gamma)]$ corresponds to the exceptional divisor over $\beta\gamma$. Remembering the minus sign gives the contribution $-E(\beta\gamma)_{\alpha s(\beta) s(\gamma)}$. Similarly for $X_{s(\alpha) t(\beta)s(\gamma)}$ and $X_{s(\alpha) s(\beta) t(\gamma)}$. 
    For $X_{t(\alpha) t(\beta) s(\gamma)}$, its intersection with $X_{s(\alpha) s(\beta) s(\gamma)}$ is $E(\alpha \beta s(\gamma))\simeq \P^1 \times C_{s(\gamma)}$, and the cycle  $E(\alpha\beta\gamma)$ restricts to $\P^1 \times \gamma$. Remembering the minus sign, this gives the contribution $-F_{\alpha\beta s(\gamma)}$. Similarly for $X_{s(\alpha) t(\beta)t(\gamma)}$ and $X_{t(\alpha) s(\beta) t(\gamma)}$.
    For $X_{t(\alpha) t(\beta) t(\gamma)}$, its intersection with $X_{s(\alpha) s(\beta) s(\gamma)}$ is $E(\alpha\beta\gamma)$ again. So the contribution here is the normal bundle to $E(\alpha\beta\gamma)$ inside $X_{s(\alpha)s(\beta)s(\gamma)}$, with a minus sign from the ordering of the components; by Lemma \ref{lem:normal bundles for the E(abg)}, this gives the contribution $[\O(1)]_{\alpha\beta\gamma}$. Altogether, we obtain the given formula for $\delta_0^\ast[E(\alpha\beta\gamma)]_{s(\alpha) s(\beta) s(\gamma)}$. 

    For $[E(\alpha\beta\gamma)]_{t(\alpha) t(\beta) t(\gamma)}$, the calculation is almost identical except that all the signs are reversed and the normal bundle is different, as described in Lemma \ref{lem:normal bundles for the E(abg)}. 

    Now we compute $\delta_0^\ast[E(v\alpha\beta)]_{vs(\alpha) s(\beta)}$. The class lives on $X_{vs(\alpha)s(\beta)}$, and we must compute its restriction  to all $X_{vs(\alpha) s(\beta)} \cap X_{w_1w_2w_3}$, with some signs. The nonzero contributions come from contributions of the form $X_{w ?(\alpha) ?(\beta)}$ where $?$ may be $s$ or $t$ and $w$ may or may not be $v$. For $X_{v t(\alpha)t(\beta)}$, its intersection with $X_{vs(\alpha) s(\beta)}$ is locally just $E(v\alpha\beta)$, so here we get the normal bundle to $E(v\alpha\beta)$ inside $X_{vs(\alpha) s(\beta)}$, with a minus sign from the ordering. By Lemma \ref{lem:normal bundles for the E(abv)}, this gives the contribution $S_{v\alpha\beta} + \sdeg (v) F_{v\alpha\beta}$. For $X_{vs(\alpha) t(\beta)}$, its intersection with $X_{vs(\alpha) s(\beta)}$ is locally just $D(vs(\alpha) \beta)$, and the cycle $E(v\alpha\beta)$ is the strict transform of $C_v \times \alpha \times \beta$ under the blowup $\pi: D(vs(\alpha) \beta) \to C_v\times C_{s(\alpha)} \times \beta$. This is the same as the cycle class $\pi^\ast[C_v \times \pt]_{vs(\alpha) \beta} - \sum_{s(\delta) = v} [E(\delta\alpha)]_{vs(\alpha) \beta}$. Remembering the minus sign gives the claimed contribution, and similarly for the contribution from $X_{vt(\alpha) s(\beta)}$. 
    Finally, we are left with the terms from $X_{w ?(\alpha) ?(\beta)}$ where $w \neq v$. The only ones that meet the stratum $E(v\alpha\beta)$ are $X_{w t(\alpha) t(\beta)}$ and $X_{w s(\alpha) s(\beta)}$. For $X_{w t(\alpha) t(\beta)}$,
    they meet along the cycle $\sum_{\delta}  \delta\times \P^1 \subset E(v\alpha\beta) = C_v \times \P^1$ where the sum runs over $\delta\in \mathcal E$ with  $ s(\delta) = v$ and $t(\delta) = w$. Viewing this as a cycle on $X_{w t(\alpha) t(\beta)} \cap X_{v s(\alpha) s(\beta)}$, it is  $\sum  _{s(\delta) = v} [stt]_{\delta \alpha\beta}$, with a minus sign from the ordering of the components. For $X_{ws (\alpha) s(\beta)}$, they meet along the cycle $\sum_\delta \delta \times \P^1 \subset E(v\alpha \beta) = C_v\times \P^1$, where the sum runs over $\delta$ with $t(\delta) = v$ and $s(\delta) = w$. Viewing this as a cycle on $X_{w s(\alpha) s(\beta)} \cap X_{v s(\alpha) s(\beta)}$, it is $\sum_{t(\delta) = v} [E(\alpha \beta)]_{\delta s(\alpha) s(\beta)}$. Altogether, we get the claimed formula for $\delta_0^\ast[E(v\alpha\beta)]_{vs(\alpha) s(\beta)}$.

    The calculation for $\delta_0^\ast[E(v\alpha\beta)]_{vt(\alpha) t(\beta)}$ is analogous.

    To compute $\delta_0^\ast\pi^\ast[C_{v_1} \times C_{v_2} \times \pt]_{v_1v_2 v_3}$,  we compute its restriction to $X_{v_1v_2v_3} \cap X_{w_1 w_2 w_3}$, which is clearly zero unless $w_3 = v_3$. First, consider the contributions from intersections where $w_1 = v_1$. Then $X_{v_1v_2v_3} \cap X_{v_1 w_2 v_3}$ is a union of components $D(v_1 \delta _2v_3)$, running over  $\delta_2$ between  $v_2$ and $w_2$.  The restriction of $\pi^\ast[C_{v_1} \times C_{v_2} \times \pt]$ to such a stratum gives $\pi^\ast[C_{v_1} \times \pt]_{v_1 \delta_2 v_3}$. The sign for this contribution is $-1$ when $s(\delta_2) = v_2$, and $+1$ when $t(\delta_2) = v_2$. Similarly for intersections of the form $X_{v_1v_2v_3} \cap X_{w_1 v_2 v_3}$. This gives the fist two lines of the claimed formula. Finally, we consider intersections of the form $X_{v_1v_2v_3} \cap X_{w_1w_2 v_3}$ with $w_i \neq v_i$. This is a union of components $E(\delta_1\delta_2 v_3)$, running over $\delta_i$s such that either $s(\delta_i) = v_i$ and $t(\delta_i) = w_i$ for $i =1,2$, or $t(\delta_i) = v_i$ and $s(\delta_i) = w_i$ for $i = 1,2$. The restriction of $\pi^\ast[C_{v_1} \times C_{v_2} \times \pt]$ to such a stratum gives the class $F_{\delta_1\delta_2 v_3}$, and the sign for this contribution is $-1$ when $s(\delta_i) = v_i$ and $+1$ when $t(\delta_i) = v_i$. This gives the claimed formula for $\delta_0^\ast\pi^\ast[C_{v_1} \times C_{v_2} \times \pt]_{v_1v_2 v_3}$.

    The calculation of $\delta_0^\ast\pi^\ast[m_1\otimes m_2 \otimes [C_{v_2}]]_{v_1v_2v_3}$ is similar but simpler, and we leave it to the reader. 
\end{proof}

  \begin{lemma}\label{lem:deltas for X1 push}
      In the bases for cohomology from \S\ref{sec: coordinates},  the map $\delta_{1\ast}: \H[1]{2}{1} \to \H[2]{4}{0}$ is given by:
  \begin{align*}
      \delta_{1\ast} [\O(1)]_{\alpha\beta\gamma} &=[E(\alpha\beta\gamma)]^\ast_{s(\alpha)s(\beta)s(\gamma)} - 2[E(\alpha\beta\gamma)]^\ast_{t(\alpha)t(\beta)t(\gamma)} \\ &+ [E(t(\alpha)\beta\gamma)]^\ast_{t(\alpha)t(\beta)t(\gamma)} + [E(\alpha t(\beta)\gamma)]^\ast_{t(\alpha)t(\beta)t(\gamma)}
    + [E(\alpha\beta t(\gamma))]^\ast_{t(\alpha)t(\beta)t(\gamma)}\\
    \delta_{1\ast} [stt]_{\alpha\beta\gamma} &=  [E(s(\alpha) \beta\gamma)]^\ast_{s(\alpha) s(\beta)s(\gamma)} - [E(\alpha\beta\gamma)]^{\ast}_{t(\alpha)t(\beta)t(\gamma)}\\ & + [E(\alpha\beta t(\gamma)]_{t(\alpha)t(\beta)t(\gamma)} + [E(\alpha t(\beta) \gamma)]_{t(\alpha)t(\beta)t(\gamma)} \\
    \delta_{1\ast} S_{v\alpha\beta} &= -\pi^\ast[\pt \otimes[C_{s(\alpha)]} \times C_{s(\beta)}] ^\ast_{vs(\beta) s(\gamma)} - \sum_{s(\delta) = v} [E(\delta\alpha \beta)]^\ast_{v s(\beta) s(\gamma)} \\ & + \operatorname{sdeg}(v) [E(v\alpha\beta)]^\ast_{vs(\alpha) s(\beta)} + \pi^\ast[\pt \times C_{t(\alpha)} \times C_{t(\beta)}]^\ast_{v t(\beta)t (\gamma)}  \\ &+ \sum_{t(\delta) = v} [E(\delta \alpha\beta)]^\ast_{vt(\alpha) t(\beta)} -\operatorname{tdeg}(v)[E(v\alpha\beta)]^\ast_{vt(\alpha) t(\beta)} \\
    \delta_{1\ast} F_{v\alpha\beta} &=  
[E(v\alpha\beta)]^\ast_{v s(\alpha) s(\beta)}
    - [E(v\alpha\beta)]^\ast_{v t(\alpha) t(\beta)}\\
    \delta_{1\ast} [E(\delta_1\delta_2)]_{s(\delta_1) s(\delta_2) \alpha} &= [E(\delta_1\delta_2\alpha)]^\ast_{s(\delta_1)s(\delta_2) s(\alpha)} - [E(s(\delta_1) \delta_2 \alpha)]^\ast_{s(\delta_1)s(\delta_2) s(\alpha)} \\ &-[E(\delta_1 s(\delta_2) \alpha)]^\ast_{s(\delta_1)s(\delta_2) s(\alpha)} 
    - [E(\delta_1 \delta_2 t(\alpha)]^\ast_{s(\delta_1) s(\delta_2) t(\alpha)} \\
    \delta_{1\ast} [E(\delta_1\delta_2)]_{t(\delta_1) t(\delta_2) \alpha} &= [E(\delta_1 \delta_2 s(\alpha)]^\ast_{t(\delta_1) t(\delta_2) s(\alpha)}  - [E(\delta_1\delta_2 \alpha)]^\ast_{t(\delta_1) t(\delta_2) t(\alpha)}\\ & + [E(t(\delta_1)\delta_2 \alpha)]^\ast_{t(\delta_1) t(\delta_2) t(\alpha)} + [E(\delta_1t(\delta_2) \alpha)]^\ast_{t(\delta_1) t(\delta_2) t(\alpha)} \\
    \delta_{1\ast} \pi^\ast[C_{v_1} \times \pt]_{v_1 v_2 \alpha} &= \pi^\ast[ \pt \times C_{v_2} \times C_{t(\alpha)}]^\ast_{v_1v_2 t(\alpha)} +\sum_{t(\delta) = v_1} [E(\delta v_2 \alpha)]^\ast_{v_1 v_2 t(\alpha)} \\ &- \pi^\ast[ \pt \times C_{v_2} \times C_{s(\alpha)}]^\ast_{v_1v_2 s(\alpha)} - \sum_{s(\delta) = v_1} [E(\delta v_2 \alpha)]^\ast_{v_1 v_2 s(\alpha)}\\
    \delta_{1\ast} \pi^\ast[m_1 \otimes m_2]_{v_1 v_2\alpha} &= \pi^\ast[m_1 \otimes m_2 \otimes [\pt]]_{v_1 v_2 t(\alpha)} - \pi^\ast[m_1 \otimes m_2 \otimes [\pt]]_{v_1 v_2 s(\alpha)}
  \end{align*}
  
\end{lemma}
\begin{proof}
This follows by Poincar\'e duality from Lemma \ref{lemma:delta0 pull}.
\end{proof}

\begin{lemma}\label{lem:maps on H^3 X(0)}
    In the bases for cohomology from \S\ref{sec: coordinates}, the maps 
    $$\delta_0^\ast:  \H[1]{3}{0}\to \H[1]{3}{1},\;\;\; \delta_{2\ast}: \H{1}{2} \to \H[1]{3}{1}$$
    are:
\begin{align*}
    \delta_0^\ast\pi^\ast[m_1\otimes [C_{v_2}] \otimes [\pt]]_{v_1v_2 v_3} &= \pi^\ast[m_1 \times \pt ]_{v_1\partial^t(v_2)v_3} \\    \delta_0^\ast[m_1]_{v_1\alpha\beta, v_1s(\alpha)s(\beta)} &= [m_1]_{v_1 \alpha \beta} \cup S_{v_1\alpha\beta} - \pi^\ast[m_1\otimes [\pt]]_{v_1 s(\alpha) \beta} - \pi^\ast[m_1\otimes [\pt]]_{v_1 \alpha s(\beta)} \\
   \delta_0^\ast[m_1]_{v_1\alpha\beta, v_1t(\alpha)t(\beta)} &= -[m_1]_{v_1 \alpha \beta} \cup S_{v_1\alpha\beta} + \pi^\ast[m_1\otimes [\pt]]_{v_1 t(\alpha) \beta} + \pi^\ast[m_1\otimes [\pt]]_{v_1 \alpha t(\beta)} \\
    \delta_{2\ast} [m_1]_{v_1 \alpha\beta, st} &=  -[m_1]_{v_1\alpha\beta}\cup S_{v\alpha\beta}  + \pi^\ast[m_1\otimes [\pt]]_{v_1 s(\alpha) \beta} + \pi^\ast[m_1\otimes [\pt]]_{v_1 \alpha t(\beta)} \\
    \delta_{2\ast} [m_1]_{v_1 \alpha\beta, ts} &= -[m_1]_{v_1\alpha\beta}\cup S_{v\alpha\beta} + \pi^\ast[m_1 \otimes [\pt]]_{v_1 t(\alpha) \beta } + \pi^\ast[m_1\otimes [\pt]]_{v_1 \alpha s(\beta)}.
\end{align*}

\end{lemma}
\begin{proof}
We start with $\delta_0^\ast[m_1 \times C_{v_2} \times \pt]_{v_1 v_2 v_3}$ on the stratum $X_{v_1v_2v_3}$. Clearly it can intersect nontrivially only with strata $X_{v_1v_2'v_3}$. In a neighborhood of $C_{v_1} \times \delta \times C_{v_3}$ with $s(\delta) = v_2$ and $t(\delta) = v_2'$, the intersection with $X_{v_1v_2'v_3}$ contributes $\pi^\ast[m_1\otimes [\pt]]_{v_1 \delta v_3}$, with a minus sign from the ordering of the components. If instead $t(\delta) = v_2$ and $s(\delta) = v_2'$, we get the same intersection contribution but with opposite sign. 

Next consider $\delta_0^\ast[m_1]_{v_1\alpha\beta, v_1 s(\alpha) s(\beta)}$. Clearly it can intersect nontrivially only with $X_{v_1 t(\alpha)t(\beta)}$, $X_{v_1 s(\alpha) t(\beta)}$, and $X_{v_1 t(\alpha) s(\beta)}$. All of these intersections contribute a sign of $-1$ by our ordering of components.  For the intersection with $X_{v_1t(\alpha) t(\beta)}$, this gives the cup product of $[m_1]_{v_1\alpha\beta}$ with the normal bundle to $E(v_1\alpha\beta)$ inside $X_{v_1s(\alpha)s(\beta)}$. By Lemma \ref{lem:normal bundles for the E(abv)}, we obtain the contribution $[m_1]_{v_1\alpha\beta}$. 

Next we consider the intersection with $X_{v_1 s(\alpha) t(\beta)}$. This clearly gives $\pi^\ast[m_1 \otimes [C_{s(\alpha)}]]_{v_1 s(\alpha) \beta}$, and remembering the sign gives the claimed contribution. Similarly for intersecting with $X_{v_1t(\alpha) s(\beta)}$. 

The computation of $\delta_0^\ast[m_1]_{v\alpha\beta, v_1t(\alpha)t(\beta)}$ is identical, except that all the signs get switched from our ordering of the components.

Now we compute $\delta_{2\ast} [m_1 ]_{v_1\alpha\beta, st}$. The class $ [m_1 ]_{v_1\alpha\beta, st}$ lives on the stratum $X_{v_1s(\alpha) s(\beta)} \cap X_{v_1 s(\alpha) t(\beta)} \cap X_{v_1 t(\alpha)t(\beta)}$. To compute $\delta_{2\ast}$, we first omit $X_{v_1s(\alpha) s(\beta)}$ and compute the pushforward to $X_{v_1 s(\alpha) t(\beta)} \cap X_{v_1 t(\alpha)t(\beta)} = D(v_1 \alpha t(\beta))$. This gives the contribution $\pi^\ast[m_1 \otimes [\pt]]_{v_1 \alpha t(\beta)}$. Similarly, we have a contribution $\pi^\ast[m_1 \otimes [\pt]]_{v_1 s(\alpha) \beta}$ from omitting $X_{v_1 t(\alpha) t(\beta)}$. When we omit $X_{v_1 s(\alpha) t(\beta)}$, the resulting class is $[m]_{v\alpha\beta} \cup S_{v\alpha\beta}$, with a minus sign from the ordering. 
\end{proof}

\section{Computing $E_2^{1,2}$ and $E_2^{-1,4}$}\label{sec:E2}

For the reader's convenience, we include a diagram showing the $E_1$ page of the weight spectral sequence for the semistable model $X$ of $C_K^3$ described in \S\ref{sec:good model of the triple product}. The highlighted terms contribute to $H^3$.

\begin{center}
\adjustbox{width=\textwidth}{
\begin{tikzpicture}[mybox/.style={draw, inner sep=2pt}]
\node[mybox] (box){
\begin{tikzcd}
q = 6 & |[rectangle, fill = none, draw = magenta]|\H[-3]{0}{3} \arrow[r] &\H[-2]{2}{2} \arrow[r] & \H[-1]{4}{1} \arrow[r]& \H{6}{0}  \arrow[r] & 0\arrow[r]& 0\arrow[r] & 0 \\
q = 5 & 0 \arrow[r] &|[rectangle, fill = none, draw = magenta]|\H[-2]{1}{2} \arrow[r] & \H[-1]{3}{1} \arrow[r]& \H{5}{0}  \arrow[r] & 0 \arrow[r]& 0 \arrow[r] & 0 \\
    q = 4& 0 \arrow[r] &\H[-2]{0}{2} \arrow[r] & |[rectangle, fill = none, draw = magenta]|\H[-1]{2}{1} \oplus \H[-2]{0}{3} \arrow[r]& \H{4}{0} \oplus \H[-1]{2}{2} \arrow[r] & \H{4}{1} \arrow[r]& 0\arrow[r] & 0 \\
              q = 3& 0 \arrow[r]&0\arrow[r]  & \H[-1]{1}{1}\arrow[r] & |[rectangle, fill = none, draw = magenta]| \H{3}{0} \oplus\H[-1]{1}{2}\arrow[r] & \H{3}{1}\arrow[r] & 0\arrow[r] & 0 \\
       q = 2& 0 \arrow[r]&0\arrow[r] & \H[-1]{0}{1} \arrow[r]& \H{2}{0} \oplus \H[-1]{0}{2} \arrow[r] &|[rectangle, fill = none, draw = magenta]|\H{2}{1} \oplus \H[-1]{0}{3} \arrow[r] & \H{2}{2}\arrow[r] & 0  \\
      q = 1& 0 \arrow[r]&0\arrow[r] & 0 \arrow[r]& \H{1}{0}  \arrow[r] &\H{1}{1} \arrow[r] & |[rectangle, fill = none, draw = magenta]|\H{1}{2}\arrow[r] & 0  \\
      q = 0& 0 \arrow[r]&0\arrow[r] & 0 \arrow[r]& \H{0}{0}  \arrow[r] &\H{0}{1} \arrow[r] & \H{0}{2}\arrow[r] & |[rectangle, fill = none, draw = magenta]|\H{0}{3}  \\

             {}&p = -3 & p = -2 & p = -1 & p = 0 & p = 1 & p = 2   & p = 3     
\end{tikzcd} 
};
\end{tikzpicture}}
\end{center}
In this section, we compute $E_2^{1,2} = \ker(\delta_1^* +\delta_{3*})/\mathrm{im}(\delta_0^* + \delta_{2*} + \delta_2^*)$ and  
$E_2^{-1,4} = \ker(\delta_1^* + \delta_{1*} + \delta_{2*})/\mathrm{im}(\delta_{2*} + \delta_2^*)$.

\begin{calc}\label{calc:cokernel delta2s}
    The cokernel of 
    $$\delta_{2\ast} + \delta_{2}^{\ast}: \H{0}{2} \to \H[1]{2}{1} \oplus \H{0}{3}$$
    is generated by  the classes $[sst, stt]_{\alpha\beta\gamma}$, 
$[\O(1)]_{\alpha\beta\gamma}$, $[stt]_{\alpha\beta\gamma}$, $F_{v\alpha\beta}$, $\pi^\ast[C_{v_1} \times\pt]_{v_1 v_2\alpha}$,  $\pi^\ast[m_1 \otimes m_2]_{v_1 v_2 \alpha}$, and their permutations subject only to the relation (\ref{eq:relation from Svalphabeta}) and its permutations. 
\end{calc}
\begin{proof}
    Note that $[E(\alpha\beta)]_{s(\alpha)s(\beta)\gamma}$ only appears in $(\delta_{2\ast} + \delta_2^\ast)$ applied to a single basis element, namely $[sst]_{\alpha\beta\gamma}$, and similarly for $[E(\alpha\beta)]_{t(\alpha)t(\beta)\gamma}$. So we can eliminate $[E(\alpha\beta)]_{s(\alpha)s(\beta)\gamma}$, $[E(\alpha\beta)]_{t(\alpha) t(\beta)\gamma}$, and all their permutations from the generators of $\coker (\delta_{2\ast} + \delta_2^\ast)$, as long as we remember the relations:
    \begin{align}
      \label{eq:Ess eliminate}  [E(\alpha\beta)]_{s(\alpha) s(\beta)\gamma} &= -[sst, stt]_{\alpha\beta\gamma} - [sst, tst]_{\alpha\beta \gamma} +[\O(1)]_{\alpha\beta\gamma} \\ &\hspace{0.4cm} - [stt]_{\alpha\beta\gamma} - [tst]_{\alpha\beta\gamma} - F_{\alpha\beta t(\gamma)} \\         \label{eq:Ett eliminate}[E(\alpha\beta)]_{t(\alpha) t(\beta) \gamma} &=  [sts, tts]_{\alpha\beta\gamma} +  [tss, tts]_{\alpha\beta\gamma} + [tts]_{\alpha\beta\gamma}  - F_{\alpha \beta s(\gamma)}
    \end{align}
    Now note that $S_{v\alpha\beta}$ only appears in $(\delta_{2\ast} + \delta_2^\ast)$ applied to two of the basis elements, namely $[st]_{v\alpha\beta}$ and $[ts]_{v\alpha\beta}$. So we can also eliminate $S_{v\alpha\beta}$ and all of its permuations, as long as we remember the relations:
\begin{align}\label{eq:Svalphabeta eliminate}
S_{v\alpha\beta} &=     \pi^\ast[C_v \times \pt]_{v\alpha t(\beta)} + \pi^\ast[C_v\times \pt]_{vs(\alpha) \beta} - \sum_{t(\delta) = v} ([sst, tst]_{\alpha\beta\gamma} + [tst]_{\alpha\beta\gamma} - F_{\delta s(\alpha) \beta})  \\
&+ \sum_{s(\delta ) = v} ([sst, tst]_{\delta\alpha \beta} + [\O(-1)+ stt + tst]_{\delta\alpha\beta} + F_{\delta \alpha t(\beta)}) \\
&= \pi^\ast[C_v\times \pt]_{vt(\alpha) \beta} + \pi^\ast[C_v \times \pt]_{v\alpha s(\beta)} - \sum_{t(\delta) = v} ([sts, tts]_{\delta\alpha\beta} + [tts]_{\delta\alpha\beta} - F_{\delta \alpha s(\beta)}) \\
&+ \sum_{s(\delta) = v} ([sts, tts]_{\delta\alpha\beta} + [\O(-1) + stt + tts]_{\delta \alpha \beta} + F_{\delta t(\alpha) \beta})
\end{align}

When we set these two expressions equal, some of the terms cancel and we obtain
\begin{equation}\label{eq:relation from Svalphabeta}
\begin{split}
  0 =   \pi^\ast[C_v \times \pt]_{v \partial (\alpha) \beta} - \pi^\ast[C_v\times \pt]_{v \alpha\partial (\beta)} - [sts, tts]_{\partial ^t (v) \alpha \beta}\\  + [sst, tst]_{\partial^t (v) \alpha\beta} - [tts]_{\partial^t (v) \alpha\beta} + [tst]_{\partial^t(v) \alpha\beta} \\+ \sum_{t(\delta) = v} (F_{\delta \alpha  s(\beta)} - F_{\delta s(\alpha) \beta})  + \sum_{s(\delta) = v} (F_{\delta t(\alpha) \beta} - F_{\delta \alpha t(\beta)})
  \end{split}
\end{equation}

Thus $\coker (\delta_{2\ast} + \delta_2^\ast)$ is generated by the classes $[sst, stt]_{\alpha\beta\gamma}$, 
$[\O(1)]_{\alpha\beta\gamma}$, $[stt]_{\alpha\beta\gamma}$, $F_{v\alpha\beta}$, $\pi^\ast[C_{v_1} \times\pt]_{v_1 v_2\alpha}$,  $\pi^\ast[m_1 \otimes m_2]_{v_1 v_2 \alpha}$, and their permutations subject only to the relation (\ref{eq:relation from Svalphabeta}) and its permutations. 
\end{proof}

\begin{calc}\label{calc:description of Q}
    We have a presentation of
    $$ Q \coloneqq \frac{\ker\left(\delta_{1}^{\ast} + \delta_{3\ast}: \H[1]{2}{1} \oplus \H{0}{3} \to \H[1]{2}{2}\right)}{\im \left(\delta_{2\ast} + \delta_{2}^{\ast}: \H{0}{2} \to \H[1]{2}{1} \oplus \H{0}{3}\right)}$$ with generators given by  the classes $\pi^\ast[m_1 \otimes m_2]_{v_1 v_2 \alpha}$ and their permutations, together with the classes (\ref{eq:boxed final generators N - A -C}), (\ref{eq:boxed final generators A B C}), (\ref{eq:boxed final generators simple Hs}), (\ref{eq:boxed final generators sums of 2 Hs}), and (\ref{eq:boxed final generators complex Hs}) with relations (\ref{eq: first boxed final relation for Q}), (\ref{eq: second boxed final relation for Q}), and (\ref{eq: third boxed final relation for Q}).
\end{calc}
\begin{proof}
       Call the cokernel from Calculation \ref{calc:cokernel delta2s} $Q'$ for short; $Q \subset Q'$ is the kernel of the map $\delta_1^\ast + \delta_{3\ast}: Q' \to \H[1]{2}{2}$. Recall these maps are written down explicitly in Lemma \ref{lem: deltas for X(3)} and \ref{lem: deltas for X1 pull}. Clearly all the elements $\pi^\ast[m_1 \otimes m_2]_{v_1v_2 \alpha}$ lie in the kernel, and these do not interact at all with the other elements. This accounts for the first direct summand of $Q$, and from now on we forget about $\pi^\ast[m_1 \otimes m_2]_{v_1v_2 \alpha}$.  Now let $p: \H[1]{2}{2} \to \Z_\l[\mathcal E^3]^{\oplus 6}$ be the projection onto only the coordinates $[sst]_{\alpha\beta\gamma}$, $[stt]_{\alpha\beta\gamma}$, and their permutations. Then $p \circ (\delta_1^\ast + \delta_{3\ast})$ is given on $Q'$ by:
\begin{align*}
    [sst, stt]_{\alpha\beta\gamma} &\mapsto [sst]_{\alpha\beta\gamma} - [stt]_{\alpha\beta \gamma} \\
    [\O(1)]_{\alpha\beta\gamma} &\mapsto -[sst]_{\alpha\beta\gamma} - [sts]_{\alpha\beta\gamma} - [tss]_{\alpha\beta\gamma} \\
    [stt]_{\alpha\beta\gamma} &\mapsto [stt]_{\alpha\beta\gamma} - [sst]_{\alpha\beta\gamma} - [sts]_{\alpha\beta\gamma} \\
    \pi^\ast[C_{v_1} \times \pt]_{v_1v_2\alpha} &\mapsto 0\\
    F_{v\alpha\beta} &\mapsto 0
\end{align*}
One readily computes that the kernel of $p \circ (\delta_1^\ast + \delta_{3\ast})$ is generated by $\pi^\ast[C_{v_1} \times \pt]_{v_1v_2\alpha}$, $ F_{v\alpha\beta} $, the permutations of those two elements, and the following:
\begin{align}
    a_{\alpha\beta\gamma} &\coloneqq  [\O(1) - 2tts - stt ]_{\alpha\beta\gamma} - [sts, tts]_{\alpha\beta\gamma} - [tss, tts]_{\alpha\beta\gamma} - [sts, stt]_{\alpha\beta\gamma} \\
    b_{\alpha\beta\gamma} &\coloneqq [\O(1) - 2tts - tst]_{\alpha\beta\gamma} - [sts, tts]_{\alpha\beta\gamma} - [tss, tst]_{\alpha\beta\gamma} - [tss, tts]_{\alpha\beta\gamma} \\
    c_{\alpha\beta\gamma} & \coloneqq [\O(1) - 2tst - tts]_{\alpha\beta\gamma} - [tss, tst]_{\alpha\beta\gamma} - [tss, tts]_{\alpha\beta\gamma} - [sst, tst]_{\alpha\beta\gamma} \\
    n_{\alpha\beta\gamma} &\coloneqq [sst, stt]_{\alpha\beta\gamma} - [tss, tts]_{\alpha\beta\gamma} + [stt]_{\alpha\beta\gamma} - [tts]_{\alpha\beta\gamma}.
\end{align}

We now define \begin{align}
   \label{eq: fancy coordinate A} A_{\alpha\beta\gamma} & \coloneqq a_{\alpha\beta\gamma} - F_{\alpha t(\beta) \gamma} + F_{\alpha \beta s(\gamma)} \\
    B_{\alpha\beta\gamma} &\coloneqq b_{\alpha\beta\gamma} - F_{t(\alpha) \beta \gamma} + F_{\alpha \beta s(\gamma)} \\
      C_{\alpha\beta\gamma} &\coloneqq c_{\alpha\beta\gamma} - F_{t(\alpha) \beta \gamma} + F_{\alpha s(\beta) \gamma} \\
    D_{\alpha\beta\gamma} &\coloneqq n_{\alpha\beta\gamma} + F_{\alpha\beta t(\gamma)} - F_{s(\alpha) \beta \gamma} \\
    H_{v_1v_2 \alpha}^{(1)} &\coloneqq \pi^\ast[C_{v_1} \times \pt]_{v_1 v_2 \alpha} + \sum_{s(\delta) = v_1} F_{\delta v_2 \alpha} \\
    H_{v_1 v_2 \alpha}^{(2)} &\coloneqq \pi^\ast[\pt\times C_{v_2}]_{v_1v_2\alpha} + \sum_{s(\delta) = v_2} F_{v_1 \delta \alpha} \\
    H_{v_1\alpha v_2}^{(1)} &\coloneqq \pi^\ast[C_{v_1 } \times \pt]_{v_1\alpha v_2} + \sum_{s(\delta) = v_1} F_{ \delta \alpha v_2} \\
    H_{v_1\alpha v_2}^{(2)} &\coloneqq \pi^\ast[\pt \times C_{v_2}]_{v_1\alpha v_2} + \sum_{t(\delta) = v_2} F_{v_1 \alpha \delta} \\
    H^{(1)}_{\alpha v_1 v_2} &\coloneqq \pi^\ast[C_{v_1} \times \pt]_{\alpha v_1 v_2} + \sum_{t(\delta) = v_1} F_{\alpha \delta v_2} \\
    H^{(2)}_{\alpha v_1v_2} &\coloneqq \pi^\ast [\pt \times C_{v_2}] _{\alpha v_1 v_2} + \sum_{t(\delta) = v_2} F_{\alpha v_1 \delta}\label{eq: fancy coordinate last H}
\end{align}

In particular $Q'' \coloneqq \ker (p \circ (\delta_1^\ast + \delta_{3\ast})) \supset Q'$ is generated by the coordinates given in (\ref{eq: fancy coordinate A}) through (\ref{eq: fancy coordinate last H}), along with the coordinates $F_{v\alpha \beta}$ and their permutations.

Using this new basis, the 
 map $\delta_1^\ast + \delta_{3\ast}: Q'' \to \H[1]{2}{2}$ is now given simply by
\begin{equation}\label{eq:map on Q''}
\begin{split}
    F_{v\alpha\beta} &\mapsto -[st]_{v\alpha\beta} - [ts]_{v\alpha\beta} \\
    A_{\alpha\beta\gamma} &\mapsto -[ts]_{\partial (\alpha) \beta\gamma} \\
    B_{\alpha\beta\gamma} &\mapsto -[ts]_{\alpha \partial(\beta) \gamma}\\
    C_{\alpha \beta\gamma} &\mapsto -[ts]_{\alpha\beta\partial(\gamma)}  \\
    D_{\alpha\beta\gamma} &\mapsto -[ts]_{\partial(\alpha) \beta\gamma} - [ts]_{\alpha\beta\partial(\gamma)}\\
    H^{(1)}_{v_1 v_2\alpha} &\mapsto [ts]_{\partial^t(v_1) v_2 \alpha} \\
    H^{(2)}_{v_1 v_2\alpha} &\mapsto [ts]_{v_1\partial^t(v_2)\alpha}  \\
    H^{(1)}_{v_1 \alpha v_2} &\mapsto [ts]_{\partial^t(v_1) \alpha v_2} \\
    H^{(2)}_{v_1\alpha v_2} &\mapsto -[ts]_{v_1 \alpha \partial^t(v_2)} \\
    H^{(1)}_{\alpha v_1 v_2} &\mapsto -[ts]_{\alpha\partial^t(v_1) v_2} \\
    H^{(2)}_{\alpha v_1 v_2} &\mapsto -[ts]_{\alpha v_1 \partial^t (v_2)}
\end{split}
\end{equation}
and $Q$ is the kernel of this map.

Moreover, the relation (\ref{eq:relation from Svalphabeta}) and its permutations become: 
\begin{align}
\label{eq:relation 1 for Q in fancy coords}  0 &=   H^{(1)}_{v \partial(\alpha) \beta} - H^{(1)} _{v\alpha \partial (\beta)} + (B- C)_{\partial ^t(v) \alpha \beta} \\
  \label{eq:relation 2 for Q in fancy coords} 0 &= H^{(2)}_{\partial(\alpha) v\beta} - H^{(1)}_{\alpha v \partial(\beta)} + D_{\alpha \partial^t(v) \beta} \\
 \label{eq:relation 3 for Q in fancy coords}  0 &= H^{(2)}_{\partial(\alpha) \beta v} - H^{(2)}_{\alpha \partial(\beta) v} + (B- A)_{\alpha \beta \partial^t(v)} 
\end{align}

To compute the kernel of (\ref{eq:map on Q''}), we can first note that it contains all $(D- A - C)_{\alpha\beta\gamma}$, and then forget the $n$ and $F$ variables. By applying Calculation \ref{calc:auxiliary} below three times (one each for the maps to $[ts]_{v \alpha\beta}$, $[ts]_{\alpha v\beta}$, and $[ts]_{\alpha\beta v}$ variables),  we conclude that $Q$ is generated by the following elements (where we fix an element $v_0 \in \mathcal V$):
\begin{equation}\label{eq:boxed final generators N - A -C}
    \boxed{ (D - A - C)_{\alpha\beta\gamma}, \;\;\text{ for } \alpha, \beta,\gamma \in \mathcal E}
\end{equation}
\begin{equation}\label{eq:boxed final generators A B C}
    \boxed{  A_{\rho\alpha\beta}, B_{\alpha \rho\beta}, \text{ and }C_{\alpha\beta\rho}, \;\; \text{ for } \rho \in H_1(\Gamma), \alpha, \beta\in \mathcal E }
\end{equation}

\begin{equation}\label{eq:boxed final generators simple Hs}
\boxed{    \sum_w H^{(2)}_{v_0w\alpha}, \sum_w H^{(2)}_{v_0\alpha w},
    \sum_w H^{(1)}_{w v_0 \alpha},  \sum_w H^{(2)}_{\alpha v_0 w}, \sum_w H^{(1)}_{\alpha w v_0}, \text{ and } \sum_w H^{(1)}_{w \alpha v_0}, 
\text{for } \alpha\in \mathcal E}
\end{equation}

\begin{equation}\label{eq:boxed final generators sums of 2 Hs}
\boxed{
H^{(2)}_{ v_0 v\partial^t(w)} + H^{(2)}_{v_0 \partial^t(v) w}, 
H^{(1)}_{v v_0\partial^t(w)} +H^{(2)}_{\partial^t (v) v_0 w},   \text{ and } H^{(1)}_{v \partial^t(w) v_0} + H^{(1)}_{\partial^t(v) w v_0},
\text{for } v_0 \neq v, w\in \mathcal V}
\end{equation}

\begin{empheq}[box = \fbox]{multline}\label{eq:boxed final generators complex Hs}
    H^{(2)}_{\nu w \alpha} + A_{p(\nu) \partial^t(w) \alpha}, \;H^{(2)}_{\nu\alpha w} - A_{p(\nu) \alpha \partial^t(w)}, \\
H^{(1)}_{w \nu \alpha } + B_{\partial^t (w) p(\nu) \alpha}, \;H^{(2)}_{\alpha \nu w} - B_{\alpha p(\nu) \partial^t(w)}, \\
H^{(1)}_{w \alpha\nu} + C_{\partial^t(w) \alpha p(\nu)}, \text{ and }H^{(1)}_{\alpha w\nu}  - C_{\alpha\partial^t(w) p(\nu)}\\
\text{ for } \nu \in \Z_\l[\mathcal V]^0, w \in \mathcal V, \alpha \in \mathcal E
\end{empheq}

To complete the presentation, we write each of the relations (\ref{eq:relation 1 for Q in fancy coords}), (\ref{eq:relation 2 for Q in fancy coords}), and (\ref{eq:relation 3 for Q in fancy coords}) as sums of elements of the above basis. Recalling the elements $a_\alpha\in H_1(\Gamma)$ from \S\ref{subsec:notation for the dual graph}, the relations we obtain are:
\begin{equation}\label{eq: first boxed final relation for Q}
\boxed{     H^{(1)}_{v \partial(\alpha) \beta } + B_{\partial^t(v) p(\partial(\alpha)) \beta} + B_{\partial^t(v) N(a_\alpha) \beta}  \\=  H^{(1)}_{v\alpha \partial(\beta)} + C_{\partial^t(v)\alpha p(\partial (\beta))}  + C_{\partial^t(v)\alpha N(a_\beta)}
}
\end{equation}

\begin{equation}\label{eq: second boxed final relation for Q}
\boxed{H^{(2)}_{\partial(\alpha) v \beta} + A_{p(\partial (\alpha)) \partial^t(v) \beta} + A_{N(a_\alpha) \partial^t(v) \beta} + (D - A - C)_{\alpha \partial^t(v) \beta}\\ = H^{(1) }_{\alpha v \partial(\beta)} - C_{\alpha \partial^t(v) p(\partial (\beta))} - C_{\alpha\partial^t( v) N(a_\beta)} }
\end{equation}

\begin{equation}\label{eq: third boxed final relation for Q}
\boxed{
H^{(2)}_{\partial(\alpha) \beta v} - A_{p(\partial(\alpha)) \beta \partial^t(v)} - A_{N(a_\alpha) \beta\partial^t(v)}\\ = H^{(2)}_{\alpha \partial(\beta) v} - B_{\alpha p(\partial (\beta))\partial^t (v)} + B_{\alpha N(a_\beta )\partial^t(v)}}
\end{equation}

\end{proof}

\begin{calc}\label{calc:auxiliary}
    Let $$M = \Z_{\l}[\mathcal E]^{\otimes 3} \oplus \Z_\l[\mathcal V]^{\otimes 2} \otimes \Z_\l [\mathcal E] \oplus \Z_\l[\mathcal V] \otimes \Z_\l[\mathcal E] \otimes \Z_\l[\mathcal V],$$ and let $$f: M \to \Z_\l[\mathcal V]\otimes \Z_\l[\mathcal E]^{\otimes 2} $$
    be the map given on generators by 
    \begin{align*}
        f(\alpha\otimes \beta\otimes \gamma) &= - \partial(\alpha) \otimes \beta\otimes \gamma \\
        f(v \otimes w \otimes \alpha) &= v\otimes \partial^t(w) \otimes \alpha\\
        f(v \otimes \alpha \otimes w) &= -v \otimes \alpha\otimes \partial^t(w).
    \end{align*}
    Also fix a vertex $v_0 \in \mathcal V$. 
    Then the kernel of $f$ is freely generated by the following elements:
\begin{enumerate}
\item $$\rho\otimes\alpha\otimes \beta,\;\;\; \rho \in H_1(\Gamma), \alpha, \beta\in \mathcal E$$
    \item $$\sum_{w\in \mathcal V} v_0 \otimes w \otimes \alpha,\;\;\;  \alpha \in \mathcal E$$
   \item $$\sum_{w\in \mathcal V} v _0\otimes \alpha \otimes w,\;\;\;  \alpha \in \mathcal E$$
\item $$v_0 \otimes \partial^t(w) \otimes v + v_0 \otimes w\otimes \partial^t (v),\;\;\; v_0 \neq v, w\in \mathcal V$$
\item $$(v- v_0) \otimes  w \otimes \alpha + p(v- v_0)\otimes \partial^t (w) \otimes \alpha, \;\;\; v ,w \in \mathcal V, \alpha \in \mathcal E, v\neq v_0$$
\item $$ (v - v_0) \otimes \alpha \otimes w - p(v - v_0)\otimes \alpha\otimes \partial^t(w),\;\;\;  v,w \in \mathcal V, \alpha \in \mathcal E, v\neq v_0$$
\end{enumerate}
\end{calc}
\begin{proof}
Let $g: M \to \Z_\l[\mathcal E]^{\otimes 2}$ be the composition of $f$ with the degree map on $\Z_\l[\mathcal V]$. We will first compute the kernel of $g$. We have $g(\alpha\otimes \beta\otimes \gamma)  =0$, $g (v\otimes w \otimes \alpha) = \partial^t(w) \otimes \alpha$, and $g(v \otimes \alpha w) = -\alpha\otimes \partial^t (w)$. In particular, $\ker g$ is freely generated by the elements $\alpha \otimes \beta\otimes \gamma$, the elements $(v - v_0) \otimes \alpha\otimes w$ and $(v- v_0) \otimes w \otimes \alpha$ with $v\neq v_0$,  the elements $\sum_w v_0\otimes w\otimes \alpha$ and $\sum_w v_0 \otimes\alpha \otimes w$, and the elements
$ v_0 \otimes v \otimes \partial^t(w) + v_0 \otimes w \otimes \partial^t(v)$ with $v_0 \neq v, w$. 

Now we compute the restriction of $f$ to $\ker g$. We have
\begin{align*}
    f(\alpha \otimes \beta\otimes \gamma) &= - \partial(\alpha) \otimes \beta\otimes \gamma \\
    f(\nu \otimes \alpha\otimes w) &= -\nu \otimes \alpha \otimes \partial^t (w) \\
    f(\nu \otimes w \otimes \alpha) &= \nu \otimes \partial^t(w) \otimes \alpha \\
    f\left( \sum_w v_0 \otimes w\otimes \alpha\right) &= 0 \\
        f\left( \sum_w v_0 \otimes \alpha\otimes w\right) &= 0 \\
    f(v_0 \otimes v \otimes \partial^t(w) + v_0 \otimes w \otimes \partial^t(v)) &= 0.
\end{align*}
Noting that every $\alpha \in \Z_\l[\mathcal E]$ satisfies  $\alpha - p(\partial(\alpha)) \in H_1(\Gamma)$, this gives the claimed description. 
\end{proof}

\begin{lemma}\label{lem:delta0 pull with Q coordinates}
    In the coordinates for $Q$ given in Calculation \ref{calc:description of Q}, the map $\delta_0^\ast: \H[1]{2}{0}\to Q$ is:
        \begin{align*}
\delta_0^\ast[E(\alpha\beta\gamma)]_{t(\alpha) t(\beta) t(\gamma)} = \delta_0^\ast[E(\alpha\beta\gamma)]_{s(\alpha) s(\beta) s(\gamma)} &= (D - A - C)_{\alpha\beta\gamma} \\
   \delta_0^\ast [E(v\alpha\beta)]_{vs(\alpha) s(\beta)} = \delta_0^\ast[E(\alpha\beta\gamma)]_{vt(\alpha) t(\beta)}&= H^{(1)}_{v\alpha\partial(\beta)} + \sum_{t(\delta) = v} C_{\delta \alpha\beta} + \sum_{s(\delta) = v} (A - N)_{\delta \alpha \beta}
   \\
    \delta_0^\ast [E(\alpha v\beta)]_{s(\alpha) vs(\beta)} = \delta_0^\ast[E(\alpha v \beta )]_{t(\alpha) v t(\beta)}&= 
    H^{(1)}_{\alpha v \partial(\beta)} + \sum_{t(\delta) = v} (A - N)_{ \alpha \delta\beta} + \sum_{s(\delta) = v} C_{ \alpha \delta\beta}\\
        \delta_0^\ast [E(\alpha \beta v)]_{s(\alpha) s(\beta)v} = \delta_0^\ast[E(\alpha  \beta v)]_{t(\alpha)  t(\beta)v}&= 
H^{(2)} _{\partial(\alpha) \beta v} + \sum_{t(\delta) = v} (C- N)_{\alpha\beta \delta} + \sum_{s(\delta) = v} A_{\alpha\beta \delta}. \\
   \delta_0^\ast\pi^\ast[C_{v_1} \times C_{v_2 }\times \pt]_{v_1v_2v_3} &=  H^{(1)}_{\partial^t(v_1) v_2 v_3}  + H^{(1)}_{v_1\partial^t (v_2) v_3}\\
   \delta_0^\ast\pi^\ast[C_{v_1} \times \pt \times\, C_{v_3}]_{v_1 v_2 v_3} &= H^{(2)}_{\partial^t (v_1) v_2 v_3} + H^{(1)}_{v_1 v_2 \partial^t(v_3)}\\
   \delta_0^\ast \pi^\ast[\pt \times C_{v_1} \times C_{v_2}]_{v_1v_2 v_3} &= H^{(2)}_{v_1 \partial^t(v_2)v_3} + H^{(2)}_{v_1 v_2 \partial^t(v_3)}\\
   \delta_0^\ast\pi^\ast[ m_1\otimes m_2 \otimes [C_{v_3}]]_{v_1 v_2 v_3} &= \pi^\ast[ m_1 \otimes m_2]_{v_1 v_2 \partial^t(v_3)} 
\end{align*}
\end{lemma}
\begin{proof}
    First, we use the relations (\ref{eq:Ess eliminate}), (\ref{eq:Ett eliminate}), and (\ref{eq:Svalphabeta eliminate}) to write the image of $\delta_0^\ast$ from Lemma \ref{lemma:delta0 pull} in terms of the presentation from Calculation \ref{calc:cokernel delta2s}. This gives:
\begin{align*}
    \delta_0^\ast[E(\alpha\beta\gamma)]_{s(\alpha) s(\beta) s(\gamma)} = \delta_0^\ast [E(\alpha\beta\gamma)]_{t(\alpha) t(\beta) t(\gamma)}&= [\O(-2) + 2stt + 2tst + 2tts]_{s(\alpha) s(\beta) s(\gamma)} \\ &+ F_{\partial (\alpha) \beta \gamma} + F_{\alpha \partial (\beta)\gamma} + F_{\alpha \beta \partial( \gamma)} \\
    &+ [sst, stt]_{\alpha\beta\gamma} + [sst, tst]_{\alpha\beta\gamma} + [sts, stt]_{\alpha\beta\gamma} \\ &+ [sts, tts]_{\alpha\beta\gamma} + [tss, tts]_{\alpha\beta\gamma} + [tss, tst]_{\alpha\beta\gamma} \\
    \delta_0^\ast [E(v\alpha\beta)]_{vs(\alpha) s(\beta)} =  \delta_0^\ast[ E(v\alpha\beta)]_{vt(\alpha) t(\beta)} &= \pi^\ast[C_v \times \pt]_{v\alpha \partial(\beta)} + (\operatorname{sdeg}(v) - \operatorname{tdeg}(v))F_{v\alpha\beta}\\ &- \sum_{t(\delta) = v} ([sst, tst]_{\delta\alpha\beta} + [tss, tst]_{\delta\alpha\beta} + [tss, tts]_{\delta\alpha\beta} \\ &+ [\O(-1) + 2tst + tts]_{\delta\alpha\beta} - F_{\delta s(\alpha) \beta}) \\
    &- \sum_{s(\delta) = v} ([sts, stt]_{\delta\alpha\beta} + [sts, tts]_{\delta\alpha\beta} + [sst, stt]_{\delta\alpha\beta}\\ & +[\O(-1) + 2stt + tts]_{\delta\alpha\beta} + F_{\delta t(\alpha) \beta})\\
\end{align*}
Now we just rewrite these in the basis introduced in Calculation \ref{calc:description of Q}.
\end{proof}

\begin{notation}
   For three $\Z_\l$-modules $A$, $B$, and $C$, we write 
    $$\bigoplus_{\sigma \in C_3} (A \otimes B\otimes C)^\sigma \coloneqq A\otimes B \otimes C \oplus B\otimes C \otimes A \oplus C \otimes A \otimes B.$$ 
    We view this as a $\Z_\l$-module with $C_3$-action, which extends to an $S_3$-action if given an identification $A = B$ or $B = C$ or $A = C$. 
   Likewise, we write 
   $$\bigoplus_{\sigma\in S_3} (A \otimes B\otimes C)^\sigma \coloneqq A\otimes B \otimes C \oplus B\otimes C \otimes A \oplus C \otimes A \otimes B \oplus A\otimes C\otimes B \oplus B \otimes A \otimes C \oplus C \otimes B \otimes A,$$ viewed as a $\Z_\l$-module with $S_3$-action. 
\end{notation}

\begin{lemma}\label{lem:E212}
    We have an isomorphism  \begin{equation*}
        \begin{split}
            E_2^{1, 2} (1) \cong \bigoplus_{\sigma \in C_3} \left(H^1(\Gamma) \otimes H^1(\Gamma) \otimes H_1(\Gamma)\right)^\sigma \oplus \bigoplus_{\sigma \in S_3}\left( H^1(\Gamma) \otimes H^2(C_{\overline K}, \Z_\l(1)) \otimes H^0(C_{\overline K}, \Z_\l)\right)^\sigma\\
            \oplus \bigoplus_{\sigma \in C_3} (M_C\otimes M_C (1)\otimes H^1(\Gamma))^\sigma
        \end{split}
    \end{equation*}
    Under the description in Calculation \ref{calc:description of Q}, the quotient $Q\twoheadrightarrow E_2^{1, 2}(1)$ is given by:
    \begin{align*}
        A_{\rho\alpha\beta} &\mapsto \rho \otimes b_{\alpha} \otimes b_{\beta} \\
        B_{\alpha\rho\beta} &\mapsto -b_\alpha \otimes \rho \otimes b_\beta \\
        C_{\alpha\beta\rho} &\mapsto b_\alpha \otimes b_\beta \otimes \rho, \;\; \forall \rho \in H_1(\Gamma), \alpha,\beta\in \mathcal E \\
        \pi^\ast[m_1 \otimes m_2]_{v_1 v_2 \alpha} &\mapsto m_1 \otimes m_2 \otimes b_\alpha, \;\; \forall m_i \in M_{C_{v_i}}, \alpha \in \mathcal E\\
\sum_w H^{(2)}_{v_0w \alpha} &\mapsto [\pt] \otimes [C_{\overline K}] \otimes b_\alpha \\ 
\sum_w H^{(2)}_{v_0 \alpha w} &\mapsto [\pt]  \otimes  [C_{\overline K}] \otimes b_\alpha \\ 
\sum_w H^{(1)}_{wv _0\alpha} &\mapsto  [C_{\overline K}] \otimes [\pt] \otimes b_\alpha \\ 
\sum_w H^{(2)}_{ \alpha v_0w} &\mapsto b_\alpha   \otimes [\pt] \otimes [C_{\overline K}]  \\ 
\sum_w H^{(1)}_{ \alpha wv_0} &\mapsto b_\alpha   \otimes [C_{\overline K}] \otimes [\pt]  \\ 
\sum_w H^{(1)}_{w \alpha v_0} &\mapsto [C_{\overline K}] \otimes b_\alpha    \otimes [\pt]    \end{align*}
    with the other generators from (\ref{eq:boxed final generators N - A -C}), (\ref{eq:boxed final generators sums of 2 Hs}), and (\ref{eq:boxed final generators complex Hs})  all going to 0.
\end{lemma}
\begin{proof}
    To obtain $E_2^{1,2}(1)$, we must take the quotient of $Q$ by the image of $$\delta_0^\ast: \H[1]{2}{0} \to \H[1]{2}{1},$$ which is computed in Lemma \ref{lem:delta0 pull with Q coordinates}.

Now we mod out $Q$ by the above relations. First we have set the $(D - A - C)_{\alpha\beta\gamma}$ to 0, so 
we can eliminate the variable $N$ by setting $N = A + C$. Then the remaining relations coming from Lemma \ref{lem:delta0 pull with Q coordinates} are:
\begin{align}
    \label{eq:first in Q quotient}    H^{(1)}_{v\alpha \partial(\beta)} &= -C_{\partial^t (v) \alpha \beta}\\
\label{eq:Q quotient 2}H^{(1)}_{\alpha v \partial(\beta)} &= C_{\alpha \partial^t(v) \beta} \\ 
\label{eq:Q quotient 3}
H^{(2)}_{\partial (\alpha) \beta v} &= A_{\partial^t(v) \alpha\beta} \\
\label{eq:Q quotient 4}
H^{(1)}_{\partial^t(v_1) v_2 v_3} &= - H^{(1)} _{v_1 \partial^t(v_2) v_3} \\
\label{eq:Q quotient 5}
H^{(2)}_{\partial^t(v_1) v_2 v_3} &= - H^{(1)}_{v_1v_2 \partial^t(v_3)} \\
\label{eq:Q quotient 6}
H^{(2)}_{v_1 \partial^t(v_2) v_3} &= - H^{(2)}_{v_1 v_2 \partial^t (v_3)} \\
\label{eq:Q quotient 7}
\pi^\ast[m_1 \otimes m_2]_{v_1 v_2 \partial^t(v_3)} &= 0 
\end{align}

We also still have the relations from (\ref{eq:relation 1 for Q in fancy coords}), (\ref{eq:relation 2 for Q in fancy coords}), (\ref{eq:relation 3 for Q in fancy coords}):
\begin{equation}\label{eq:reminder of Q relations}
\begin{split}
  0 &=   H^{(1)}_{v \partial(\alpha) \beta} - H^{(1)} _{v\alpha \partial (\beta)} + (B- C)_{\partial ^t(v) \alpha \beta} \\
  0 &= H^{(2)}_{\partial(\alpha) v\beta} - H^{(1)}_{\alpha v \partial(\beta)} + (A + C)_{\alpha \partial^t(v) \beta} \\
  0 &= H^{(2)}_{\partial(\alpha) \beta v} - H^{(2)}_{\alpha \partial(\beta) v} + (B- A)_{\alpha \beta \partial^t(v)}
  \end{split}
  \end{equation}

  Combined with the first three relations starting in (\ref{eq:first in Q quotient}), we can forget about (\ref{eq:reminder of Q relations}) and replace them with:
  \begin{align}
      \label{eq:Q quotient 8}H^{(1)}_{v\partial(\alpha) \beta} &= - B_{\partial^t (v) \alpha \beta} \\
     \label{eq:Q quotient 9} H^{(2)}_{\partial(\alpha) v \beta} &= - A_{\alpha \partial^t(v) \beta} \\
     \label{eq:Q quotient 10} H^{(2)}_{\alpha \partial(\beta) v} &= B_{\alpha \beta \partial^t(v)}. 
  \end{align}

  The coordinates $\pi^\ast[m_1 \otimes m_2]_{v_1 v_2 \alpha}$, with the only relation (\ref{eq:Q quotient 7}), give  the third factor of $E_2^{1,2}(2)$.

  So are considering the  module generated  by (\ref{eq:boxed final generators A B C}), (\ref{eq:boxed final generators simple Hs}), (\ref{eq:boxed final generators sums of 2 Hs}), and (\ref{eq:boxed final generators complex Hs}), modulo the relations (\ref{eq:first in Q quotient}), (\ref{eq:Q quotient 2}), (\ref{eq:Q quotient 3}), (\ref{eq:Q quotient 4}), (\ref{eq:Q quotient 5}), (\ref{eq:Q quotient 6}),  (\ref{eq:Q quotient 8}), (\ref{eq:Q quotient 9}), and (\ref{eq:Q quotient 10}). Clearly the only generators that survive are those in (\ref{eq:boxed final generators A B C}) and (\ref{eq:boxed final generators simple Hs}). It remains to compute the relations among these remaining generators; i.e. the linear combinations of the relations (\ref{eq:first in Q quotient}) through (\ref{eq:Q quotient 6}) and (\ref{eq:Q quotient 8}), (\ref{eq:Q quotient 9}), (\ref{eq:Q quotient 10}) that involve only (\ref{eq:boxed final generators A B C}) and (\ref{eq:boxed final generators simple Hs}). 

A bit of direct calculation shows that the remaining relations are:
\begin{equation}
    \begin{split}
        \sum_{w} H^{(1)}_{\partial^t (v_1) w v_0}  = \sum_{w} H^{(1)}_{w \partial^t(v_2)v_0 } 
        = \sum_{w} H^{(2)}_{ \partial^t(v_1) v_0 w} =\\
        \sum_w H^{(1)}_{w v_0 \partial^t(v_3)} = \sum_w H^{(2)}_{v_0 \partial^t(v_2) w} = \sum_ w H^{(2)}_{v_0 w \partial^t(v_3)} = 0
    \end{split}
\end{equation}
and 
\begin{equation}
\begin{split}
  A_{\rho \partial^t(v) \alpha} = A_{\rho \alpha \partial^t(v) }= C_{\partial^t(v) \alpha\rho} =\\ C_{\alpha \partial^t(v) \rho} = B_{\partial^t(v) \rho \alpha} = B_{\alpha\rho\partial^t(v)} = 0
  \end{split}
\end{equation}
for $\rho \in H_1(\Gamma)$.  These relations prove the rest of the lemma.
\end{proof}
We highlight the following fact from the proof, which will be needed later.
\begin{cor}\label{cor:for Ceresa preimage certain relation}
    The image $\mathrm d_1^{0,2} (E_1^{0, 2}(1))$ contains $H^{(1)}_{v\partial(\alpha) \beta} + B_{\partial^t(v) \alpha\beta}$ and $(D - A - C)_{\alpha\beta\gamma}$. 
\end{cor}
\begin{proof}
    By the proof of Lemma \ref{lem:E212}, the relations $(D- A - C)_{\alpha\beta\gamma} = 0 $ and  $H^{(1)}_{v\partial(\alpha) \beta} = -  B_{\partial^t(v) \alpha\beta}$  both hold in $E_2^{1,2}(1)$. 
\end{proof}

\begin{lemma}\label{lem:delta1 on Q}
    Under the description for $Q$ in Calculation \ref{calc:description of Q}, the map $\delta_{1\ast}: Q \to \H[2]{4}{0}$ is given by:
\begin{align*}
    \delta_{1\ast} A_{\rho\beta\gamma} &=  x_{\rho\beta\gamma} - y_{t(\rho) \beta\gamma} - y_{\rho t(\beta) \gamma} - y_{\rho\beta s(\gamma)} \\
        \delta_{1\ast} B_{\alpha\rho\gamma} & = x_{\alpha\rho\gamma} - y_{t(\alpha) \rho \gamma} - y_{\alpha t(\rho) \gamma} - y_{\alpha \rho s(\gamma)}  \\
     \delta_{1\ast} C_{\alpha\beta\rho} &= x_{\alpha\beta\rho} - y_{t(\alpha) \beta \rho} - y_{\alpha s(\beta) \rho} - y_{\alpha\beta t(\rho)} 
\\
        \delta_{1\ast} (D - A - C)_{\alpha\beta\gamma} &=  - 2x_{\alpha\beta\gamma} + y_{t(\alpha) \beta\gamma} + y_{s(\alpha) \beta \gamma} + y_{\alpha t(\beta) \gamma} + y_{\alpha s(\beta) \gamma} + y_{\alpha \beta t(\gamma)} + y_{ \alpha\beta s(\gamma)}\\
\delta_{1\ast}\left(\sum_v H^{(2)}_{v_0 v \alpha} \right) &= \sum_v L^{(2)}_{v_0 v \partial(\alpha)} \\
\delta_{1\ast}\left(\sum_v H^{(2)}_{v_0 \alpha v} \right) &= \sum_v L^{(3)}_{v_0 \partial(\alpha) v} \\
\delta_{1\ast}\left(\sum_v H^{(1)}_{vv_0  \alpha} \right) &= \sum_v L^{(1)}_{vv_0  \partial(\alpha)} \\
\delta_{1\ast}\left(\sum_v H^{(2)}_{\alpha v_0  v} \right) &= \sum_v L^{(3)}_{ \partial(\alpha) v_0 v} \\
\delta_{1\ast}\left(\sum_v H^{(1)}_{\alpha vv_0  } \right) &= \sum_v L^{(2)}_{ \partial(\alpha)v v_0 } \\
\delta_{1\ast}\left(\sum_v H^{(1)}_{v\alpha v_0  } \right) &= \sum_v L^{(1)}_{ v\partial(\alpha) v_0 } \\
\delta_{1\ast}\left(H^{(2)}_{v_0 v \partial^t (w)} + H^{(2)}_{v_0 \partial^t(v) w}\right) &= L^{(2)}_{v_0 v \Delta w}   +L^{(3)}_{v_0 \Delta v w} + y_{v_0 \partial^t(v) \partial^t(w)}  \\
\delta_{1\ast} \left(H^{(1)}_{vv_0 \partial^t(w)} + H^{(2)}_{\partial^t(v) v_0 w}\right) &= L^{(1)}_{v v_0 \Delta w} +L^{(3)}_{\Delta v v_0 w} + y_{\partial^t(v) v_0 \partial^t(w)} \\
\delta_{1\ast} \left(H^{(1)}_{v\partial^t(w)v_0} + H^{(1)}_{\partial^t(v) w v_0}\right) &= L^{(1)}_{v \Delta w v_0} + L^{(2)}_{\Delta v wv_0} + y_{\partial^t(v)\partial^t(w) v_0} 
\\
      \delta_{1\ast} \pi^\ast[m_1\otimes m_2]_{v_1 v_2 \alpha} &= \pi^\ast[m_1 \otimes m_2 \otimes [\pt]]_{v_1 v_2 \partial(\alpha)}
\end{align*}
\end{lemma}
    Recall the graph Laplacian $\Delta$ was defined in (\ref{eq: Delta is graph Laplacian}).

\begin{proof}
    From Lemma \ref{lem:deltas for X1 push} and the description of the coordinates in Calculation \ref{calc:description of Q}, we calculate:
        \begin{align*}
        \delta_{1\ast} A_{\alpha\beta\gamma} &=  x_{\alpha\beta\gamma} - y_{t(\alpha) \beta\gamma} - y_{\alpha t(\beta) \gamma} - y_{\alpha\beta s(\gamma)}  + y^s_{\partial(\alpha) \beta \gamma}\\
        \delta_{1\ast} B_{\alpha\beta\gamma} & = x_{\alpha\beta\gamma} - y_{t(\alpha) \beta \gamma} - y_{\alpha t(\beta) \gamma} - y_{\alpha \beta s(\gamma)}  + y^s_{\alpha \partial(\beta) \gamma}  \\
                \delta_{1\ast} C_{\alpha\beta\gamma} &= x_{\alpha\beta\gamma} - y_{t(\alpha) \beta \gamma} - y_{\alpha s(\beta) \gamma} - y_{\alpha\beta t(\gamma)} + y^s_{\alpha \beta \partial(\gamma)}
\\
        \delta_{1\ast} (D - A - C)_{\alpha\beta\gamma} &=  - 2x_{\alpha\beta\gamma} + y_{t(\alpha) \beta\gamma} + y_{s(\alpha) \beta \gamma} + y_{\alpha t(\beta) \gamma} + y_{\alpha s(\beta) \gamma} + y_{\alpha \beta t(\gamma)} + y_{ \alpha\beta s(\gamma)}\\
        \delta_{1\ast} H^{(1)}_{v_1 v_2 \alpha} &= 
         L^{(1)}_{v_1v_2 \partial(\alpha)}  
        + y_{\partial^t(v_1) v_2 \alpha} - y^s_{\partial^t(v_1) v_2 \alpha}  \\
        \delta_{1\ast} H^{(2)}_{v_1 v_2 \alpha} &= 
        L^{(2)}_{v_1v_2\partial(\alpha)}   + y_{v_1\partial^t(v_2)  \alpha} - y^s_{v_1\partial^t(v_2) \alpha} 
        \\
        \delta_{1\ast} H^{(1)}_{v_1\alpha v_2} &= L^{(1)}_{v_1\partial(\alpha) v_2} + y_{\partial^t(v_1)  \alpha v_1} - y^s_{\partial^t(v_1)  \alpha v_2} \\
        \delta_{1\ast} H^{(2)}_{v_1\alpha v_2} &= L^{(3)}_{v_1 \partial(\alpha) v_2} + y^s_{v_1 \alpha \partial^t(v_2)} \\
        \delta_{1\ast} H^{(1)}_{\alpha v_1 v_2} &= L^{(2)}_{\partial(\alpha) v_1 v_2} + y^s_{\alpha \partial^t(v_1) v_2} \\
        \delta_{1\ast} H^{(2)}_{\alpha v_1 v_2}& = L^{(3)}_{\partial(\alpha) v_1 v_2} + y^s_{\alpha v_1 \partial^t(v_2)} \\
              \delta_{1\ast} \pi^\ast[m_1\otimes m_2]_{v_1 v_2 \alpha} &= \pi^\ast[m_1 \otimes m_2 \otimes [\pt]]_{v_1 v_2 \partial(\alpha)}.
    \end{align*}
The lemma follows. 

\end{proof}

\begin{lemma}\label{lem:E2-14}
    There is an isomorphism
    \begin{equation*}
        \begin{split}
            E_2^{-1, 4} (2) \cong \bigoplus_{\sigma \in C_3} \left(H_1(\Gamma) \otimes H_1(\Gamma) \otimes H^1(\Gamma)\right)^\sigma \oplus \bigoplus_{\sigma \in S_3}\left( H_1(\Gamma) \otimes H^2(C_{\overline K}, \Z_\l(1)) \otimes H^0(C_{\overline K}, \Z_\l)\right)^\sigma\\
            \oplus \bigoplus_{\sigma \in C_3} (M_C\otimes M_C (1)\otimes H_1(\Gamma))^\sigma,
        \end{split}
    \end{equation*}
and the embedding $  E_2^{-1, 4}(2)\hookrightarrow Q$ is given in the coordinates of Calculation \ref{calc:description of Q} by: 
\begin{align*}
    \rho_1 \otimes \rho_2 \otimes \alpha &\mapsto (A - B)_{\rho_1 \rho_2 \alpha} \\
    \rho_1 \otimes \alpha \otimes \rho_2 &\mapsto (A + C + (D - A - C))_{\rho_1 \alpha \rho_2} \\
    \alpha\otimes \rho_1\otimes \rho_2 &\mapsto (C- B)_{\alpha \rho_1 \rho_2}\\
    \rho\otimes [C_{\overline K}] \otimes [\pt] &\mapsto \sum_w H^{(1)}_{
\rho w v_0 }  \\
\rho\otimes [\pt] \otimes [C_{\overline K}] &\mapsto \sum_w H^{(2)}_{\rho v_0 w} \\
[C_{\overline K}]\otimes[\pt] \otimes \rho & \mapsto\sum_w H^{(1)}_{wv_0 \rho} \\
[C_{\overline K}]\otimes \rho\otimes[\pt] &\mapsto \sum_w H^{(1)}_{w\rho v_0} \\
[\pt] \otimes \rho \otimes [C_{\overline K}] &\mapsto \sum_w H^{(2)}_{v_0 \rho w} \\
[\pt] \otimes [C_{\overline K}] \otimes \rho &\mapsto \sum_w H^{(2)}_{v_0 w \rho}\\
       \sigma(m_1 \otimes m_2 \otimes \rho) &\mapsto \sigma(\pi^\ast[m_1\otimes m_2]_{v_1v_2 \rho}).
\end{align*}
\end{lemma}

    \begin{proof}
We must calculate the kernel of $\delta_{1\ast}: Q \to \H[2]{4}{0}$. The third summand in $E_2^{-1,4}(2)$ is spanned by the elements $\pi^\ast[m_1 \otimes m_2]_{v_1 v_2 \alpha}$, which do lie in $\ker(\delta_{1*})$ and moreover satisfy the final relation in Lemma \ref{lem:deltas for X1 push}. We ignore these from now on.

Next let $f$ be the composite of $\delta_{1\ast}$ with the projection to the $L^{(i)}$ coordinates. In the coordinates for $Q$ introduced in (\ref{eq:boxed final generators N - A -C})-(\ref{eq:boxed final generators complex Hs}), we have:

\begin{align*}
    f(A_{\alpha\beta\gamma}) &= 0\\
    f(B_{\alpha\beta\gamma}) &= 0\\
    f(C_{\alpha\beta\gamma}) &= 0\\
    f((D - A - C)_{\alpha\beta\gamma}) &= 0\\
    f\left(\sum_w H^{(1)}_{w v \alpha}\right) &= \sum_wL^{(1)}_{wv \partial(\alpha) } \\
    f\left(\sum_w H^{(1)}_{w \alpha v}\right) &= \sum_wL^{(1)}_{w\partial(\alpha) v}  \\
    f\left(\sum_w H^{(2)}_{vw \alpha}\right) &=\sum_w L^{(2)}_{vw \partial(\alpha) } \\
    f\left(\sum_w H^{(1)}_{\alpha w v \alpha}\right) &= \sum_wL^{(2)}_{\partial(\alpha) wv } \\
    f\left(\sum_w H^{(2)}_{\alpha vw}\right) &= \sum_wL^{(3)}_{\partial(\alpha) vw } \\
     f\left(\sum_w H^{(2)}_{v  \alpha w}\right) &= \sum_wL^{(3)}_{v \partial(\alpha)w } \\   
     f(H^{(2)}_{v_0 v \partial^t(w)} + H^{(2)}_{v_0 \partial^t(v) w})& = L^{(2)}_{v_0 v \Delta(w)} + L^{(3)}_{v_0 \Delta(v) w} \\
     f(H^{(1)}_{vv_0 \partial^t(w)} + H^{(2)}_{\partial^t(v) v_0 w})& = L^{(1)}_{v v_0 \Delta w} + L^{(3)}_{\Delta v v_0 w} \\
     f(H^{(1)}_{v \partial^t(w) v_0} + H^{(1)}_{\partial^t(v) w v_0}) &= L^{(1)}_{v \Delta w v_0} + L^{(2)}_{\Delta v w v_0} \\
     f(H^{(2)}_{\nu w \alpha} + A_{p(\nu) \partial^t(w) \alpha}) &= L^{(2)}_{\nu w \partial(\alpha)} \\
    f( H^{(2)}_{\nu\alpha w} - A_{p(\nu) \alpha \partial^t(w)}) &= L^{(3)}_{\nu \partial(\alpha) w}\\
f(H^{(1)}_{w \nu \alpha } + B_{\partial^t (w) p(\nu) \alpha}) &= L^{(1)}_{w\nu \partial(\alpha)} \\ f(H^{(2)}_{\alpha \nu w} - B_{\alpha p(\nu) \partial^t(w)}) &= L^{(3)}_{\partial(\alpha) \nu w} \\
f(H^{(1)}_{w \alpha\nu} + C_{\partial^t(w) \alpha p(\nu)}) &= L^{(1)}_{w \partial(\alpha) \nu}\\ 
f(H^{(1)}_{\alpha w\nu}  - C_{\alpha\partial^t(w) p(\nu)}) &= 
L^{(2)}_{\partial(\alpha) w\nu}
\end{align*}
    We first note that $Q_1 \coloneqq \ker f$ is contained in the submodule of $Q$ spanned by all the generators except $H^{(1)}_{v\partial^t(w) v_0} + H^{(1)}_{\partial^t(v) w v_0}$ (recalling here that $v_0 \neq v, w$). Indeed, this can be seen from the above equations by projecting to the coordinates $L^{(1)}_{v_1 v_2 v_3}$ -- which span a module isomorphic to $\Z_\l[\mathcal V]^{\otimes 3}$ --  and then applying the degree map on the third tensor factor. Repeating this argument under various permutations, we see that $Q_1$ is contained in the submodule of $Q$ spanned without the three generators from (\ref{eq:boxed final generators sums of 2 Hs}). Then inspecting the remaining generators,  $Q_1$ is the submodule of $Q$ spanned by $\sum_w H^{(1)}_{w v \rho}$, $\sum_w H^{(1)}_{w \rho v}$, $\sum_w H^{(2)}_{v w \rho}$, $\sum_w H^{(1)}_{\rho w v}$, $\sum_w H^{(2)}_{\rho vw}$, and $\sum_w H^{(2)}_{v\rho w}$ with $\rho \in H_1(\Gamma)$, along with the generators (\ref{eq:boxed final generators A B C}) and (\ref{eq:boxed final generators N - A -C}). 
    So when restricted to $Q_1$, the map $\delta_{1\ast}$ is given by:
    \begin{align*}
                \delta_{1\ast} A_{\rho\alpha\beta} &=  x_{\rho\alpha\beta} - y_{t(\rho) \alpha\beta} - y_{\rho t(\alpha) \beta} - y_{\rho \alpha s(\beta)}  \\
        \delta_{1\ast} B_{\alpha\rho \beta} & = x_{\alpha\rho\beta} - y_{t(\alpha) \rho\beta } - y_{\alpha t(\rho) \beta} - y_{\alpha \rho s(\beta)}  \\
                \delta_{1\ast} C_{\alpha\beta\rho} &= x_{\alpha\beta\rho} - y_{t(\alpha) \beta \rho} - y_{\alpha s(\beta) \rho} - y_{\alpha\beta t(\rho)} \\
        \delta_{1\ast} (D - A - C)_{\alpha\beta\gamma} &=  - 2x_{\alpha\beta\gamma} + y_{t(\alpha) \beta\gamma} + y_{s(\alpha) \beta \gamma} + y_{\alpha t(\beta) \gamma} + y_{\alpha s(\beta) \gamma} + y_{\alpha \beta t(\gamma)} + y_{ \alpha\beta s(\gamma)}\\
        \delta_{1\ast}\left( \sum_w H^{(1)}_{w v_0\rho} \right) &=
\delta_{1\ast}\left(\sum_w H^{(1)}_{w \rho v_0}\right) = \delta_{1\ast} \left(\sum_w H^{(2)}_{v_0 w \rho}\right) = 
\delta_{1\ast} \left(\sum_w H^{(1)}_{\rho w v_0}\right) \\ &= 
\delta_{1\ast} \left(\sum_w H^{(2)}_{\rho v_0w}\right) = 
\delta_{1\ast} \left(\sum_w H^{(2)}_{v_0\rho w}\right) = 0
    \end{align*}

Clearly the last two rows give rise to the second direct summand $H_1(\Gamma)^{\oplus 6}$ of $E_2^{-1,4}(2)$. 

Next we show that the classes $X_{\rho\rho'\gamma}:=(A-B)_{\rho\rho'\gamma}$, $Y_{\alpha\rho\rho'}:=(C-B)_{\alpha\rho\rho'}$ and $Z_{\rho\beta\rho'}:=(A+C + D - A - C)_{\rho\beta\rho'}$, with $\rho,\rho'\in H_1(\Gamma)$, span a submodule isomorphic to the first summand in the statement of the lemma, via the explicit map given there. First observe that these elements are indeed in the kernel of $\delta_{1*}$, by the formulas above. Composing $\delta_{1*}$ with the projection onto the $x_{\alpha\beta\gamma}$ classes, we see that this kernel lies in the span of the classes $X_{\alpha\beta\gamma}, Y_{\alpha\beta\gamma}, Z_{\alpha\beta\gamma}$, where $\alpha, \beta, \gamma \in \Z[\mathcal{E}]$ (not necessarily in $H_1(\Gamma)$).

A general element of this kernel is therefore of the form 
\[z = \sum_{(\beta,\gamma) \in \mathcal{E}^2}( X_{\alpha\beta\gamma} + Y_{\alpha'\beta\gamma} + Z_{\alpha''\beta\gamma}),\] where $\alpha, \alpha', \alpha''$ are elements of $\Z[\mathcal{E}]$ (whose dependence on $\beta$ and $\gamma$ is suppressed, for ease of notation). Let us write $y_{v\beta\gamma} = y^s_{v\beta\gamma} + y^t_{v\beta\gamma}$ and similarly for other permutations of indices. We extend this notation by linearity in the usual way as explained in \S\ref{subsec:other conventions}, e.g.\ $y_{\partial(\alpha)\beta\gamma} = y_{t(\alpha)\beta\gamma} - y_{s(\alpha)\beta\gamma}$.  Projecting $\delta_{1*}(z)$ onto the $y_{v\beta\gamma}$ classes, we compute (using Lemma \ref{lem:delta1 on Q}) that for each fixed $\beta$ and $\gamma$, the class $y^s_{\partial(\alpha)\beta\gamma} - y^t_{\partial(\alpha'')\beta\gamma}$ vanishes. 
This forces $\partial(\alpha) = 0 = \partial(\alpha'')$. 
Similarly, writing $z = \sum_{\alpha,\gamma} (X_{\alpha\beta\gamma} + Y_{\alpha\beta'\gamma} + Z_{\alpha\beta''\gamma})$, and projecting $\delta_{1*}(z)$ onto the $y_{\alpha v\gamma}$ classes, we find that $y^t_{\alpha\partial(\beta')\gamma} - y^s_{\alpha\partial(\beta)\gamma} = 0$. This forces $\partial(\beta) = 0 = \partial(\beta')$. 
Finally, writing $z = \sum_{\alpha,\beta} (X_{\alpha\beta\gamma} + Y_{\alpha\beta\gamma'} + Z_{\alpha\beta\gamma''})$, and projecting $\delta_{1*}(z)$ onto the $y_{\alpha\beta v}$ classes, gives $y^s_{\alpha\beta\partial(\gamma'')} - y^t_{\alpha\beta\partial(\gamma')} = 0$, which shows that $\partial(\gamma') = 0 = \partial(\gamma'')$.

These vanishing statements exactly show that the classes $X_{\rho\rho'\gamma}, Y_{\alpha\rho\rho'}$, and $Z_{\rho\beta\rho'}$, with $\rho,\rho' \in H_1(\Gamma)$,  span this summand.  Relations (\ref{eq:relation 1 for Q in fancy coords})-(\ref{eq:relation 3 for Q in fancy coords}) show that classes of the form $X_{\rho\rho'\partial^t(v)}$, $Y_{\partial^t(v)\rho \rho'}$, and $Z_{\rho\partial^t(v)\rho'}$ are all zero, which finishes the proof. \end{proof}
\section{Results on degeneracy at the $E_2$ page}\label{sec: degeneracy at E_2}
Our results on degeneracy of the weight spectral sequence all depend crucially on the following. 
\begin{prop}
\label{prop:l adic degeneration}
    If $\Lambda = \Q_\l$, then $E_1^{p, q} \otimes \mathbb Q_\l$ degenerates at the $E_2$ page.
\end{prop}
\begin{proof}
This is the main result of \cite{MR1771570}.
\end{proof}
From now on, we assume the coefficient ring $\Lambda$ is $\Z_\l$. 
\begin{lemma}\label{lem:some torsionfree terms degree 4}
    The terms $E_2^{p, 4 - p}$ for $p \geq -1$ are all $\l$-torsion-free.
\end{lemma}
\begin{proof}
We first note that $E_1^{p, 4- p} = 0$ for $p \geq 3$, so we only need to consider $p = -1, 0, 1, 2$. 
In particular, it suffices to show that the cokernels of all the following maps are $\l$-torsion-free:
\begin{align}
    \mathrm d_1^{-2,5}: H^1(X^{(2)}, \Z_\l) &\to H^3(X^{(1)}, \Z_\l(1))  &\;\;(p = -1)\label{eq:for p = -1}\\
    \mathrm d_1^{-1,4}: H^2(X^{(1)}, \Z_\l(1))\oplus H^0(X^{(3)}, \Z_\l) &\to H^4(X^{(0)}, \Z_\l(2)) \oplus H^2(X^{(2)}, \Z_\l(1)) & (p = 0)\label{eq:for p = 0}\\ 
    \mathrm d_1^{0, 3}: H^3(X^{(0)}, \Z_\l(1)) \oplus H^1(X^{(2)}, \Z_\l) &\to H^3(X^{(1)}, \Z_\l(1)) & (p = 1)\label{eq:for p = 1} \\
    \mathrm d_1^{1,2}: H^2(X^{(1)}, \Z_\l(1)) \oplus H^0(X^{(3)}, \Z_\l) &\to H^2(X^{(2)}, \Z_\l(1)) & (p = 2).\label{eq:for p = 2}
\end{align}
First we handle (\ref{eq:for p = 0}) and (\ref{eq:for p = 2}).  Since the sources and targets of  the maps  are $\l$-torsion-free, it is equivalent to show that the cokernels of the Poincar\'e dual maps 
\begin{align}
    \mathrm d_1^{0, 2}:    H^2(X^{(0)}, \Z_\l(1)) \oplus H^0(X^{(2)}, \Z_\l) &\to H^2(X^{(1)}, \Z_\l(1)) \oplus H^0(X^{(3)}, \Z_\l) 
\label{eq:for p = 0 dual}\\
      \mathrm d_1^{-2, 4}:    H^0(X^{(2)}, \Z_\l) &\to H^2(X^{(1)}, \Z_\l(1)) \oplus H^0(X^{(3)}, \Z_\l)
\label{eq:for p = 2 dual}
\end{align}
are torsion-free. We have the exact sequences
$$0 \to E_2^{1,2} \to \coker \mathrm d_1^{0,2} \to E_1^{2,2}$$
and $$0 \to E_2^{-1, 4} \to \coker \mathrm d_1^{-2,4} \to E_1^{0, 4},$$
which immediately imply that the cokernels of (\ref{eq:for p = 0 dual}) and (\ref{eq:for p = 2 dual})
are torsion-free. 
Now we turn to checking that (\ref{eq:for p = -1}) has torsion-free cokernel.
Let $H^3(X^{(1)}, \Z_\l(1)) = A \oplus B$ be the decomposition into coordinates of the form $[m]_{v\alpha\beta} \cup S_{v\alpha\beta}$ (or permutations thereof), and of the form $\pi^\ast[ m\otimes [\pt]]_{v_1v_2 \alpha}$ (or permutations thereof). Denote by $\mathrm{pr}_A$ and $\mathrm{pr}_B$ the projections. 
We see from Lemma \ref{lem:maps on H^3 X(0)} that $\left(\mathrm d_1^{-2,5} \right)^{-1} (B)$ is spanned by vectors of the form $[m]_{v\alpha\beta, st} - [m]_{v\alpha\beta, ts}$ (or permutations thereof), and on the other hand $\mathrm{pr}_A \circ \mathrm d_1^{-2, 5} $ is surjective. Then we can identify
\begin{equation}
    \coker \mathrm d_1^{-2, 5} = \frac{B}{\im d_1^{-2,5} \cap B} = \frac{B}{\mathrm{Span}_{\Z_\l} \set{\pi^\ast[m \otimes [\pt]]_{v \partial(\alpha) \beta} - \pi^\ast[m\otimes [\pt]]_{v \alpha\partial(\beta)} + \textrm{permutations}}}.
\end{equation}
In particular, it suffices to show that the cokernel of 
\begin{align*}
    \Z_\l[\mathcal E] \otimes \Z_\l [\mathcal E] &\to\Z_\l[\mathcal V] \otimes \Z_\l[\mathcal E] \oplus \Z_\l[\mathcal E] \otimes \Z_\l[\mathcal V] \\
    \alpha\otimes \beta &\mapsto \partial(\alpha) \otimes \beta - \alpha  \otimes \partial(\beta)
\end{align*}
is torsion-free. This is an elementary calculation which we leave to the reader. 

Similarly, let us now check that (\ref{eq:for p = 1}) has torsion-free cokernel. Again inspecting lemma \ref{lem:maps on H^3 X(0)}, $\left(\mathrm d_1^{0, 3}\right)^{-1} (B)$ is spanned by vectors of the form $\pi^\ast[m_1 \otimes [C_{v_2}] \otimes [\pt]]_{v_1v_2v_3}$; $[m]_{v\alpha\beta, vs(\alpha) s(\beta)} + [m]_{v\alpha\beta, st}$; $[m]_{v\alpha\beta, vt(\alpha) t(\beta)} - [m]_{v\alpha\beta, st}$;  $[m]_{v\alpha\beta, st} - [m]_{v\alpha\beta, ts}$; and permutations thereof. Then we can identify
$$\coker \mathrm d_1^{0,3} = \frac{B}{\im \mathrm d_1^{0, 3} \cap B} = \frac{B}{\mathrm{Span}_{\Z_\l} \set{\pi^\ast[m\otimes [\pt]]_{v_1\partial^t(v_2) v_3}, \pi^\ast[m\otimes [\pt]]_{v\alpha \partial(\beta)} + \textrm{permutations}}}.$$
In particular, it suffices to show that the cokernel of
\begin{align*}
   \left( \Z_\l[\mathcal V] \otimes \Z_\l[\mathcal V]\right)^{\oplus 2}  \oplus \left(\Z_\l[\mathcal E] \otimes \Z_\l[\mathcal E]\right)^{ \oplus 2} &\to \Z_\l[\mathcal V] \otimes \Z_\l[\mathcal E] \oplus \Z_\l[\mathcal E] \otimes \Z_\l[\mathcal V] \\
    v_1\otimes w _1 + v_2 \otimes w_2 + \alpha_1 \otimes \beta_1 + \alpha_2 \otimes \beta_2 &\mapsto \partial^t(v_1) \otimes w_1 + v_2 \otimes \partial^t(w_2) + \partial(\alpha_1) \otimes \beta_1 + \alpha_2 \otimes \partial(\beta_2)
\end{align*}
is torsion-free. However, this cokernel is exactly 
$$\coker \partial^t \otimes \coker \partial \oplus \coker \partial \otimes \coker \partial^t = H^1(\Gamma, \Z_\l)^{\oplus 2},$$
which is certainly torsion-free. 
\end{proof}

\begin{lemma}\label{lem:tf E_2^0,3}\label{lem:some torsionfree terms degree 3}
    The terms $E_2^{p, 3-p}$ are $\l$-torsion-free for all $p \leq 1$.
\end{lemma}
\begin{proof}
By Lemma \ref{lem:E212} and \ref{lem:E2-14}, we know 
    that $E_2^{-1, 4}$ and $E_2^{1, 2}$ are torsion-free.     
    For $E_2^{-2, 5}$, it suffices to note that $E_1^{-3, 5} = 0$ and $E_1^{-2, 5} = \H{1}{2}$ is torsion-free;  for $E_2^{-3, 6}$, it suffices to note that $E_1^{-4, 6} = 0$ and $E_1^{-3, 6} = \H{0}{3}$ is torsion-free.

It remains to show $E_2^{0, 3}$ is torsion-free, for which it is enough to show the cokernel of $$\mathrm d_1^{-1, 3}: H^1(X^{(1)}, \Z_\l) \to H^3(X^{(0)}, \Z_\l(1)) \oplus H^1(X^{(2)}, \Z_\l)$$ is $\l$-torsion-free. However, this is Poincar\'e dual to the map in (\ref{eq:for p = 1}), which we already checked has torsion-free cokernel in the proof of Lemma \ref{lem:some torsionfree terms degree 4}.
\end{proof}

\begin{lemma}\label{lem:torsionfree at page 2 perpetuates}
    If $E_2^{p, q}$ is $\l$-torsion-free, then $E_r^{p, q}$ is $\l$-torsion-free for all $r \geq 2$.
\end{lemma}
\begin{proof}
    We prove this by induction on $r$, with the base case $r = 2$ known by hypothesis. For the inductive step,  note that the image of $\mathrm d_r^{p - r, q + r - 1}: E_r^{p - r, q + r - 1} \to E_r^{p,q}$ is  torsion by Proposition \ref{prop:l adic degeneration}, hence zero by the inductive hypothesis. So we have $E_{r + 1}^{p, q}\subset E_r^{p, q},$ which implies $E_{r+1}^{p, q}$ is also $\l$-torsion-free. 
\end{proof}

With these lemmas in hand, we are now able to check all the assumptions needed to apply Theorem \ref{thm:conclusion of abstract WSS} to modified diagonal cycles. 

\begin{prop}\label{prop:degeneration degree 3}
    We have $E_2^{p, 3-p} = E_\infty^{p, 3-p}$ for all $p \leq 1$. 
\end{prop}
The same will be true for $p > 1$, but since the proofs are rather tedious and we do not need the result, we omit it. 
\begin{proof}
We wish to show that all the maps $\mathrm d_r^{p-r, 2-p+r}: E_r^{p-r, 2-p+r} \to E_r^{p, 3-p}$ and 
$\mathrm d_r^{p, 3-p}: E_r^{p, 3-p} \to E_r^{p + r, 4- p - r}$ are zero for $-3 \leq p \leq 1$ and $r \geq 2$. Indeed,  $E_r^{p, 3-p}$ and $E_r^{p+r, 4-p-r}$ are $\l$-torsion-free by Lemmas \ref{lem:some torsionfree terms degree 4}, \ref{lem:some torsionfree terms degree 3}, and  Lemma \ref{lem:torsionfree at page 2 perpetuates}. Hence $\mathrm d_r^{p-r, 2-p+r}$ and $\mathrm d_r^{p, 3-p}$ are zero by Proposition \ref{prop:l adic degeneration}.
\end{proof}

\begin{cor}\label{cor:monodromy injective WSS}
    The monodromy map $(T-1): E_\infty^{p, 3-p} \to E_\infty^{p + 2, 1-p}$ is injective for all $p < -1$. 
\end{cor}
\begin{proof}
    By Proposition \ref{prop:degeneration degree 3} and Lemma \ref{lem:some torsionfree terms degree 3}, $E_\infty^{p, 3-p}$ is $\l$-torsion-free. So it suffices to show that $N : E_\infty^{p, 3-p} \otimes\Q_\l\to E_\infty^{p + 2, 1-p}\otimes \Q_\l$ is injective for $p < -1$. 
    Let $M_\bullet'$ be the filtration on $H^3(C^3_{\overline K}, \Q_\l)$ associated to the nilpotent operator $T - 1$ as in \cite[p. 584]{MR1744955}; this is usually called the monodromy filtration, but it could \emph{a priori} be different from $M_\bullet$. We claim $M_\bullet H^3(C^3_{\overline K}, \Q_\l) = M'_\bullet H^3(C^3_{\overline K}, \Q_\l)$, which implies the corollary since  $(T-1)^{s}: \gr_s^{M'} H^3(C^3_{\overline K}, \Q_\l) \to \gr_{-s}^{M'}H^3(C^3_{\overline K}, \Q_\l) $ is an isomorphism for $s > 0$ by construction of $M'$.
In fact, by the Weil conjectures, $M_\bullet$ is the shift $M_\bullet = W_{\bullet - 3}$ of the weight filtration on $H^3(C^3_{\overline K}, \Q_\l)$, and so we have $M'_\bullet = M_\bullet$ if and only if the weight-monodromy conjecture holds for $H^3(C^3_{\overline K}, \Q_\l)$ \cite[Collorary 3.8]{MR1744955}. However, this is clear from the K\"unneth formula and weight-monodromy for curves. 
    \end{proof}
\begin{prop}\label{prop:additional maps are zero}
    The maps $d_r^{-p -r, 3+p+r} : E_r^{-p-r, 3 + p + r } \to E_r^{-p, 4+p}$ are zero for all $r \geq 2$ and $p \leq 0$.
\end{prop}
\begin{proof}
    By Proposition \ref{prop:l adic degeneration}, it suffices to check that $E_r^{-p, 4+p}$ is torsion-free, which holds by Lemmas \ref{lem:some torsionfree terms degree 4} and \ref{lem:torsionfree at page 2 perpetuates}.
\end{proof}

\section{Finding the preimage of the modified diagonal}\label{sec:preimage}
We now suppose given a degree-one divisor $e\in \Z[C(K)_{sm}]$, as in the statement of Theorem \ref{thm:precise main theorem intro}. We will apply the discussion in \S\ref{subsec:AJ WSS} to the cycle $z \coloneqq \Delta_e$, and with our coefficient ring $\Lambda = \Z_\l$. To make the notation slightly easier, we will now write $x(\alpha\beta\gamma)$ for $x_{\alpha\beta\gamma}$ and $y(v \beta\gamma)$ for $y_{v\beta\gamma}$. 
Also, for each $v$, fix a basis $\mathcal B_v = \set{m_i} $ of $M_v$ with dual basis $\mathcal B_v' = \set{m_i'}$ of $M_v(1)$ under Poincar\'e duality. 
\begin{prop}\label{prop:compute cycle class on sp fiber}
    In the notation of (\ref{eq:flat}), put $\flat = \flat(e) \in \Z[\mathcal V]$.  Then the element $\llbracket \Delta_e^\sharp \rrbracket \in H^4(X^{(0)}, \Z_\l(2))$ from Lemma \ref{lem:further potential lemma} is given in the coordinates of \S\ref{sec: coordinates} by 
    \begin{align*}\llbracket \Delta_e^\sharp \rrbracket = & \sum_{\alpha \in\mathcal E}\left(x(\alpha\alpha\alpha) - y(\flat \alpha\alpha + \alpha\flat\alpha + \alpha\alpha\flat)\right) 
   + \sum_{v\in \mathcal V} \left(L^{(1)}_{v(v - \flat)(v- \flat)} + L^{(2)}_{(v - \flat) v (v - \flat)} + L^{(3)}_{(v - \flat) (v - \flat) v}\right) \\ &+\sum_{v\in \mathcal V} \sum _{m_i \in \mathcal B_v}\left( \pi^\ast[m_i \otimes m_i' \otimes [\pt]]_{vv (v -\flat) }+ \pi^\ast[m_i \otimes  [\pt] \otimes m_i']_{v(v-\flat)v} + \pi^\ast[[\pt]\otimes m_i \otimes m_i']_{(v-\flat) vv}\right). \end{align*}
\end{prop}

\begin{proof}
Write $e = \sum n_i P_i$ and recall that
     $$\Delta_e =  \Delta_{123} - \sum n_i (\Delta_{12, P_i} + \Delta_{13, P_i} + \Delta_{23, P_i}) + \sum n_i n_j (\Delta_{1, P_i, P_j} + \Delta_{2, P_i, P_j}+ \Delta_{3, P_i, P_j})$$
     where e.g. $\Delta_{2, P_i, P_j}$ is the cycle $\set{P_i, x, P_j} \subset X$. Let $\widetilde \Delta_{123}$ be the special fiber of the Zariski closure in $X$ of $\Delta_{123}\subset C^3_K = X_K$, and likewise for the other components. By \cite[Proposition 2.19]{MR3941496}, $\llbracket \Delta_e^\sharp \rrbracket$ is the cycle class of the pullback of $$ \widetilde \Delta_{123} - \sum n_i (\widetilde \Delta_{12, P_i} +\widetilde\Delta_ {13, P_i} + \widetilde \Delta_{23, P_i}) + \sum n_i n_j (\widetilde\Delta_{1, P_i, P_j} + \widetilde\Delta_{2, P_i, P_j}+ \widetilde\Delta_{3, P_i, P_j})$$ to $X^{(0)}$. We write the cycle class of each of these components as $[\widetilde \Delta_?] \in    H^4(X^{(0)}, \Z_\l(2))$.      Let $v_i$ be the vertex corresponding to the irreducible component on which the reduction of $P_i$ lies. 
Then we can compute explicitly, 
using that the modified diagonal of each $C_v$ is cohomologically trivial:
\begin{align*}
    [\widetilde \Delta_{123}] &= \sum_{\alpha} x(\alpha\alpha\alpha) + \sum_v  \sum_{\sigma \in C_3} \left( \sum_{m_i \in \mathcal B_v} \pi^\ast[m_i\otimes m _i'\otimes [\pt]] ^\sigma _{vvv}+ \pi^\ast[C_v \times \pt \times \pt]^\sigma_{vvv}\right) \\
    &= \sum_{\alpha} x(\alpha\alpha\alpha) + \sum_v  \left(\sum_{\sigma \in C_3}  \sum_{m_i\in \mathcal B_v} \pi^\ast[m_i\otimes m_i' \otimes [\pt]] ^\sigma _{vvv}+ L^{(1)}_{vvv} + L^{(2)}_{vvv} + L^{(3)}_{vvv}\right) \\
    [\widetilde \Delta_{12, P_i}] &= \sum_{\alpha} y(\alpha\alpha v_i) + \sum_v \left(\sum_{m_j \in \mathcal B_v} \pi^\ast[m_j \otimes m_j' \otimes [\pt]]_{vvv_i} + \pi^\ast[C_v \times \pt\times \pt]_{vvi} + \pi^\ast[\pt \times\, C_v \times \pt] _{vvi}\right) \\
    &= \sum_{\alpha} y(\alpha\alpha v_i) + \sum_v \left(\sum_{m_j \in \mathcal B_v} \pi^\ast[m_j \otimes m_j' \otimes [\pt]]_{vvv_i} + L^{(1)}_{vvv_i} + L^{(2)} _{vvv_i}\right) \\
    [\widetilde \Delta_{1, P_i, P_j}] &= L^{(1)}_{vv_iv_j},
\end{align*}
and similarly for the other components. Adding these up gives the formula. 
\end{proof}

\begin{defn}
    For any $v\in \mathcal V$, we denote by $\Delta_v \in M_{C_v} \otimes M_{C_v}(1) = H^1(C_v, \Z_\l) \otimes H^1(C_v, \Z_\l(1))$  the projection of the class of the diagonal on $C_v\times C_v$ to the $(1, 1)$ part of the K\"unneth decomposition. 
\end{defn}

\begin{lemma}\label{lem:preimage of Ceresa}
    Let \begin{equation}
        \begin{split}
          \widetilde \Delta_\flat &= \sum_{\alpha\in \mathcal E}\left( \sum_{\sigma \in S_3}  (-1)^\sigma (a_\alpha\otimes p_{t(\alpha)} \otimes p_{s(\alpha)})^\sigma +\sum_{\sigma\in C_3}  \left(a_\alpha \otimes N(a_\alpha) \otimes (p_{s(\alpha)} + p_{t(\alpha)})\right)^\sigma + a_\alpha\otimes N(a_\alpha) \otimes N(a_\alpha)\right)\\
&\hspace{0.5cm}+\sum_{\sigma \in C_3} \sum_{v\in \mathcal V} (\Delta_v \otimes p_v)^\sigma
          \in \bigoplus_{\sigma \in C_3} (H_1(\Gamma) \otimes H^1(\Gamma) \otimes H^1(\Gamma))^\sigma \oplus\bigoplus _{\sigma\in C_3} \bigoplus_{v_1, v_2 \in \mathcal V} ( M_{C_{v_1}} \otimes M_{C_{v_2}}(1)\otimes H^1(\Gamma))^\sigma 
          \\&\hspace{3cm}\oplus\bigoplus _{\sigma \in S_3} \left(H^2(C_{\overline K}, \Z_\l(1)) \otimes H^0(C_{\overline K}, \Z_\l) \otimes H^1(\Gamma)\right)^\sigma = E_2^{1,2}(1).
          \end{split}
          \end{equation}
Then  $\widetilde \Delta_\flat$  has image coinciding with $\llbracket \Delta_e^\sharp\rrbracket$ under the induced map
    $$E_2^{1,2} (1)\hookrightarrow 
    \frac{E_1^{1, 2}(1)}{\im \mathrm d_1^{0, 2}} \xrightarrow[\sim]{\mu^{-1}} \frac{E_1^{-1, 4}(2)}{\mu^{-1}\circ \mathrm d_1^{0, 2}(E_1^{0, 2}(1))} \xrightarrow{\mathrm d_1^{-1, 4}} 
    \frac{E_1^{0, 4}(2)}{\mathrm d_1^{-1, 4} \circ \mu^{-1} \circ \mathrm d_1^{0, 2}(E_1^{0, 2}(1))}.$$
\end{lemma}
Recall here the monodromy map $\mu$ from Definition \ref{def:monodromy map}.

\begin{proof}
    First we rewrite $\llbracket \Delta_e^\sharp\rrbracket$ in the quotient of interest using the $x$ and $y$ coordinates. By Corollary \ref{cor:for Ceresa preimage certain relation} combined with Lemma \ref{lem:delta1 on Q},   $\mathrm d_1^{-1, 4} \circ \mu^{-1} \circ \mathrm d_1^{0, 2} (E_1^{0, 2}(1))$ includes \begin{align*}\mathrm d_1^{-1, 4}( H^{(1)}_{v \partial(\alpha) \beta} + B_{\partial^t(v) \alpha\beta}) &= L^{(1)}_{v \partial(\alpha) \partial(\beta)}  + y(\partial^t(v) \alpha\partial(\beta))+  x(\partial^t(v) \alpha\beta) - y(t(\partial^t(v)) \alpha \beta + \partial^t(v) s(\alpha) \beta  \\
    &\hspace{5cm}+\partial^t (v) \alpha t(\beta)) \\
    &= L^{(1)}_{v\partial(\alpha)\partial(\beta)} + x(\partial^t(v) \alpha\beta) - y(t(\partial^t(v) \alpha \beta)) -y(\partial^t(v) s(\alpha) \beta)  - y(\partial^t(v) \alpha s(\beta)) \end{align*} for all $\alpha, \beta\in \mathcal E$ and $v\in \mathcal V$. By linearity, we then get 
    $$L^{(1)}_{v (v - \flat) (v - \flat)} \equiv - x(\partial^t(v) p_v p_v) + y\left(t(\partial^t(v) p_v p_v + \partial^t(v) s(p_v) p_v + \partial^t(v) p_v s(p_v) +\partial^t(v) s(p_v) p_v\right)$$ modulo $\mathrm d_1^{-1,4} \circ\mu^{-1} \circ \mathrm d_1^{0, 2} (E_1^{0,2}(1))$.
    Now note that we have the following abstract identity in $\Z_\l[\mathcal E]^{\otimes 3}$: \begin{align*}
        \sum_{v\in \mathcal V} \partial^t(v) \otimes p_v \otimes p_v &= \sum_{v\in \mathcal V} \left(\sum_{t(\alpha) = v}  \alpha \otimes p_{t(\alpha)}\otimes p_{t(\alpha)} - \sum_{s(\alpha) = v} \alpha \otimes p_{s(\alpha)} \otimes p_{s(\alpha)}\right) \\
        &= \sum_{\alpha\in\mathcal E} \alpha \otimes p_{t(\alpha)} \otimes p_{t(\alpha)} - \alpha \otimes p_{s(\alpha)} \otimes p_{s(\alpha)}.
    \end{align*}
In particular, one finds (repeating the calculations for the three cyclic permutations) 
\begin{equation}\label{eq:rewriting modified diagonal}
\begin{split}
        \llbracket \Delta_e^\sharp\rrbracket =& \sum_{\alpha \in \mathcal E} 
 \bigg(x(\alpha\alpha\alpha) + \sum_{\sigma \in C_3} x(\alpha p_{s(\alpha)} p_{s(\alpha)} - \alpha p_{t(\alpha)} p_{t(\alpha)})^{\sigma} \\ 
 &- \sum_{\sigma \in C_3} y(\flat\alpha\alpha)^\sigma 
 +\sum_{\sigma \in C_3} y(t(\alpha) p_{t(\alpha)} p_{t(\alpha)} - t(\alpha) p_{s(\alpha)} p_{s(\alpha)})^\sigma \\
 &+ \sum_{\sigma \in C_3} y(s(p_{t(\alpha)}) p _{t(\alpha)} \alpha - s(p_{s(\alpha)}) p _{s(\alpha)} \alpha)^\sigma + 
\sum_{\sigma \in C_3} y(s(p_{t(\alpha)}) p _{t(\alpha)} \alpha - s(p_{s(\alpha)}) p _{s(\alpha)} \alpha)^\sigma\bigg)\\
&+\sum_{v\in \mathcal V} \sum_{m_i \in \mathcal B_v}  \sum_{\sigma \in C_3} (\pi^\ast[m_i\otimes m_i'\otimes [\pt]]_{vv(v-\flat)})^\sigma.
\end{split}
\end{equation}

On the other hand, using Lemma \ref{lem:delta1 on Q} and the explicit isomorphism from Lemma \ref{lem:E212}, we see that
\begin{equation}\label{eq:d1-14 of Cer flat}
    \begin{split}
        \mathrm d_1^{-1,4}\circ \mu^{-1}  (\widetilde \Delta_\flat) =& \sum_{\alpha\in \mathcal E}\bigg(  x(a_\alpha a_\alpha a_\alpha) - \sum_{\sigma \in C_3} y(t(a_\alpha) a_\alpha a_\alpha)^\sigma \\
        &+ \sum_{\sigma \in C_3} \left(x(a_\alpha a_\alpha (p_{s(\alpha)} + p_{t(\alpha)}) - y(t(a_\alpha) a_\alpha (p_{s(\alpha)} + p_{t(\alpha)}) - y(a_\alpha t(a_\alpha) (p_{s(\alpha)} + p_{t(\alpha)})\right. \\  &\hspace{2cm}\left.- y(a_\alpha a_\alpha s(p_{s(\alpha)} + p_{t(\alpha)}))\right)^\sigma \\
        &- \sum_{\sigma \in S_3}  \left( x(a_\alpha p_{s(\alpha)} p_{t(\alpha)}) - y(t(a_\alpha) p_{s(\alpha)} p_{t(\alpha)}) - y( a_\alpha t(p_{s(\alpha)}) p_{t(\alpha)}) - y(a_\alpha p_{s(\alpha)} s(p_{t(\alpha)})\right)^\sigma\bigg)\\
        &+\sum_{v\in \mathcal V} \sum_{m_i \in \mathcal B_v}  \sum_{\sigma \in C_3} (\pi^\ast[m_i\otimes m_i'\otimes [\pt]]_{vv(v-\flat)})^\sigma.
    \end{split}
\end{equation}

Ignoring the last lines of (\ref{eq:rewriting modified diagonal}) and (\ref{eq:d1-14 of Cer flat}), which clearly agree, 
we will compare the rest of the expressions term-by-term,  i.e. for fixed $\alpha$.  To ease notation, we drop the subscript $\alpha$ from $a_\alpha$ and write $p_s = p_{s(\alpha)}$, $p_t = p_{t(\alpha)}$. In particular, recall that we have
\begin{equation}\label{eq:aalpha for big calc}
    \alpha = a + p_t - p_s.
\end{equation}
With this simplified notation, 
 to complete the calculation it suffices to show that 
\begin{equation}\label{eq:goal for big calc}
\begin{split}
&x(\alpha\alpha\alpha) + \sum_{\sigma \in C_3} x(\alpha p_s p_s - \alpha p_t p_t)^{\sigma} 
 - \sum_{\sigma \in C_3} y(\flat\alpha\alpha)^\sigma 
 +\sum_{\sigma \in C_3} y(t(\alpha) p_t p_t - t(\alpha) p_sp_s )^\sigma \\
& + \sum_{\sigma \in C_3} y(s(p_t) \alpha p_t - s(p_s) \alpha p_s)^\sigma + 
\sum_{\sigma \in C_3} y(s(p_t) p _t \alpha - s(p_s) p _s \alpha)^\sigma \\
\equiv & \;x(aaa) - \sum_{\sigma \in C_3} y(t(a) aa)^\sigma \\
       & + \sum_{\sigma \in C_3} \left(x(aa p_s+ aa p_t) - y(t(a) a(p_{s} + p_{t})) - y( t(a) (p_s + p_t)a ) - y( s(p_s + p_t) a a)
       )\right)^\sigma \\
       & - \sum_{\sigma \in S_3}  \left( x(ap_s p_t) - y(t(a)p_s p_t) - y(  t(p_s) p_t a)  - y( s(p_t) a p_s )\right)^\sigma \pmod{\mathrm d_1^{-1, 4} \circ \mu^{-1} \circ \mathrm d_1^{0, 2} (E_1^{0, 2})}.
\end{split}
\end{equation}
Now using the identity (\ref{eq:aalpha for big calc}) and expanding, the left-hand side of (\ref{eq:goal for big calc}) becomes
    \begin{equation}
\begin{split}
  x(aaa) &+ \sum_{\sigma\in C_3} x(aap_s  +aap_t)^\sigma + \sum_{\sigma\in C_3} x(2 p_s p_sp_t -2aap_s + 2ap_sp_s)^\sigma  - 2x(p_tp_tp_t) - 4x(p_s p_s p_s)  \\ &\hspace{3cm}+  \sum_{\tau\in S_3} x(ap_t p_s)^\tau \\
  &+ \sum_{\sigma\in C_3} y\big(-\flat aa + (s(p_t) - \flat) (p_t a + ap_t)  - (s(p_s) - \flat)(p_sa + ap_s) + (2s(p_t) - \flat+ t(\alpha))p_t p_t \\ &\hspace{3cm}+ (2s(p_s) - \flat - t(\alpha)) p_s p_s - ( s(p_t) + s(p_s) - \flat) (p_s p_t+p_t p_s)\big)^\sigma.\\
        \end{split}
    \end{equation}
Next, we simplify this expression modulo $\mathrm d_1^{-1, 4} \circ \mu^{-1} \circ \mathrm d_1^{0, 2} (E_1^{0, 2})$ using the image of $\delta_{1\ast}$ applied to the coordinates $D - A - C$ (Corollary \ref{cor:for Ceresa preimage certain relation} and Lemma \ref{lem:delta1 on Q}), obtaining: 
    \begin{equation}\label{eq:almost at goal for big calc}
\begin{split}
 \text{LHS of (\ref{eq:goal for big calc})} \equiv   x(aaa) &+ \sum_{\sigma\in C_3} x(aap_s  +aap_t)^\sigma  - \sum_{\tau\in S_3} x(ap_t p_s)^\tau + \sum_{\sigma \in C_3} y\big( (-t(p_s) - s(p_s) - \flat)aa \\
 &\hspace{1cm}+(s(p_t) - \flat) (p_t a + a p_t) - (2s(a) - t(p_s) - \flat) (p_sa+ap_s) \\ &\hspace{1cm}+ (s(p_t) - t(p_t) - \flat + t(\alpha))(p_tp_t + p_s p_s) +(t(p_s)-s(p_t)  +\flat) (p_s p_t + p_t p_s)\big)^\sigma .\\
        \end{split}
    \end{equation}

We also have the identity
$$s(a) + s(p_t) - t(p_s) = t(a) + s(p_t) - t(p_s) = \flat$$ which follows from (\ref{eq:aalpha for big calc}). Using this, we see that (\ref{eq:almost at goal for big calc}) matches with the right hand side of (\ref{eq:goal for big calc}), which completes the proof.
\end{proof}

Finally, we are ready to put together the pieces and obtain the main result in the strictly semistable case.
\begin{thm}\label{thm:sst final full statement}
Let $R$ be a strictly Henselian discrete valuation ring, and let $C$ be a strictly semistable curve over $R$. Write  $\Gamma = (\mathcal V, \mathcal E)$ for the dual graph of the special fiber of $C$. 
Suppose $e\in \Z[C(K)_{sm}]$ is a divisor of degree one and put $\flat\coloneqq \flat(e)$.  Then the following hold.
    \begin{enumerate}
        \item\label{item:detailed main thm 2 lies in filtered} We have $\AJ_\ell(\Delta_e) |_{I_K} \in M_{-1} H^1(I_K, H^3(C_{\overline K}^3, \Z_\l(2)))$. 
        \item\label{item:detailed main thm 2 identify graded} There is a canonical isomorphism 
        \begin{align*}\gr_{-1} H^1(I_K, H^3(C^3_{\overline K}, \Z_\l(2))) \cong \coker \widetilde N_{\otimes 3} 
       &\oplus \bigoplus_{\sigma\in C_3}  (M_C \otimes M_C(1) \otimes \coker N)^\sigma \\ &\oplus\bigoplus_{\sigma \in S_3}\left( H^2(C_{\overline K},\Z_\l(1)) \otimes H^0(C_{\overline K}, \Z_\l) \otimes \coker N\right)^\sigma,
\\
        \end{align*}where  $N: H_1(\Gamma) \to H^1(\Gamma)$ is the monodromy map, 
        \begin{equation*}
    \begin{split}
      \widetilde   N_{\otimes 3}: \bigoplus_{\sigma\in C_3} \left(H_1(\Gamma)\otimes H_1(\Gamma) \otimes H^1(\Gamma)\right)^\sigma \to  \bigoplus_{\sigma\in C_3} (H_1(\Gamma)\otimes H^1(\Gamma) \otimes H^1(\Gamma))
    \end{split}
\end{equation*}
is the unique $C_3$-invariant map satisfying  $\widetilde N_{\otimes 3}(a_1 \otimes a_2 \otimes b) = N(a_1) \otimes a_2 \otimes b + a_1\otimes N(a_2) \otimes b,$ and both $H_1(\Gamma)$ and $H^1(\Gamma)$ are taken with $\Z_\l$ coefficients. 
\item \label{item:detailed main thm 2 formula}Under the isomorphism of (\ref{item:detailed main thm 2 identify graded}), $\AJ_\ell(\Delta_e)|_{I_K}$ has image given by the element $\widetilde \Delta_\flat$ in Lemma \ref{lem:preimage of Ceresa}.
\item \label{item:detailed main thm 3 coincides anyway}
Modulo the image of $\widetilde N_{\otimes 3}$, we have
$$\widetilde\Delta_\flat \equiv \sum_{\alpha\in \mathcal E}\sum_{\sigma\in C_3} \left(a _\alpha \otimes \left(b_\alpha\otimes (p_{s(\alpha)} + p_{t(\alpha)}) + p_{s(\alpha)} \otimes p_{s(\alpha)} - p_{t(\alpha)} \otimes p_{t(\alpha)} + N(a_\alpha) \otimes N(a_\alpha) \right)\right)^\sigma.$$
\end{enumerate}
\end{thm}
Note that this exactly gives Theorem \ref{thm:precise main theorem intro} in the case that $R$ is strictly Henselian and $C$ is strictly semistable (in this case the metric $\mu$ is the constant function 1). The general case is proved in the next section.

\begin{proof}
    The hypotheses of Theorem \ref{thm:conclusion of abstract WSS} hold by Propositions \ref{prop:degeneration degree 3} and \ref{prop:additional maps are zero} along with Corollary \ref{cor:monodromy injective WSS}. 
Part (1) is therefore immediate from Theorem \ref{thm:conclusion of abstract WSS}, which also gives the isomorphism $$\gr_{-1} H^1(I_K, H^3(C^3_{\overline K}, \Z_\l(2))) = \frac{E_2^{1,2} (1)}{(T-1) E_2^{-1, 4}(1)}.$$ 
Recall that these terms of the weight spectral sequence were computed in 
Lemmas \ref{lem:E212} and \ref{lem:E2-14}, and, by Proposition \ref{prop:action of monodromy}, the monodromy map $\mu: E_2^{-1, 4} (2)\to E_2^{1,2}(1)$ is induced by the composite $E_2^{-1, 4}(2) \hookrightarrow Q \twoheadrightarrow E_2^{1,2}(1)$. The description of $\gr_{-1} H^1(I_K, H^3(C^3_{\overline K}, \Z_\l(2)))$ given in (2) follows from this. For (3), let 
$x\in E_1^{-1, 4}(2)$ be the element from Theorem \ref{thm:conclusion of abstract WSS}, satisfying $\mathrm d_1^{-1, 4} (x) = \llbracket \Delta_e^\sharp \rrbracket$, and recall that $\mu$ gives an isomorphism  $E_1^{-1, 4} (2) \xrightarrow[\sim]{\mu} E_1^{1,2}(1)$. 
Then Theorem \ref{thm:conclusion of abstract WSS} asserts that  $\AJ_\ell(\Delta_e)|_{I_K} \in \frac{E_2^{1,2}(1)}{ (T-1) E_2^{-1, 4}(1)}$ is the image of $ \mu (x)$. Note that we have an injection
$$\frac{E_2^{1,2}(1)}{ (T-1) E_2^{-1, 4}(1)} \hookrightarrow \frac{E_1^{1,2} (1)} {\im \mathrm d_1^{0,2} + \mu (\ker \mathrm d_1^{-1, 4})} \xhookrightarrow{\mathrm d_1^{-1, 4} \circ \mu^{-1}} \frac{ E_1^{0, 4}(2)}{\mathrm d_1^{-1, 4} \circ \mu^{-1} \circ \mathrm d_1^{0, 2} (E_1^{0,2} (1))}.$$
In particular, Lemma \ref{lem:preimage of Ceresa} shows that $\mu(x)$ and $\widetilde \Delta_\flat$ have the same image in $\frac{E_2^{1,2}(1)}{ (T-1) E_2^{-1, 4}(1)}$. This gives (\ref{item:detailed main thm 2 formula}). 

For (\ref{item:detailed main thm 3 coincides anyway}), we compute term-by-term; i.e., it suffices to show the identity
\begin{equation}\label{eq:identity of two expressions for Delta flat}
\begin{split}
      & \hspace{1cm} \sum_{\sigma\in C_3} \left(a _\alpha \otimes \left(b_\alpha\otimes (p_{s(\alpha)} + p_{t(\alpha)}) + p_{s(\alpha)} \otimes p_{s(\alpha)} - p_{t(\alpha)} \otimes p_{t(\alpha)} + N(a_\alpha) \otimes N(a_\alpha) \right)\right)^\sigma\equiv \\
     &    \sum_{\sigma \in S_3}  (-1)^\sigma (a_\alpha\otimes p_{t(\alpha)} \otimes p_{s(\alpha)})^\sigma +\sum_{\sigma\in C_3}  \left(a_\alpha \otimes N(a_\alpha) \otimes (p_{s(\alpha)} + p_{t(\alpha)})\right)^\sigma + a_\alpha\otimes N(a_\alpha) \otimes N(a_\alpha) \\
     &\hspace{10cm} \pmod{\im \widetilde N_{\otimes 3}}.
\end{split}
\end{equation}
Note first that $$N(a_\alpha)\otimes a_\alpha \otimes N(a_\alpha) + N(a_\alpha) \otimes N(a_\alpha) \otimes a_\alpha = \widetilde N_{\otimes 3}(N(a_\alpha) \otimes a_\alpha\otimes a_\alpha);$$ 
we can therefore replace the right-hand side of (\ref{eq:identity of two expressions for Delta flat}) by
$$\sum_{\sigma\in C_3} \left(a_\alpha \otimes \left(p_{t(\alpha)} \otimes p_{s(\alpha)} - p_{s(\alpha)} \otimes p_{t(\alpha)} + N(a_\alpha) \otimes (p_{s(\alpha)} + p_{t(\alpha)}) + N(a_\alpha)\otimes N(a_\alpha)\right)\right)^\sigma.$$ 
But this immediately expands to the left-hand side of (\ref{eq:identity of two expressions for Delta flat}) after applying the identity $N(a_\alpha) = b_\alpha - p_{t(\alpha)} + p_{s(\alpha)}$. 
\end{proof}

\section{The non-strictly semistable case}\label{sec:non sst}
In this section, we complete the proof of Theorem \ref{thm:precise main theorem intro} from the introduction by reducing to the strictly semistable case. The statement is:
\begin{thm}\label{thm: main result non intro}
Let $C$ be a semistable curve over a strictly Henselian discrete valuation ring $R$ such that each irreducible component of $C_k$ is smooth and geometrically irreducible, and let $\Gamma = (\mathcal V, \mathcal E)$ and $\mu: \mathcal E \to \Z_{>0}$ be as above. 
Suppose $e\in \Z[C(K)_{sm}]$ is a divisor of degree one and put $\flat\coloneqq \flat(e)$.  Then the following hold.
    \begin{enumerate}
        \item\label{item:detailed main thm lies in filtered} We have $\AJ_{\ell}(\Delta_e) |_{I_K} \in M_{-1} H^1(I_K, H^3(C_{\overline K}^3, \Z_\l(2)))$. 
        \item\label{item:detailed main thm identify graded} There is a canonical isomorphism 
        \begin{align*}\gr_{-1} H^1(I_K, H^3(C^3_{\overline K}, \Z_\l(2))) \cong \coker \widetilde N_{\otimes 3} 
        \otimes \Z_\l&\oplus  \bigoplus_{v_1, v_2 \in \mathcal V} \left(H^1(\overline C_{v_1}, \Z_\l) \otimes H^1(\overline C_{v_2}, \Z_\l(1)) \otimes \Jac(\Gamma)\right)^{\oplus 3},
\\
&\oplus\left( H^2(C_{\overline K}, \Z_\l(1)) \otimes H^0(C_{\overline K}, \Z_\l(1))\otimes \Jac(\Gamma)\right)^{\oplus 6}
        \end{align*}where 
        \begin{equation*}
    \begin{split}
      \widetilde   N_{\otimes 3}: H_1(\Gamma)\otimes H_1(\Gamma) \otimes H^1(\Gamma) \oplus H_1(\Gamma) \otimes H^1(\Gamma) \otimes H_1(\Gamma) \oplus H^1(\Gamma) \otimes H_1(\Gamma) \otimes H_1(\Gamma) \to \\
       H_1(\Gamma)\otimes H^1(\Gamma) \otimes H^1(\Gamma)  \oplus H^1(\Gamma)\otimes H_1(\Gamma) \otimes H^1(\Gamma) \oplus H^1(\Gamma)\otimes H^1(\Gamma) \otimes H_1(\Gamma)  
    \end{split}
\end{equation*}
is the  map given by $\widetilde N_{\otimes 3}(a_1 \otimes a_2 \otimes b) = N(a_1) \otimes a_2 \otimes b + a_1\otimes N(a_2) \otimes b,$ as well as the natural cyclic permutations of this formula; and for $v\in \mathcal V$, $\overline C_v$ is the base change of the corresponding irreducible component of the special fiber of $C$ to $\overline k$. 
\item The image of $\AJ_{\ell}(\Delta_e)|_{I_K}$ in $\gr_{-1} H^1(I_K, H^3(C^3_{\overline K}, \Z_\l(2)))$ is described, under the isomorphism in (1), as follows.
\begin{itemize}
    \item The component in $\coker \widetilde N_{\otimes 3}$ is the image of the element $\Delta_{\flat}\in M(\Gamma) = \coker  N_{\otimes 3} $ from (\ref{eq:Delta_flat}) under the canonical injection $$\coker N_{\otimes 3}  \hookrightarrow \coker \widetilde N_{\otimes 3}$$ defined by 
$$a\otimes b_1 \otimes b_2 \mapsto a\otimes b_1 \otimes b_2 + b_2 \otimes a\otimes b_1 + b_1\otimes b_2\otimes a.$$
\item For all $v\in \mathcal V$, the components in each copy of $H^1(\overline C_v\times \overline C_v, \Z_\l(1))\otimes \coker N$ are the $(1,1)$ K\"unneth component of the cohomology class of the diagonal of $C_v\times C_v$, tensored with $p_v = p(v - \flat)$. 
\item For $v_1 \neq v_2\in \mathcal V$, the corresponding components are zero. 
\item In the final (non-primitive) piece, the component is zero. 
\end{itemize}
    \end{enumerate}
    \end{thm}

\begin{proof}
Without loss of generality, we  assume $R$ is strictly Henselian. 
By successively blowing up any singularities of the form $R[x,y]/xy - \pi^n$ for $n > 1$,  we obtain a strictly semistable curve $C'$ equipped with a covering $C' \to C$ which is an isomorphism on the generic fiber. The dual graph $ \Gamma = (\mathcal V', \mathcal E')$ of $C'$ is obtained from $\Gamma$ by subdividing each edge $\alpha\in \mathcal E$ into $\mu(\alpha)$ pieces. More formally, we have $$\mathcal V' = \mathcal V \sqcup\bigsqcup_{\alpha\in \mathcal E} \set{v_{\alpha, 1}, \ldots, v_{\alpha, \mu(\alpha) -1}}, $$
and $$\mathcal E' = \bigsqcup_{\alpha\in \mathcal E} \set{\alpha_1, \ldots, \alpha_{\mu(\alpha)}}.$$ 
We order $\mathcal V'$ 
so that $t(\alpha) > v_{\alpha, \mu(\alpha) - 1} > \ldots > v_{\alpha, 1} > s(\alpha)$ for all $\alpha\in \mathcal E$. 
 With respect to this ordering, we have $$s(\alpha_i) = \begin{cases}
    s(\alpha), & i = 1\\
    v_{\alpha, i- 1}, & i > 1
\end{cases},\;\; t(\alpha_i) = \begin{cases}
    v_{\alpha, i}, & i < \mu(\alpha) \\
    t(\alpha), & i = \mu(\alpha).
\end{cases}$$

We define a spanning tree $\mathcal T'$ of $\Gamma'$, to consist of all $\alpha_i$ for $\alpha\in \mathcal T$, together with $\alpha_2, \ldots, \alpha_{\mu(\alpha)}$ for all $\alpha\in \mathcal E$. In particular, $\mathcal E' - \mathcal T'$ is identified with $\mathcal E  - \mathcal T$ by $\alpha_1 \mapsto \alpha$. 
Let us write $p'$, $N'$, etc. for all the objects as in \S\ref{subsec:main results} for $\Gamma'$. 
Then the theorem follows  from Theorem \ref{thm:sst final full statement} and the following combinatorial claim.
\begin{claim}\label{lem:for sst reduction}
Let $\flat\in \Z[\mathcal V]$ be an element of degree 1, and view it as an element of $\Z[\mathcal V']$ as well. Then:
    \begin{enumerate}
        \item There is a commutative diagram 
        \begin{equation}
            \begin{tikzcd}
                H_1(\Gamma') \arrow[r,  "\sim", "\iota"']\arrow[d, "N'"] & H_1( \Gamma) \arrow[d,"N"]\\ 
                H^1(\Gamma') \arrow[r,   "\sim", "\iota"'] & H^1(\Gamma)
            \end{tikzcd}
        \end{equation}
        such that $\iota(b_{\alpha_i}) = b_\alpha$ for all $\alpha\in \mathcal E$ and $1 \leq i \leq \mu(\alpha)$; and $\iota(a_{\alpha_1}) = a_\alpha$ for all $\alpha\in\mathcal E\setminus \mathcal T$. 
        \item For all $v_1, v_2\in \mathcal V$, we have $\iota(p'(v_1 - v_2)) = p(v_1 - v_2) \in H^1(\Gamma')$.
        \item Under the induced isomorphism $\iota: M(\Gamma') \xrightarrow{\sim} M(\Gamma)$, the element $\Delta_\flat'\in M(\Gamma)$ defined by the recipe (\ref{eq:Delta_flat}) for $\Gamma'$ maps to $\Delta_\flat \in M(\Gamma)$.
    \end{enumerate}
\end{claim}

We now turn to the proof of the claim.
Recall that $H^1(\Gamma')$ is given by the cokernel of $\partial^t: \Z[\mathcal V'] \to \Z[\mathcal E']$. For $v = v_{\alpha, j}$ with $\alpha\in \mathcal E$ and $1\leq j < \mu(\alpha)$, we have $\partial^t(v) = 
    \alpha_j - \alpha_{j+1}$; and for $v\in \mathcal V$, we have $\partial^t(v) = \sum_{t(\alpha) = v} \alpha_{\mu(\alpha)} - \sum_{s(\alpha) = v} \alpha_1.$ It follows that the map $\iota: H^1(\Gamma') \to H^1(\Gamma)$ from the first part of the claim is well-defined, and an isomorphism. Moreover, for all $\alpha \in \mathcal T$, we have $$\iota(p' (t(\alpha) - s(\alpha))) = \iota(b_{\alpha_1} + \cdots + b_{\alpha_{\mu(\alpha)}}) = \mu(\alpha) b_\alpha,$$ which gives (2). 

    Next, we finish the proof of (1), for which we wish to show that $\iota( N'(a_{\alpha_1})) = N(a_\alpha)$. Indeed, we have
    \begin{align*}
        \iota\left( N'(a_{\alpha_1})\right) &= \iota \left( b_{\alpha_1} + p' (s(\alpha_1) - t(\alpha_1)) \right) \\
        &= b_\alpha + \iota\left( p' (s(\alpha) - v_{\alpha, 1})\right) \\
        &= b_\alpha + p (s(\alpha) - t(\alpha)) + \iota\left(p' (t(\alpha_1) - t(\alpha))\right) \\
        &= b_\alpha + p (s(\alpha) - t(\alpha)) + \iota (b_{\alpha_2} + \ldots + b_{\alpha_{\mu(\alpha)}}) \\
        &= \mu(\alpha) b_\alpha + p(s(\alpha) -t (\alpha)) \\
        &= N(a_\alpha). 
    \end{align*}

    Finally, for (3), we use parts (1,2) and the identity $$p'_{t(\alpha_1)} = p'_{t(\alpha)} - (\mu(\alpha) - 1) b_{\alpha_1}$$ to compute
    \begin{align*}
        \iota\left(\Delta_\flat' \right) &= \iota\left(\sum_{\alpha\in \mathcal E \setminus \mathcal T} a_{\alpha_1} \otimes \left( b_{\alpha_1} \otimes (p'_{s(\alpha_1)} + p'_{t(\alpha_1)}) + p'_{s(\alpha_1)} \otimes p'_{s(\alpha_1)} - p'_{t(\alpha_1)} \otimes p'_{t(\alpha_1)} +  N'(a_{\alpha_1} ) \otimes  N'(a_{\alpha_1})\right)\right)\\
        &= \sum_{\alpha\in \mathcal E \setminus \mathcal T} a_\alpha \otimes \left(b_\alpha\otimes (p_{s(\alpha)} + p_{t(\alpha)} - (\mu(\alpha) - 1) b_\alpha) + p_{s(\alpha)} \otimes p_{s(\alpha)}\right.\\ &\hspace{1cm} \left. -(p_{t(\alpha)} - (\mu(\alpha) - 1) b_\alpha) \otimes (p_{t(\alpha)} - (\mu(\alpha) - 1) b_\alpha)  + N(a_\alpha) \otimes N(a_\alpha)\right),
    \end{align*}
    which expands to the definition of $\Delta_\flat$. 
\end{proof}

\section{Some comparisons of torsion orders}\label{sec: order comparison}

In this section, we verify two claims from the introduction. The first is from the remark after Corollary \ref{cor:intro tropical Ceresa}.
\begin{prop}\label{prop: order comparison}
Let $\Gamma = (\mathcal V, \mathcal E)$ be a graph with a metric $\mu$, 
let $\flat\in\Z[\mathcal V]$ be a divisor of degree one, and let $\Delta_\flat \in M(\Gamma)$ and $\Cer_\flat \in J^2(\Gamma)$ be defined by the formulas in (\ref{eq:Delta_flat}) and (\ref{eq:Ceresa flat}), respectively. If $o_1 $ is the torsion order of $\Delta_\flat$ and $o_2$ is the torsion order of $\Cer_\flat$, then $o_2 | o_1 | 2o_2$.
\end{prop}
\begin{proof}
    
The first divisibility is clear since $\Cer_\flat$ is a homomorphic image of $\Delta_\flat$. On the other hand, let $\sigma$ denote the automorphism of $H_1(\Gamma) \otimes H^1(\Gamma)\otimes H^1(\Gamma)$ given by switching the last two factors, and similarly for $H_1(\Gamma) \otimes H_1(\Gamma) \otimes H^1(\Gamma)$. Then the map $N_{\otimes 3}$ in (\ref{eq:N in intro}) is $\sigma$-equivariant. 
    We note that $$\Delta_\flat + \sigma \Delta_\flat   = \sum_{\alpha \in \mathcal E} a_\alpha \otimes \left(N(a_\alpha) \otimes ( - (\mu(\alpha) - 1)b_\alpha + p_{s(\alpha)} + p_{t(\alpha)}) + ( - (\mu(\alpha) - 1)b_\alpha + p_{s(\alpha)} + p_{t(\alpha)}) \otimes N(a_\alpha)\right)$$
    lies in the image of $N_{\otimes 3}$. 
By definition, we have some  $x \in \wedge ^2 H_1(\Gamma) \otimes H^1(\Gamma)$ such that $o_2\Cer_\flat = \wedge^{2,1} N(x)$. For any lift $\widetilde x\in H_1(\Gamma) \otimes H_1(\Gamma) \otimes H^1(\Gamma)$, we must have 
    $$o_2\Delta_\flat = N_{\otimes 3}(\widetilde x) + a$$ for some $a\in H_1(\Gamma) \otimes H^1(\Gamma) \otimes H^1(\Gamma)$ with $a = \sigma a$. Hence 
    $$o_2 \Delta_\flat - o_2 \sigma \Delta_\flat\in \im (N_{\otimes 3}),$$ but we also saw that $\sigma\Delta_\flat \in - \Delta_\flat + \im (N_{\otimes 3}) $, so $$2o_2\Delta_\flat \in \im N_{\otimes 3}.$$ This proves the claim.
\end{proof}

Our second claim concerns the scaling invariance referred to after the statement of Theorem \ref{thm:main intro thm}.
\begin{prop}\label{prop:scaling metric} Let $\Gamma = (\mathcal V, \mathcal E)$ be a graph with a metric $\mu$, 
let $\flat\in\Z[\mathcal V]$ be a divisor of degree one, and let $\Delta_\flat \in M(\Gamma)$  be defined by the formula in (\ref{eq:Delta_flat}). For an integer $n \geq 1$, let $\Gamma^n$ be the same graph but equipped with the metric $n \cdot\mu$, with corresponding class $\Delta_\flat^n \in M(\Gamma^n)$. Then the order of $\Delta_\flat^n$ in $M(\Gamma^n)$ is the same as the order of $\Delta_\flat$ in $M(\Gamma)$. 

Similarly, let $p^n: \Z[\mathcal V]^0 \to H^1(\Gamma^n)$ be the map defined for $\Gamma^n$ as in \S\ref{subsec:notation for the dual graph}; then the order of $p^n(v - \flat)$ in $\Jac(\Gamma^n)$ is the same as the order of $p(v- \flat)$ in $\Jac(\Gamma)$. 
\end{prop}
\begin{proof}
    We identify $H^1(\Gamma)$ with $H^1(\Gamma^n)$ and likewise for $H_1(\Gamma)$. Since $N: H_1(\Gamma) \to H^1(\Gamma)$ scales linearly with the metric, $M(\Gamma^n)$ is then identified with the cokernel of the map $$n N_{\otimes 3}: H_1(\Gamma) \otimes H_1(\Gamma)\otimes H^1(\Gamma)\to H_1(\Gamma) \otimes H^1(\Gamma)\otimes H^1(\Gamma).$$
    Since $p: \Z[\mathcal V]^0 \to H^1(\Gamma)$ also scales linearly with the metric, we have 
    \begin{equation}\label{eq:Delta flat n}
    \begin{split}
           \Delta_{\flat}^n &= \sum_{\alpha\in \mathcal E} a_\alpha \otimes \left( n b_\alpha \otimes (p_{s(\alpha)} + p_{t(\alpha)} )+ n^2p_{s(\alpha)} \otimes p_{s(\alpha)} - n^2p_{t(\alpha)} \otimes p_{t(\alpha)} + n^2 N(a_\alpha) \otimes N(a_\alpha)\right.\\ 
           &\hspace{2cm}\left.+ (n\mu(\alpha) - 1)(np_{t(\alpha)} \otimes b_\alpha + nb_\alpha\otimes p_{t(\alpha)} - n\mu(\alpha) b_\alpha\otimes b_\alpha)\right) \\
           &= n \Delta_\flat +(n^2 - n) \sum_{\alpha\in \mathcal E} a_\alpha \otimes \left(  p_{s(\alpha)} \otimes p_{s(\alpha)} - p_{t(\alpha)} \otimes p_{t(\alpha)} + N(a_\alpha) \otimes N(a_\alpha) + \mu(\alpha) p_{t(\alpha)} \otimes b_{\alpha}\right.  \\
           &\hspace{2cm}\left.+ \mu(\alpha) b_\alpha\otimes p_{t(\alpha)} - \mu(\alpha)^2 b_\alpha\otimes b_\alpha  \right).
\end{split}
\end{equation} 
Let us abbreviate
\begin{equation}
    S_\alpha \coloneqq p_{s(\alpha)} \otimes p_{s(\alpha)} - p_{t(\alpha)} \otimes p_{t(\alpha)} + N(a_\alpha) \otimes N(a_\alpha) + \mu(\alpha) p_{t(\alpha)} \otimes b_{\alpha} + \mu(\alpha) b_\alpha\otimes p_{t(\alpha)} - \mu(\alpha)^2 b_\alpha\otimes b_\alpha,
\end{equation}
so that $$\Delta_\flat^n = n\Delta_\flat + (n^2 - n) \sum_{\alpha\in \mathcal E} a_\alpha \otimes S_\alpha.$$
Since the order of $n\Delta_\flat$ in $M(\Gamma^n) = \coker (n N_{\otimes 3})$ is the same as the order of $\Delta_\flat$ in $M(\Gamma)$, it is then enough to show that \begin{equation}\label{eq:check a times S in image}a_\alpha\otimes S_\alpha\in \im (N_{\otimes 3}) \;\; \forall\alpha\in \mathcal E.\end{equation} 
To check (\ref{eq:check a times S in image}), we use the identity $$\mu(\alpha) b_\alpha = N(a_\alpha) - p_{s(\alpha)} + p_{t(\alpha)}$$ to rewrite:
\begin{align*}
    S_\alpha &= p_{s(\alpha)} \otimes p_{s(\alpha)} - p_{t(\alpha)} \otimes p_{t(\alpha)} + N(a_\alpha) \otimes N(a_\alpha) +  p_{t(\alpha)} \otimes (N(a_\alpha) - p_{s(\alpha)} + p_{t(\alpha)}) \\
    &\hspace{2cm}+  (N(a_\alpha) - p_{s(\alpha)} + p_{t(\alpha)}) \otimes p_{t(\alpha)} - (N(a_\alpha) - p_{s(\alpha)} + p_{t(\alpha)})\otimes (N(a_\alpha) - p_{s(\alpha)} + p_{t(\alpha)}) \\
    &=  p_{t(\alpha)} \otimes N(a_\alpha) + N(a_\alpha) \otimes p_{t(\alpha)},
\end{align*}
so 
$$a_\alpha \otimes S_\alpha = a_\alpha \otimes p_{t(\alpha)}\otimes N(a_\alpha) + a_\alpha\otimes N(a_\alpha) \otimes p_{t(\alpha)}  = N_{\otimes 3} (a_\alpha\otimes a_\alpha\otimes p_{t(\alpha)}) \in \im (N_{\otimes 3}),$$
which concludes the proof of the first claim.

The second claim is easier, since $\Jac(\Gamma^n)$ is identified with the cokernel of $nN: H_1(\Gamma) \to H^1(\Gamma)$, and $p$ scales linearly with $\mu$.
\end{proof}

\section{Application 1: infinite dimensional Griffiths groups}\label{sec:application iGriffiths group}

For $t \in \bar\Q \setminus \{0,1\}$, let $K = \Q(t)$ and consider the elliptic curve $E \colon y^2 = x(x-1)(x-1 + t)$ over $K$. We assume $E$ does not have complex multiplication.  Let $d = 4-t$ and write $E_d$ for the $d$-th quadratic twist of $E$.  By \cite[Lemma 4.1]{ShnidmanSweetingPNAS}, $E_d^3$ is isogenous to the Jacobian of the smooth genus 3 plane curve 
\[C \colon x^4 + y^4 + z^4 +(t-2)(x^2y^2 + x^2z^2 +y^2z^2) = 0\]
over $K$.  In \cite{ShnidmanSweetingPNAS}, we used Theorem \ref{thm:main intro thm} to show that the Ceresa cycle for such $C$ often has infinite order. 

\begin{thm}\label{thm:pnas E3}
Suppose that the following two conditions hold:
\begin{enumerate}
    \item there exists a place $v \nmid 2\infty$ of $K$ with $v(t) > 0$, and 
    \item the image of $\rho_{E,2} \colon \mathrm{Gal}_K \to \mathrm{GL}_2(\Z_2)$ contains $-I \in \rho_{E,2}(\mathrm{Gal}_K)$.
\end{enumerate} 
Then the pullback of the Ceresa cycle on $\Jac(C)$ has infinite order in $\mathrm{Gr}_1(E_d^3)$.    
\end{thm}

In this section, we upgrade Theorem \ref{thm:pnas E3}, under some additional mild assumptions. For simplicity we assume $K = \Q$, though a similar argument works over any number field containing a prime above $3$ with odd residue degree. We also write $\Gamma(2) := I + 2\mathrm{Mat}_2(\Z_2) \subset \mathrm{GL}_2(\Z_2)$. 

\begin{thm}\label{thm: infinite generation not intro}
    Let $t \in \Q^\times$ and suppose that the following three conditions hold:
    \begin{enumerate}[$(a)$]
        \item \label{item:(a) in infinite generation}there exists a prime $q > 2$ such that $v_q(t) > 0$,
        \item \label{item:(b) in infinite generation}the image of the Galois representation $\rho_{E,2} \colon \Gal_\Q \to \mathrm{GL}_2(\Z_2)$ is $\Gamma(2)$, and
        \item \label{item:(c) in infinite generation}
        there exists a prime $p \equiv \pm 5\pmod{12}$ such that $v_p(t-1) > 0$.
    \end{enumerate}   
    Then  $\dim_\Q \Gr_1(E_{\bar\Q}^3) \otimes \Q = \infty$.   
\end{thm}

The goal of this section is to prove Theorem \ref{thm: infinite generation not intro}.  So, we assume (\ref{item:(a) in infinite generation})-(\ref{item:(c) in infinite generation}) hold.  

We will investigate what happens with the various Ceresa cycles pulled back to $E_{\bar\Q}^3$ as we vary over the $2$-power isogeny class of $E$. Since $E$ has full $2$-torsion over $K = \Q$, it is $2$-isogenous to three other elliptic curves $E',E'',E'''$. A small computation shows that these attain full $2$-torsion over the extensions $K(\sqrt{t})$, $K(\sqrt{1-t}), K(\sqrt{t(1-t)})$, respectively.

Let $K_1 = K(\sqrt{t})$ and $E_1 = E'$, so that $E_1$ has full $2$-torsion over $K_1$. One choice of Legendre model for $E_1$ over $K_1$ is:
$$y^2 = x(x-1)\left(x-1 + \frac{4\sqrt{t}}{(\sqrt{t}+1)^2}\right).$$
This choice gives a Legendre parameter $t_1 = 4\sqrt{t}/(\sqrt{t}+1)^2$ which up to squares is equal to $\sqrt{t}$ and satisfies $v_q(t_1) > 0$. Proceeding inductively, we define for all $i \geq 0$: 
\begin{itemize}
    \item The algebraic number $t_{n+1} = \dfrac{4\sqrt{t_n}}{(\sqrt{t_n} + 1)^2} \in \bar\Q$ (for some choice of square root);
    \item The number field $K_{n+1} = K_n(t_{n+1})$
    \item The  elliptic curve $E_n$ over $K_n$ with model $y^2 = x(x-1)(x-1 + t_n)$,
\end{itemize}
which satisfy the following properties:
\begin{itemize}
    \item $E_n$ is $2$-isogenous to $E_{n-1}$;
    \item $t_n$ satisfies both $(1)$ and $(2)$  from Theorem \ref{thm:pnas E3} over $K_n$ (because $\Gamma_0(2^n) \cap \Gamma(2)$ contains $-I$).
    \item The extension $K_{n+1}/K_n$ is quadratic (because $\rho_{E,2}(\Gal_\Q) = \Gamma(2)$).
\end{itemize}
Here, $E_0 = E$ and $t_0 = t$ are our starting data.  We also put $d_n \coloneqq 4 - t_n$, and let $E_{n, d_n}$ denote the quadratic twist.

Thus, Theorem \ref{thm:pnas E3} shows that the Ceresa cycle $\kappa_i \in \mathrm{Gr}_1(E^3_{n,d_n})$ corresponding to $E_n$ has infinite order for all $n \geq 0$, and so its image in $\mathrm{Gr}_1(E^3_{\overline \Q})$ is also infinite order.  We wish to show that these classes are all linearly independent in $\mathrm{Gr}_1(E^3_{\overline \Q})$.  For this, we will use the following observation of Nori:
\begin{lemma}\label{lem: eigenspace criterion}
    Let $A$ be a principally polarized abelian threefold over a field $F$, and let $J$ be a genus three Jacobian with an isogeny $\pi \colon A_d \to J$, for some non-trivial quadratic twist $A_d$ of $A$, and let $L = F(\sqrt{d})$. Let $\kappa \in \mathrm{Gr}_1(J) \otimes \Q$ be the canonical Ceresa cycle. Then $\pi_L^*\kappa \in \mathrm{Gr}_1(A_L) \otimes \Q$ lies in the $\chi$-eigenspace for the action of $\mathrm{Gal}(L/F)$, where $\chi$ is the non-trivial character $\mathrm{Gal}(L/F) \to \{\pm 1\}$. 
\end{lemma}
\begin{proof}
 See \cite[Prop.\ 1]{Nori}. 
\end{proof}

To apply Nori's lemma, we need two more lemmas.

\begin{lemma}
    For all $n \geq 0$, there is a degree 1 prime $P_n$ of $K_n$ above $p$ such that $t_n \equiv 1 \pmod{P_n}$. 
\end{lemma}

Here, $p$ is the prime from (\ref{item:(c) in infinite generation}).

\begin{proof}
We prove this by induction on $n$. For $n =0$, take $P_0 = p$. If the lemma holds for $n$, then $P_n$ is split in $K_{n+1} = K_n(\sqrt{t_n})$; let $P_{n+1}$ be the unique prime of $K_{n+1}$ above $P_n$ with $\sqrt{t_n} \equiv 1\pmod {P_{n+1}}$. Then $t_{n+1} =\frac{4\sqrt{t_n}}{(\sqrt{t_n} + 1)^2} \equiv 1 \pmod {P_{n+1}}$, which gives the inductive step. 
\end{proof}

\begin{lemma}\label{lem: d_{n+1} is not a square}
      $\Nm^{K_{n+1}}_{K_n}(d_{n+1})$ is not a square in $K_n^\times$. In particular $d_{n+1}$ is not a square in $K_{n+1}^\times$.
\end{lemma}

\begin{proof}
    We have $d_{n+1} = 4 - t_{n+1} = 4\frac{(t_n + 1 + \sqrt{t_n})}{(\sqrt{t_n}+1)^2}$, which up to squares is $t_n + \sqrt{t_n} + 1$. So it is enough to show that its norm $t_n^2 + t_n + 1$ is not a square in $K_n^\times$.  Since $t^2_n + t_n + 1 \equiv 3 \pmod{P_n}$, and since $3$ is not a square in $\O_{K_n}/P_n \simeq \mathbb{F}_p$ (using that $p \equiv \pm 5\pmod{12})$, we see that $t_n^2 + t_n + 1$ is not a square in $K_n^\times$. 
\end{proof}
\begin{proof}[Proof of Theorem \ref{thm: infinite generation not intro}]
    
Define $L_n= K_n(\sqrt{d_1}, \ldots, \sqrt{d_n})$. 
Note that each $\kappa_n \in \Gr_1(E^3_{\overline \Q}) \otimes \Q$ is fixed by the action of $\Gal_{L_n}$.  Thus, to show that  $\kappa_{n+1}$ is not in the span of $\kappa_1,\ldots, \kappa_n$, it suffices to show that  $\kappa_{n+1}$ is \emph{not} fixed by $\Gal_{L_{n}}$.
By Lemma \ref{lem: eigenspace criterion}, it is enough to show that for all $n$, $d_{n+1}$ is a nonsquare in $M_{n+1}:= L_{n}(\sqrt{t_n})= K_{n+1} (\sqrt{d_1}, \ldots, \sqrt{d_n})$. 

The kernel of $K_{n+1}^\times/K_{n+1}^{\times2} \to M_{n+1}^\times/M_{n+1}^{\times 2}$ is the subgroup spanned by $d_1,\ldots, d_n$. So if $d_{n+1}$ is a square in $M_{n+1}^\times$, then $d_{n+1}\prod_{i \in I} d_i$ is a square in $K_{n+1}^\times$ for some subset $I \subset \{1,\ldots, n\}$. But modulo squares we have $\Nm^{K_{n+1}}_{K_n}(d_{n+1}\prod_{i \in I} d_i) \equiv \Nm^{K_{n+1}}_{K_n}(d_{n+1})$, which is not a square by Lemma \ref{lem: d_{n+1} is not a square}.  We conclude that for all $n \geq 0$, the classes $\kappa_1,\ldots, \kappa_n$ are linearly independent in $\Gr_1(E^3_{\bar\Q})$ and hence $\Gr_1(E^3_{\bar \Q}) \otimes \Q$ is infinite dimensional. 
\end{proof}
\begin{rmk}
 When ordered by height, $100\%$ of $t \in \Q^\times$ satisfy the three conditions of Theorem \ref{thm: infinite generation not intro}.   
\end{rmk}

\section{Application 2: nonzero torsion modified diagonal classes}\label{sec: torsion example}
In this section, we study a one-parameter family of non-hyperelliptic curves in which the Ceresa cycle is identically torsion. The combinatorial input is as follows. 
\begin{lemma}\label{lemma:toy example}
Let $\Gamma$ be the graph with vertices $\mathcal V = \set{s, t}$, ordered with $s < t$, and $\mathcal E= \set{1, \ldots, n}$, where $s(i) = s$ and $t(i) = t$ for all $1 \leq i \leq n$. Let $\mu$ be the constant metric $\mu(i) = \l$. 
    If $\flat  = s$ or $t$ and $n > 2$, then $\Delta_\flat\in M(\Gamma)$ has order $2n$.
    If $n = 2$, then $\Delta_\flat$ has order $2$. 
\end{lemma}
\begin{proof}
By Proposition \ref{prop:scaling metric}, we can assume without loss of generality that $\l = 1$. 
    We choose the tree $\mathcal T =\set{ 1}$, and put
    $$b = - b_1 = \sum_{i = 2}^n b_i$$ and $$a = \sum_{i = 2}^n a_i.$$
    
  Without loss of generality, choose $\flat = s$. Then $p_{s(i)} = 0$ and $p_{t(i)} =- b$ for all $i$. It is not hard to check that the monodromy map $N: H_1(\Gamma) \to H^1(\Gamma)$ is given by $$N(a_i) = b_i + b, \;\; 2\leq i \leq n.$$
    Noting that $p_{s(i)} = 0$ and $p_{t(i)} = b_1 = - b$ for all $1\leq i \leq n $, 
    our formula for $\Delta_\flat$ from (\ref{eq:Delta_flat}) is 
    \begin{align*}\Delta_\flat &= \sum_{2\leq i \leq n} a_i \otimes \left(- b_i \otimes b -  b\otimes b + (b_i + b) \otimes (b_i + b)  \right) \\
    &=\sum_{2 \leq i \leq n} a_i \otimes (b_i + b) \otimes b_i. 
    \end{align*}
    On the other hand, we have 
\begin{align*}
  2n a_i \otimes (b_i + b) \otimes b_i  
  &= N\left(n a_i \otimes  a_i \otimes b_i + a\otimes a_i \otimes (b_i + b) - a_i \otimes a \otimes (b_i + b)\right).
\end{align*}
From this, we obtain
\begin{equation}\label{eq:big identity for toy model order lemma}
            2n \Delta_\flat =   N\left( \sum_i \left(a \otimes a_i \otimes (b_i+ b) -  a_i \otimes a \otimes (b_i + b) + a_i \otimes a_i \otimes nb_i\right)\right).
\end{equation}
Now recall that the map \begin{equation}\label{eq:tensor monodromy}
    N_{\otimes 3}:H_1(\Gamma) \otimes H_1(\Gamma) \otimes H^1(\Gamma)) \to  H_1(\Gamma) \otimes H^1(\Gamma) \otimes H^1(\Gamma)
\end{equation} is injective since it is an isomorphism after tensoring with $\Q$: indeed, if $N^{-1}: H^1(\Gamma) \otimes \Q \to H_1(\Gamma) \otimes \Q$ denotes the inverse, then the inverse of (\ref{eq:tensor monodromy}) after tensoring with $\Q$ is given by  $$a\otimes b_1 \otimes b_2 \mapsto \frac{1}{2} \left(a \otimes N^{-1} (b_1) \otimes b_2 +  N^{-1} (b_2) \otimes a\otimes b_1 - N^{-1} (b_1) \otimes N^{-1} (b_2) \otimes N(a) \right).$$  
In particular, to prove the lemma it suffices to understand the divisibility of $X$ in $H_1(\Gamma) \otimes H_1(\Gamma) \otimes H^1(\Gamma)$, where $X$ denotes the argument of $N$ on the right-hand side of (\ref{eq:big identity for toy model order lemma}). 

First consider the case of $n > 2$, so that there exist some $i, j$ with $2\leq i < j \leq n$. The $a_i \otimes a_j \otimes H^1(\Gamma)$ component of $X$ is $(b_j + b) -  (b_i + b) = b_j - b_i$, which is not divisible by any integer in $H^1(\Gamma)$. So $X$ is not divisible by any integer, and in particular $\Delta_\flat$ has order $2n$. 

Suppose instead that $n = 2$. Then $b = b_2$ and we have
$$X  =2 a_2 \otimes a_2 \otimes b_2.$$
    In particular $X$ is divisible by 2 but not by 4, so the order of $\Delta_\flat$ is $2$. 
\end{proof}

Recall from the introduction that in the family of plane quartic curves $$C_t\,:\,y^3 = x^4 - 12x^2 + tx - 12,$$
the class $\Delta_\infty \in \CH_1(C_t^3)$ is torsion \cite{LagaShnidman-Vanishinccriteria}.  Here, the point at infinity, $\infty$, is a hyperflex and hence $(2g-2)\infty = 4\infty$ is a canonical divisor. The following result gives a lower bound for the torsion order of this class.

\begin{prop}\label{prop:torsion family nonvanishing}
 Suppose given $t\in L$, for a number field $L$ such that there exists a nonarchimedean valuation $v$ on $L$ with $v(2) = v(3) = 0$ and $0 < v(t^2 - 512) < \infty$.
    Then $\Delta_\infty\in \CH^2(C^3_{t, \overline\Q})$ is  a torsion class of order a multiple of 6. 
\end{prop}
\begin{proof}
Note that the hypotheses on $t$ and $L$ are stable under field extensions of $L$. Viewing $C_t$ as a curve over $L$, it is therefore enough to show that $[\Delta_\infty(t)] \in \CH^2(C^3_{t})$ has order a multiple of 6, and we can also assume that $\sqrt{2} \in L$ and that there exists $v$ as in the proposition, normalized so that $v(L^\times) = \Z$, with $v(t^2 - 512) \equiv 0 \pmod 3$.

The curve $C_t$ is smooth since its discriminant is $27(t^2 - 512)^2$.  Since $\sqrt{2} \in L$, we have the factorization $t^2 - 512 = (t - 16\sqrt{2})(t + 16\sqrt{2})$. One of these factors is a $v$-adic unit since $v(2) = 0$. Without loss of generality, let's assume $v(t - 16\sqrt{2}) = v(t^2 - 512) = 3n > 0$ and $v(t + 16\sqrt{2}) = 0$, where $n \geq 1$ is an integer.  
    Let  $L_v$ be the completion of $L$ with respect to the norm induced by $v$, with ring of integers $\O_v$, uniformizer $\varpi \in \O_v$, and residue field $k = \O_v/\varpi$. Then $t - 16\sqrt{2} = \varpi^{3n} u$ for some $u \in \O_v^\times$.

By Lemma \ref{lemma:toy example}, it suffices to show that $C_{t,L_v}^3$ has a semistable model over $\O_{v}$, whose special fiber graph consists of two nodes and 3 edges between them of the same length, and where $\infty$ has smooth reduction. We now check this carefully.

First, some changes of coordinates.
 We can rewrite the equation defining $C_{t,L_v}$ as
\begin{align*}y^3 &= (x - \sqrt 2)^3 (x + 3\sqrt 2) + (t - 16\sqrt 2)x \\
&= (x - \sqrt 2)^3 (x + 3\sqrt 2) + \varpi^{3n} u x.
\end{align*}
We make the  substitution $x \mapsto x + \sqrt 2$ in order to obtain
\begin{equation}\label{eq:new coordinates C_t}
    y^3 = x^3(x + 4\sqrt 2) + \varpi^{3n} u (x + \sqrt{2}).
\end{equation}
Let $C$ be the natural model of $C_{t, L_v}$ inside $\P^2_{\O_{v}}$ defined by the homogenization of (\ref{eq:new coordinates C_t}). We  blow up $C$ along the homogeneous ideal $(x, y, \varpi^nz)$ to obtain a model $\widetilde{C}$. 

Note first that $\infty = [0: 1:0]$ reduces to a smooth point of $\widetilde{C}$: indeed, it is easy to check that it reduces to a smooth point of the special fiber of $C$, which is not in the locus that gets blown up. 

So it suffices to show that $\widetilde{C}$ is semistable with the desired reduction graph. Again we can work locally away from the point at infinity, so just blowing up the curve in $\mathbb A^2_{\O_{v}}$ defined by (\ref{eq:new coordinates C_t}). This blowup is covered by 3 affine charts.
\begin{enumerate}

\item The first chart is $$\mathcal U_0 = \Spec {\O_v} [e, f] / (f^3 - e^4 \varpi^n - 4\sqrt2e^3 - u(e\varpi^n + \sqrt 2)),$$ mapping down to $C$ via $x = e\varpi^n $ and $y = f\varpi^n$. We claim $\mathcal U_0$ is smooth. Indeed, since we already know the generic fiber of $C$, hence of $\widetilde{C}$, is smooth, it suffices to check this on the special fiber. That is, we wish to show $$\Spec k[e, f]/ (f^3 - 4\sqrt 2 e^3 - u\sqrt 2)$$ is smooth where $k$ is a finite field of residue characteristic $\neq 2, 3$. This is easy to check by taking derivatives.
    \item The second chart is $$\mathcal U_1= \Spec \O_v [ a, b, x]/(\varpi^n - bx, a^3 - x - 4\sqrt{2} - b^3u(x + \sqrt 2)),$$ mapping down to $C$ via $y = ax$. 
We claim this defines a semistable curve whose special fiber consists of two irreducible components intersecting at 3 points, all with the same depth. 
Indeed,
let us further write $\mathcal U_1 =\mathcal  U_1' \cup \mathcal U_1''\cup \mathcal U_1'''$ where $U_1'$ is the complement of $V ((-4\sqrt{2} - b^3 u \sqrt{2})(x + \sqrt 2))$, $\mathcal U_1''$ is the complement of $V(b)$, and $\mathcal U_1'''$ is the complement of $V(x)$. Together, these cover $\mathcal U_1$ since if we set $b = x = 0$ then $(-4\sqrt{2} - b^3 u \sqrt{2})(x + \sqrt 2)$ is  a unit. 

Now, in $\mathcal U_1'$, the special fiber of $\mathcal U_1$ clearly has two irreducible components defined by $b = 0$ and $x = 0$, which meet at the roots of $a^3 - 4\sqrt{2}$. Since the residue characteristic is $\neq 2,3$, these points are distinct. Moreover, we claim $\mathcal U_1'$ is \'etale over $\Spec\O_v[b, x]/(\varpi^n - bx)$: indeed, since the residue characteristic is $\neq 3$ it suffices to check that $x - 4\sqrt 2 - b^3 u(x + \sqrt2 )$ is invertible on the image of $\mathcal U_1'$. We can check this on the special fiber, where it becomes clear because either $b = 0$ or $x = 0$ and $\mathcal U_1'$ is the complement of $V ((-4\sqrt{2} - b^3 u \sqrt{2})(x + \sqrt 2))$. This gives the desired semistability for $\mathcal U_1'$, and the depth of each of the singularities is clearly $n$. 

On the other hand, we claim $\mathcal U_1''$ and $\mathcal U_1'''$ are smooth irreducible curves (with special fibers clearly contained in the loci $x = 0$ and $b = 0$, respectively). For instance, 
\begin{align*}
    \mathcal U_1''&=\Spec{\O_v}[a, b, x, b^{-1}]/(\varpi^n - bx, a^3 - x - 4\sqrt 2 - b^3u(x + \sqrt 2) \\
    &= \Spec {\O_v} [a, b, b^{-1}]/ (a^3b - \varpi^n - 4\sqrt{2} b - b^3 u \varpi^n - b^4 u \sqrt 2 ).
\end{align*}
Since $\mathcal U_1''$ is contained in $\mathcal U_0$, we already know the smoothness. Likewise,
\begin{equation*}
    \begin{split}
       \mathcal U_1'''& = \Spec\O_v[a, b, x, x^{-1}]/ (\varpi^n - bx, a^3 - x - 4\sqrt 2 - b^3u(x + \sqrt 2) \\&= \Spec\O_v[a, x, x^{-1}]/ (a^3x^3 - x^4 - 4x^3\sqrt 2 - \varpi^{3n} u(x + \sqrt 2). 
    \end{split}
\end{equation*}
We already know $C$, hence $\widetilde{C}$, is smooth on the generic fiber, so it is enough to rule out singularities on the special fiber. That is, we wish to show that 
$$\Spec k[a, x, x^{-1}]/(a^3x^3 - x^4 - 4x^3\sqrt 2) = \Spec k[a, x, x^{-1}]/(a^3 - x - 4\sqrt 2)$$ is smooth. But this is clear since it is isomorphic to a Zariski open subset of the affine line $\Spec k[a]$.

\item The third chart is $$\mathcal U_2 = \Spec \O_v[c, d, y]/ (\varpi^n - dy, c^3 (cy  +4\sqrt 2) + d^3u (cy + \sqrt2) - 1),$$ mapping down to $C$ via $x = cy$. This is clearly covered by the loci $d\neq 0$ and $c \neq 0$. However, these are  contained in  $\mathcal U_0$ and $\mathcal U_1$, respectively, so we are done. \end{enumerate}\end{proof}

\begin{rmk}
For a fixed number field $L$, 100\% of $t\in L$ satisfy the conditions in Proposition \ref{prop:torsion family nonvanishing}.
\end{rmk}

\bibliographystyle{amsplain}
\bibliography{mybib}

\end{document}